\documentclass[a4paper,11pt]{article}

\usepackage[T1]{fontenc}
\usepackage{lmodern}
\usepackage{amsmath,amssymb,amsthm,mathtools}
\usepackage[margin=2.5cm]{geometry}
\usepackage{microtype}
\usepackage[bookmarksnumbered,bookmarksdepth=2,hidelinks]{hyperref}
\hypersetup{
  pdftitle={Multidirectional Middle Convolution and Gauss\textendash Manin Connections via Lie Algebra Cohomology},
  pdfauthor={Kazuki Hiroe}
}

\newcommand{\C}{\mathbb{C}}
\newcommand{\talg}{\mathfrak{t}}
\newcommand{\kk}{\mathfrak{k}}
\newcommand{\lift}{\mathsf{s}}
\newcommand{\mc}{\mathsf{mc}}
\DeclareMathOperator{\Ker}{Ker}
\DeclareMathOperator{\im}{Im}
\DeclareMathOperator{\coker}{Coker}
\DeclareMathOperator{\id}{id}
\DeclareMathOperator{\Spec}{Spec}
\DeclareMathOperator{\res}{res}
\newcommand{\admtag}[2]{\mathrm{Adm}_{#1,#2}}
\newcommand{\admcond}[2]{\hyperref[eq:one-direction-admissibility]{(\admtag{#1}{#2})}}

\newtheorem{introthm}{Theorem}

\newtheorem{thm}{Theorem}[section]
\newtheorem{prop}[thm]{Proposition}
\newtheorem{lem}[thm]{Lemma}
\newtheorem{cor}[thm]{Corollary}
\newtheorem{ex}[thm]{Example}
\theoremstyle{definition}
\newtheorem{defn}[thm]{Definition}
\newtheorem*{introdefn}{Definition}
\theoremstyle{remark}
\newtheorem{rem}[thm]{Remark}
\newtheorem*{rem*}{Remark}

\title{Multidirectional Middle Convolution\\
  and Gauss--Manin Connections via Lie Algebra Cohomology}
\author{Kazuki Hiroe\\
  Department of Mathematics and Informatics, Chiba University\\
  1-33, Yayoi-cho, Inage-ku, Chiba-shi, Chiba, 263-8522 JAPAN\\
  email: \texttt{kazuki@math.s.chiba-u.ac.jp}}
\date{}

\begin{document}
\maketitle
\setlength{\abovedisplayskip}{9pt plus 3pt minus 6pt}
\setlength{\belowdisplayskip}{9pt plus 3pt minus 6pt}

\begingroup\setlength{\emergencystretch}{2em}
\begin{abstract}
We construct a middle convolution for logarithmic Pfaffian systems on the
complement of a braid arrangement. It acts in several coordinates
simultaneously and recovers Haraoka's middle convolution in a single
coordinate. Our motivation comes from extending Haraoka's Euler integral
to several variables. With one integration variable per chosen coordinate,
the transform takes the form of a vector-valued analogue of a Selberg-type
integral.

We use the equivalence between logarithmic Pfaffian systems with constant
residues and finite-dimensional modules of the Drinfeld--Kohno Lie algebra.
Forgetting the integration variables induces a Lie algebra surjection.
The base Lie algebra acts on the kernel's cohomology with coefficients
in a module over the source. Under fibrewise nonresonance,
this action realizes the Gauss--Manin connection.

We construct an equivariant comparison map from top homology to top
cohomology of the kernel. With coefficients determined by the input
module and one weight per chosen coordinate, its image defines
multidirectional middle convolution. Under an explicit spectral condition on the
weights and residue sums, it is naturally isomorphic to the composition
of Haraoka's convolutions in any order.

We establish multidirectional analogues of Katz's composition and
inversion laws. Under explicit cohomological conditions, composing
convolutions adds their weight vectors, and opposite weights give inverse
equivalences. For irreducible inputs and nonzero weights, a nonzero
simultaneous convolution is irreducible and isomorphic to each iterated
convolution.

For suitable highest weights, we realize the reduced dual
Knizhnik--Zamolodchikov connection on the dual of a tensor product
multiplicity space by convolving a one-dimensional module and twisting
the result by a character.
\end{abstract}
\endgroup

\begin{quote}\small
\end{quote}

\section{Introduction}
Katz defines middle convolution on a punctured line as the image of the
natural map from compactly supported to ordinary cohomology~\cite[\S\S2.6.2, 2.9.2]{Katz}.
In this paper we construct a Lie algebra analogue of middle convolution
on the complement of the braid arrangement, allowing several coordinates
to be treated simultaneously.

Dettweiler and Reiter formulated additive middle convolution in terms of
the residues of a Fuchsian system~\cite[Defs.~A.2 and~A.6(a)]{DR00},
\cite[Defs.~3.1--3.2]{DR}, \cite[Defs.~5.1--5.2]{DR03}.
Using an Euler integral in one coordinate, Haraoka extended their construction
to logarithmic Pfaffian systems on complements of hyperplane arrangements~\cite[\S2]{Haraoka}.

Our motivation comes from a multivariable extension of Haraoka's Euler
integral. Introducing one integration variable for each chosen coordinate
leads to a vector-valued analogue of a Selberg-type integral
(see~\eqref{eq:euler-integral}). Guided by this integral representation,
we extend Haraoka's middle convolution on the complement of the braid
arrangement to an arbitrary set of coordinates, recovering his functor
when only one coordinate is chosen.

The starting point for this generalization is the author's homological
description of Haraoka's functor in terms of modules of the Drinfeld--Kohno
(DK) Lie algebra~\cite[Props.~4.5--4.6 and Thm.~4.7]{Hiroe}.
We extend this description by interpreting the integration variables as
additional labelled points and forgetting them simultaneously.
The resulting projection of DK Lie algebras gives rise to a comparison
map from the top homology of its kernel to the top cohomology.
Its image defines our multidirectional middle convolution.
Under fibrewise nonresonance, we identify the connection on Lie algebra
cohomology with the Gauss--Manin connection of the forgetful projection,
thereby realizing middle convolution as a subconnection.

One can also apply Haraoka's middle convolution successively in the
chosen coordinates. The order of these operations can affect even the
rank of the resulting module. We prove that simultaneous convolution
is a natural subquotient of every such composition and give sufficient
conditions for the two to be naturally isomorphic. We also extend
Katz's composition and inversion laws to several directions under explicit
cohomological conditions. Finally, we apply our construction to the
Knizhnik--Zamolodchikov (KZ) equations.

\paragraph{Configurations and logarithmic connections.}
For a nonempty finite set \(A\), the complement of the braid arrangement is
\(\operatorname{Conf}_A\coloneqq\{z\in\C^A\mid z_s\ne z_t\text{ for }s\ne t\}\).
The DK Lie algebra \(\talg_A\) has a generator \(t_{ij}=t_{ji}\) for each
unordered pair of distinct labels in \(A\), with relations
\[
 [t_{ij},t_{kl}]=0,\qquad [t_{ij},t_{ik}+t_{jk}]=0
\]
for pairwise distinct indices in each relation. A finite-dimensional
\(\talg_A\)-module \((V,\rho)\) defines the flat connection
\[
 \nabla_\rho\coloneqq d-\sum_{\{i,j\}\subseteq A}\rho(t_{ij})\,d\log(z_i-z_j)
 \qquad\text{on }\operatorname{Conf}_A\times V .
\]
Write \(\mathcal L_\rho\coloneqq\ker\nabla_\rho\) for its local system of horizontal sections.
Module maps correspond to constant horizontal bundle maps (Definition~\ref{d:pfaff}).

\paragraph{Lie algebra cohomology and the Gauss--Manin connection.}
Let \(U\) be a finite set disjoint from \(A\) and put \(r\coloneqq|U|\).
Forgetting the points labelled by \(U\) gives a locally trivial fibration
\[
 \pi\colon X\coloneqq\operatorname{Conf}_{A\sqcup U}
 \longrightarrow Z\coloneqq\operatorname{Conf}_A,\qquad (x,z)\longmapsto z .
\]
The fibre \(X_z\coloneqq\pi^{-1}(z)\) parametrizes \(r\) distinct labelled
points in \(\C\setminus\{z_s:s\in A\}\). The corresponding exact sequence of
DK Lie algebras is
\[
 0\longrightarrow\kk_{A,U}\longrightarrow\talg_{A\sqcup U}
 \xrightarrow{\ p_U\ }\talg_A\longrightarrow0 ,
 \qquad \kk_{A,U}\coloneqq\Ker p_U ,
\]
where \(p_U\) kills the generators with a label in \(U\) and fixes the others.
The kernel is the holonomy Lie algebra of \(X_z\) (Lemma~\ref{l:fibre-holonomy}).

For families of hyperplane arrangements of fixed combinatorial type,
Cohen and Orlik~\cite{CO1,CO3} obtain Gauss--Manin connection matrices
for rank-one local systems by specializing formal connection matrices
on the Aomoto complex. For forgetful maps \(M_{0,n}\to M_{0,m}\),
Terasoma~\cite[\S4]{TerasomaBZ} identifies the Gauss--Manin connection
with the action of the completed base algebra on higher direct images.
On a finite-dimensional discrete module, continuity of the action of the
completed de Rham algebra forces its degree-one generators to act
nilpotently (Remark~\ref{r:completed-direct-images}).

The fibres of our forgetful projection \(\pi\) are complements of arrangements
of fixed combinatorial type. We take coefficients in any finite-dimensional
module \((N,\rho)\) of the Drinfeld--Kohno Lie algebra \(\talg_{A\sqcup U}\),
allowing nonnilpotent residues. The quotient action of \(\talg_A\) on
\(H^q(\kk_{A,U},N)\) defines a logarithmic connection over \(Z\).
Theorem~\ref{t:intro-gm} compares it with the Gauss--Manin connection
on \(R^q\pi_*\mathcal L_\rho\), whose fibre at \(z\) is
\(H^q(X_z,\mathcal L_\rho|_{X_z})\).

\begin{introthm}[Lie algebra cohomology and the Gauss--Manin connection, Theorem~\ref{t:gm-comparison}]\label{t:intro-gm}
Let \((N,\rho)\) be a finite-dimensional \(\talg_{A\sqcup U}\)-module.
For every \(q\ge0\), let \(\rho_q\) denote the quotient action of \(\talg_A\)
on \(H^q(\kk_{A,U},N)\). There is a natural horizontal morphism over \(Z\)
\[
 \left(\mathcal O_Z\otimes_\C H^q(\kk_{A,U},N),\,
 d_Z-\sum_{\{i,j\}\subseteq A}d\log(z_i-z_j)\,\rho_q(t_{ij})\right)
 \xrightarrow{\ c^q\ }
 \left(\mathcal O_Z\otimes_\C R^q\pi_*\mathcal L_\rho,\nabla^{\rm GM}\right).
\]
It is an isomorphism under the fibrewise nonresonance
condition~\eqref{eq:gm-nonresonance}.
\end{introthm}

The condition excludes positive integral eigenvalues of the sums of
connection residues along dense edges of the projective fibre arrangement,
including those at infinity (Section~\ref{s:gm-comparison}).
Under this condition each \(R^q\pi_*\mathcal L_\rho\) is the local system of
a logarithmic Pfaffian system with constant residues. This is the Aomoto
realizability property studied in~\cite{AH}.

To construct \(c^q\), we use the Orlik--Solomon algebra \(A^\bullet(X_z)\)
generated by the forms \(d_{X_z}\log(x_u-z_s)\) and
\(d_{X_z}\log(x_u-x_v)\) for \(u,v\in U\), \(u\ne v\), and \(s\in A\).
Extending Kohno's resolution for the full braid arrangement~\cite{Kohno}
to the fibre gives an isomorphism of graded algebras
\(H^\bullet(\kk_{A,U},\C)\cong A^\bullet(X_z)\) (Proposition~\ref{p:constant-os}).
For any \(\kk_{A,U}\)-module \(N\), the same resolution gives the relative
Aomoto complexes computing homology and cohomology, with terms
\(A^q(X_z)^\vee\otimes N\) and \(A^q(X_z)\otimes N\), respectively
(Proposition~\ref{p:ce-aomoto}). Here \({}^\vee\) denotes the linear dual.
For \(N\) as in Theorem~\ref{t:intro-gm}, \(c^q\) sends a logarithmic
cocycle to its twisted de Rham class. We prove horizontality by comparing the
first differentials of the Hochschild--Serre and Katz--Oda spectral sequences
through the filtration of the total Aomoto complex by base degree.
Nonresonance enters only in proving that \(c^q\) is an isomorphism,
via the logarithmic comparison theorem~\cite{ESV,STV}.

\paragraph{Middle cohomology.}
For a local system \(\mathcal L\) on \(X_z\), consider the composite
\[
 H_{2r-q}(X_z,\mathcal L)
 \xrightarrow[\text{Poincar\'e duality}]{\ \sim\ }
 H_c^q(X_z,\mathcal L)\xrightarrow{\ \text{forget supports}\ }H^q(X_z,\mathcal L).
\]
We construct a Lie algebra analogue of this composite using the
Khoroshkin--Varchenko contravariant map~\cite[Prop.~3.9(iii)]{KV}.
For a \(\talg_{A\sqcup U}\)-module \(N\), this map sends top Aomoto chains
to top Aomoto cochains. We prove that it intertwines the actions of
\(\talg_A\) on these two spaces
(Proposition~\ref{t:intrinsic-middle}). Sending a cycle to the class of its
image gives the degree-\(r\) comparison below. In all degrees we define
middle cohomology as the image of the comparison (Definition~\ref{d:mid}).
\[
 \mathcal D^q_{U,N}\colon H_{2r-q}(\kk_{A,U},N)\longrightarrow H^q(\kk_{A,U},N),
 \qquad H^q_{\rm mid}(\kk_{A,U},N)\coloneqq\im\mathcal D^q_{U,N}.
\]
The construction of this comparison map and its image is purely
algebraic and requires no nonresonance hypothesis.
For \(q\ne r\) the source or target vanishes since the complexes have length \(r\).
Write \(\mathcal D_{U,N}\coloneqq\mathcal D^r_{U,N}\).
For rank-one \(N\) the map forgetting supports in degree \(r\) factors through
\(\mathcal D_{U,N}\) up to a nonzero scalar~\cite[Thm.~2.5 and Rem.~2.6]{BBM}.

\paragraph{Multidirectional middle convolution.}
Fix a finite-dimensional \(\talg_A\)-module \((V,\rho)\).
Choose \(r\) distinct labels \(I=\{i_1,\ldots,i_r\}\subseteq A\) as directions
and weights \(\mathbf a=(a_i)_{i\in I}\in(\C^\times)^I\).
For each \(i\in I\) introduce a variable \(x_{u_i}\) with a new label \(u_i\).
Put \(U_I\coloneqq\{u_i:i\in I\}\). The output and input projections
\(\operatorname{Conf}_{A\sqcup U_I}\to\operatorname{Conf}_A\) are
\[
 \pi_{I,\rm out}(x,z)\coloneqq z,\qquad
 \pi_{I,\rm in}(x,z)\coloneqq y,\qquad
 y_s\coloneqq\begin{cases}x_{u_s}&s\in I,\\z_s&s\in A\setminus I.\end{cases}
\]
Take \(U=U_I\), so that \(\pi_{I,\rm out}=\pi\), and put
\(\kk_I\coloneqq\kk_{A,U_I}\).
For a local horizontal section \(\Phi\) of \(\nabla_\rho\), consider the
\emph{vector-valued Selberg-type integral transform}
\begin{equation}\label{eq:euler-integral}
 \int_{\Gamma_z}\Phi\bigl(\pi_{I,\rm in}(x,z)\bigr)
 \prod_{i\in I}(z_i-x_{u_i})^{a_i}\,
 dx_{u_{i_1}}\wedge\cdots\wedge dx_{u_{i_r}} .
\end{equation}
Here \(\Gamma_z\) is an \(r\)-cycle with coefficients in the local system
\(\mathcal L_z\) on \(X_z\) obtained by pulling back \(\mathcal L_\rho\) along
\(\pi_{I,\rm in}|_{X_z}\) and tensoring with the local system of branches of
\(\prod_{i\in I}(z_i-x_{u_i})^{a_i}\). On each simplex of \(\Gamma_z\),
the local coefficient specifies the branch of the integrand in \eqref{eq:euler-integral}.

For \(\dim V=1\), we may take
\(\Phi(y)=\prod_{\{s,t\}\subseteq A}(y_s-y_t)^{\rho(t_{st})}\)
with a choice of branches. Since
\[
 (z_i-x_{u_i})^{a_i}\,dx_{u_i}
 =-(z_i-x_{u_i})^{a_i+1}\,d_{X_z}\log(z_i-x_{u_i}),
\]
the integrand in \eqref{eq:euler-integral} has the logarithmic form used
in the Selberg integrals of Terasoma~\cite[\S3.1, (3.1)]{TerasomaSelberg}
and Broedel and Kaderli~\cite[\S2.2, (27)--(29)]{BK}.

The map \(p_{I,\rm in}\colon\talg_{A\sqcup U_I}\to\talg_A\) induced by
\(\pi_{I,\rm in}\) forgets the original labels in \(I\) and relabels
each \(u_i\) as \(i\) (Definition~\ref{d:input-projection}).
The factor \(\prod_{i\in I}(z_i-x_{u_i})^{a_i}\) corresponds to the line \(\C_{\mathbf a}\)
on which \(t_{iu_i}\) acts by \(a_i\) and all other generators by zero.

\begin{introdefn}
For \(I\subseteq A\) and \(\mathbf a\in(\C^\times)^I\), the
\emph{multidirectional middle convolution} \(\mc_{I,\mathbf a}\) is the
endofunctor of finite-dimensional \(\talg_A\)-modules given by
\[
 W_I(V,\mathbf a)\coloneqq p_{I,\rm in}^*V\otimes\C_{\mathbf a},
 \qquad
 \mc_{I,\mathbf a}(V)\coloneqq H^r_{\rm mid}(\kk_I,W_I(V,\mathbf a)),
 \qquad r=|I|.
\]
\end{introdefn}

Under fibrewise nonresonance for \(W_I(V,\mathbf a)\), Theorem~\ref{t:intro-gm}
identifies the connection on \(\mc_{I,\mathbf a}(V)\) with a canonical
subconnection of the degree-\(r\) Gauss--Manin connection of \(\pi_{I,\rm out}\)
with these coefficients. If \(V\) is irreducible and the convolution is
nonzero, its residue matrices have no common nonzero proper invariant
subspace (Theorem~\ref{t:intro-irred}).

For \(I=\varnothing\) the functor is the identity. For \(I=\{i\}\) it recovers
Haraoka's convolution \(\mc_{i,a_i}\) in the coordinate \(z_i\)
(Proposition~\ref{p:comparison}). Duality gives
\(\mc_{I,\mathbf a}(V)^\vee\cong\mc_{I,-\mathbf a}(V^\vee)\)
(Corollary~\ref{c:duality}).

\paragraph{Convolution in stages.}
The comparison map \(\mathcal D_{U_I,N}\) can be computed by forgetting
the labels in \(U_I\) in any order (Proposition~\ref{l:last-projection}).
Taking the image at an intermediate stage may change the result.

Fix an ordered partition \(I=J\sqcup K\) into two nonempty sets.
For \(S\subseteq I\), put \(U_S\coloneqq\{u_i:i\in S\}\),
\(\kk_S\coloneqq\kk_{A,U_S}\) and \(\mathbf a_S\coloneqq(a_i)_{i\in S}\).
Write \(j\coloneqq|J|\), \(k\coloneqq|K|\) and \(N\coloneqq W_I(V,\mathbf a)\).
When we forget \(U_J\) first, the comparison \(\mathcal D_{U_J,N}\)
factors through its image as follows (Lemma~\ref{l:stage-coefficients}).
\[
 H_j(\kk_{A\sqcup U_K,U_J},N)\xrightarrow{\ q_J\ }
 W_K(\mc_{J,\mathbf a_J}(V),\mathbf a_K)
 \xrightarrow{\ \iota_J\ }H^j(\kk_{A\sqcup U_K,U_J},N).
\]
The short exact sequences associated with the surjection \(q_J\) and the
injection \(\iota_J\) give the connecting homomorphisms
\[
 \begin{aligned}
 \Delta_{J,K,!}&\colon H_k(\kk_K,W_K(\mc_{J,\mathbf a_J}(V),\mathbf a_K))
                  \longrightarrow H_{k-1}(\kk_K,\Ker q_J),\\
 \Delta_{J,K,*}&\colon H^{k-1}(\kk_K,\coker\iota_J)
                  \longrightarrow H^k(\kk_K,W_K(\mc_{J,\mathbf a_J}(V),\mathbf a_K)).
 \end{aligned}
\]
We write \(\Delta_{J,K,!}(V,\mathbf a)\) and \(\Delta_{J,K,*}(V,\mathbf a)\)
when specifying the input and weights.

\begin{introthm}[Convolution in stages, Theorem~\ref{t:cohomological-partition}]\label{t:intro-stages}
Fix \(I\subseteq A\) and \(\mathbf a\in(\C^\times)^I\), and let \(V\) be a
finite-dimensional \(\talg_A\)-module. For every ordered partition \(I=J\sqcup K\)
into two nonempty sets,
\(\mc_{I,\mathbf a}(V)\) is a natural subquotient of
\(\mc_{K,\mathbf a_K}\bigl(\mc_{J,\mathbf a_J}(V)\bigr)\).
On the full subcategory where both \(\Delta_{J,K,!}\) and
\(\Delta_{J,K,*}\) vanish, there is a natural isomorphism
\[
 \mc_{I,\mathbf a}(V)\cong\mc_{K,\mathbf a_K}\bigl(\mc_{J,\mathbf a_J}(V)\bigr).
\]
\end{introthm}

For \(A=I=\{1,2\}\), take \(t_{12}|_V=-1\) on a line and \((a_1,a_2)=(2,1)\).
The orders \((1,2)\) and \((2,1)\) give ranks one and zero, respectively,
so their common subquotient \(\mc_{I,\mathbf a}(V)\) vanishes
(Example~\ref{e:stages-resonant}).

For every ordered bipartition of every subset of \(I\), both connecting maps vanish if
\[
 \det\bigl(a_i\id_V+\rho(c_S)\bigr)\ne0\quad(i\in S\subseteq I),
 \qquad c_S\coloneqq\sum_{\{s,t\}\subseteq S}t_{st}.
\]
Then every order gives the simultaneous convolution (Corollary~\ref{t:partition}).
This condition excludes finitely many values of each \(a_i\) for fixed \(V\)
and is not necessary (Example~\ref{e:stages-vanishing}).

\paragraph{Composition and inversion.}
To allow cancellation of weights, we omit directions of weight zero.
For \(\mathbf w\in\C^I\), put
\[
 \operatorname{supp}\mathbf w\coloneqq\{i\in I:w_i\ne0\},\qquad
 \mc_{\mathbf w}\coloneqq
 \mc_{\operatorname{supp}\mathbf w,\,\mathbf w_{\operatorname{supp}\mathbf w}},
 \qquad \mc_{\mathbf 0}=\id .
\]
We use the same convention for restrictions \(\mathbf w_J\), \(J\subseteq I\).
For a finite-dimensional \(\talg_A\)-module \(M\), we say that
\((M,\mathbf w)\) satisfies the \emph{factorization condition} if
\[
 \Delta_{S\setminus\{i\},\{i\},!}(M,\mathbf w_S)=
 \Delta_{S\setminus\{i\},\{i\},*}(M,\mathbf w_S)=0
 \qquad (i\in S\subseteq\operatorname{supp}\mathbf w,\ |S|\ge2).
\]
By Theorem~\ref{t:intro-stages}, \(\mc_{\mathbf w}(M)\) then factors into one-direction convolutions in any order.

For \(i\in A\), put \(\mathfrak f_i\coloneqq\Ker(\talg_A\to\talg_{A\setminus\{i\}})\).
We call \(M\) \emph{admissible in direction \(i\) at weight \(a\ne0\)}
if \(M|_{\mathfrak f_i}\) has neither a submodule nor a quotient isomorphic to
any of the following one-dimensional modules, indexed by
\(s\in(A\setminus\{i\})\sqcup\{\infty\}\) (Definition~\ref{d:admissible}).
\[
 t_{it}\longmapsto
 \begin{cases}
  -a\delta_{st} & s\in A\setminus\{i\},\\
  0 & s=\infty,
 \end{cases}
 \qquad t\in A\setminus\{i\}.
\]

\emph{Composition.}
Fix \(\mathbf a,\mathbf b\in\C^I\) and an order \(\sigma\) of
\(\operatorname{supp}\mathbf b\). Starting with \(\mathbf w=\mathbf a\),
replace \(w_i\) by \(a_i+b_i\) successively in the order \(\sigma\).
The full subcategory \(\mathcal C^\sigma_{I;\mathbf a,\mathbf b}\) consists of
the finite-dimensional \(\talg_A\)-modules \(V\) satisfying the following
conditions (Definition~\ref{d:composition-order}).
\begin{enumerate}
\item The factorization condition holds for \((\mc_{\mathbf a}(V),\mathbf b)\)
and for \((V,\mathbf w)\) at every stage, including \(\mathbf w=\mathbf a\)
and \(\mathbf w=\mathbf a+\mathbf b\).
\item At the step in direction \(i\), if \(a_i\ne0\), the module
\(\mc_{\mathbf w_{I\setminus\{i\}}}(V)\) satisfies the admissibility conditions
in direction \(i\) at weight \(a_i\) for all \(s\in A\setminus\{i\}\),
and also for \(s=\infty\) if \(a_i+b_i=0\).
\end{enumerate}

\emph{Inversion.}
For \(\mathbf a\in(\C^\times)^I\), the full subcategory \(\mathcal A_{I,\mathbf a}\)
consists of the finite-dimensional \(\talg_A\)-modules \(V\) satisfying the
following conditions (Definition~\ref{d:multi-admissible}).
\begin{enumerate}
\item The factorization condition holds for both \((V,\mathbf a)\)
and \((\mc_{\mathbf a}(V),-\mathbf a)\).
\item For every \(J\subsetneq I\) and \(i\in I\setminus J\), the module
\(\mc_{\mathbf a_J}(V)\) is admissible in direction \(i\) at weight \(a_i\).
\end{enumerate}

\begin{introthm}[Composition and inversion, Theorem~\ref{t:generic}]\label{t:intro-law}
\textup{(i)} For \(\mathbf a,\mathbf b\in\C^I\) and any order \(\sigma\) of
\(\operatorname{supp}\mathbf b\), there is a natural isomorphism of functors on
\(\mathcal C^\sigma_{I;\mathbf a,\mathbf b}\)
\[
 \mc_{\mathbf b}\circ\mc_{\mathbf a}\cong\mc_{\mathbf a+\mathbf b}.
\]
\textup{(ii)} For \(\mathbf a\in(\C^\times)^I\) and \(K\subseteq I\), there is an
isomorphism natural in \(V\in\mathcal A_{I,\mathbf a}\),
\[
 \mc_{-\mathbf a_K}\bigl(\mc_{\mathbf a}(V)\bigr)\cong \mc_{\mathbf a_{I\setminus K}}(V).
\]
The functor \(\mc_{\mathbf a}\colon\mathcal A_{I,\mathbf a}\to\mathcal A_{I,-\mathbf a}\)
is an equivalence with quasi-inverse \(\mc_{-\mathbf a}\).
\end{introthm}

By Proposition~\ref{p:generic-admissibility}, \(V\) belongs to \(\mathcal A_{I,\mathbf a}\)
for some \(\mathbf a\in(\C^\times)^I\) if and only if
\[
 H^0(\mathfrak f_i,V)=\bigcap_{t\in A\setminus\{i\}}\Ker\rho(t_{it})=0,\qquad
 H_0(\mathfrak f_i,V)=V\Big/\sum_{t\in A\setminus\{i\}}t_{it}V=0
 \qquad(i\in I).
\]
In this case \(V\in\mathcal A_{I,\mathbf a}\) for all \(\mathbf a\) in a nonempty
Zariski open subset of \((\C^\times)^I\).

\paragraph{Irreducible representations.}
For irreducible inputs, we obtain the factorization in Theorem~\ref{t:intro-irred}
by combining the subquotient formula of Theorem~\ref{t:cohomological-partition}
with the one-direction irreducibility result (Proposition~\ref{l:simple-step}).

\begin{introthm}[Irreducible inputs, Theorem~\ref{t:irreducible}]\label{t:intro-irred}
Let \(V\) be an irreducible finite-dimensional \(\talg_A\)-module and
fix \(\mathbf a\in(\C^\times)^I\).
Then \(\mc_{\mathbf a}(V)\) is irreducible or zero. On the full subcategory of such inputs
with \(\mc_{\mathbf a}(V)\ne0\), every ordered partition \(I=I_1\sqcup\cdots\sqcup I_m\)
gives a natural isomorphism
\[
 \mc_{\mathbf a}(V)\cong
 \bigl(\mc_{\mathbf a_{I_m}}\circ\cdots\circ
       \mc_{\mathbf a_{I_1}}\bigr)(V).
\]
On this full subcategory, for every \(K\subseteq I\) the one-direction
convolutions \(\mc_{i,-a_i}\), \(i\in K\), applied to \(\mc_{\mathbf a}(V)\) in any order
recover \(\mc_{\mathbf a_{I\setminus K}}(V)\) naturally in \(V\).
\end{introthm}

For irreducible \(V\), \(\mc_{\mathbf a}(V)\ne0\) on a nonempty Zariski open set
of weights if and only if each \(\mathfrak f_i\), \(i\in I\), acts nontrivially on \(V\).
If one acts trivially, \(\mc_{\mathbf a}(V)=0\) for every
\(\mathbf a\in(\C^\times)^I\)
(Theorem~\ref{t:irreducible}\textup{(\ref{part:irred-general})}).

\paragraph{The KZ equations.}
Hypergeometric solutions of the KZ equations go back to Date, Jimbo, Matsuo
and Miwa for \(\mathfrak{sl}_2\)~\cite{DJMM}, Matsuo in type~A~\cite{Matsuo},
and Schechtman and Varchenko~\cite{SV}. When each simple root occurs once,
Theorem~\ref{t:intro-gm} and the Schechtman--Varchenko isomorphism give two
descriptions of the same Gauss--Manin connection for suitable rank-one
coefficients and sufficiently large \(|\kappa|\), where \(\kappa\) is the
KZ parameter. Comparing residues realizes the dual KZ connection on the
top cohomology of \(\kk_{A,U}\) for every \(\kappa\ne0\)
(Corollary~\ref{c:dk-kz}). Using \cite{BBM,BFM}, we then realize a class of
reduced dual KZ connections by middle convolution followed by a character twist.

For a finite-dimensional simple complex Lie algebra \(\mathfrak g\), fix a
nondegenerate invariant symmetric form and denote the induced form on weights
by \((\, ,\, )\). Write \(L(\nu)\) for the irreducible module of dominant
integral highest weight \(\nu\) and put
\(L_{\boldsymbol\Lambda}\coloneqq\bigotimes_{i\in A}L(\Lambda_i)\) for a
family of such weights.

The tensor Casimir \(\bar\Omega_{ij}\) on factors \(i,j\) of \(L_{\boldsymbol\Lambda}\)
acts by postcomposition on each multiplicity space
\(\operatorname{Hom}_{\mathfrak g}(L(\mu),L_{\boldsymbol\Lambda})\).
On its dual, the \emph{reduced dual KZ connection} over \(\operatorname{Conf}_A\) is
\[
 (\bar\nabla_\kappa^{\rm KZ})^\vee\coloneqq
 d+\frac1\kappa\sum_{\{i,j\}\subseteq A}\bar\Omega_{ij}^{\mathsf t}\,d\log(z_i-z_j)
 \qquad(\kappa\in\C^\times).
\]

\begin{introthm}[The reduced dual KZ connection, Corollary~\ref{c:reduced-kz}]\label{t:intro-kz}
Let \(\mathfrak g\) be a finite-dimensional simple complex Lie algebra with
simple roots \(\alpha_1,\ldots,\alpha_r\), and let \((\Lambda_i)_{i\in A}\)
be dominant integral weights. Assume that \(|A|\ge2\) and that
\(\mu\coloneqq\sum_{i\in A}\Lambda_i-\sum_{p=1}^r\alpha_p\) is dominant integral.
Choose distinct \(d_1,\ldots,d_r\in A\) such that
\[
 (\alpha_p,\Lambda_{d_q})=0\quad(p\ne q),\qquad
 (\alpha_p,\Lambda_{d_p})\ne0\quad(1\le p\le r).
\]
Put \(I\coloneqq\{d_1,\ldots,d_r\}\). For each \(\kappa\in\C^\times\),
define weights \(\mathbf a\), a character \(\chi\) of \(\talg_A\)
and a one-dimensional \(\talg_A\)-module \(V\) by
\[
 \begin{aligned}
 a_{d_p}&\coloneqq\frac{(\alpha_p,\Lambda_{d_p})}{\kappa},
 &\chi(t_{ij})&\coloneqq-\frac{(\Lambda_i,\Lambda_j)}{\kappa},\\[3pt]
 t_{d_pd_q}|_V&\coloneqq-\frac{(\alpha_p,\alpha_q)}{\kappa}\quad(p\ne q),
 &t_{d_ps}|_V&\coloneqq\frac{(\alpha_p,\Lambda_s)}{\kappa}\quad(s\notin I),
 \end{aligned}
\]
with all other generators acting by zero on \(V\).
Let \(\C_\chi\) be the line with character \(\chi\).
Then the connection associated with
\[
 \mc_{I,\mathbf a}(V)\otimes\C_\chi
\]
is horizontally isomorphic to the reduced dual KZ connection on
\(\operatorname{Hom}_{\mathfrak g}(L(\mu),L_{\boldsymbol\Lambda})^\vee\).
Moreover, \(\mc_{I,\mathbf a}(V)\) is irreducible or zero.
\end{introthm}

The matching condition on the pairings holds when each \(\Lambda_{d_p}\) is the \(p\)-th fundamental
weight \(\varpi_p\). For \(\mathfrak{sl}_3\), taking
\((\Lambda_1,\Lambda_2,\Lambda_3)=(\varpi_1,\varpi_2,\varpi_1)\)
and \((d_1,d_2)=(1,2)\) gives a rank-two reduced system inside the
rank-six dual KZ system (Example~\ref{e:kz-two-directions}).

\setlength{\abovedisplayskip}{8pt plus 3pt minus 6pt}
\setlength{\belowdisplayskip}{8pt plus 3pt minus 6pt}
\section{Lie algebra cohomology and the Gauss--Manin connection}\label{s:aomoto-comparison}
Consider the configuration space of \(r\) labelled points in a punctured plane.
As the punctures vary, the cohomology of this space with local coefficients
carries a Gauss--Manin connection. Under fibrewise nonresonance we realize
this connection on Lie algebra cohomology (Theorem~\ref{t:gm-comparison})
by computing the quotient action on relative Aomoto cochains.

\subsection{The fibre arrangement and its holonomy Lie algebra}\label{s:relative-aomoto}
Let \(T\) be a finite set of labels, with coordinates \((x_p)_{p\in T}\)
on \(\C^T\). The \emph{braid arrangement} on \(T\) consists of the
hyperplanes \(x_p=x_q\), one for each unordered pair of distinct labels
\(p,q\in T\). Its complement is the configuration space of points in the
plane labelled by \(T\),
\[
 \operatorname{Conf}_T
 \coloneqq\C^T\setminus\bigcup_{\{p,q\}\subseteq T}\{x_p=x_q\}
 =\{x\in\C^T\mid x_p\ne x_q\text{ for }p\ne q\}.
\]
For disjoint finite sets \(A,U\) with \(A\ne\varnothing\), put \(r\coloneqq|U|\).
The forgetful projection
\[
 \pi\colon X\coloneqq\operatorname{Conf}_{A\sqcup U}
       \longrightarrow Z\coloneqq\operatorname{Conf}_A,
       \qquad (x,z)\longmapsto z
\]
has \emph{retained labels} \(i\in A\) and \emph{forgotten labels} \(u\in U\).
On the fibre over \(z=(z_i)_{i\in A}\), the points \(z_i\) are fixed.
In the configuration \(x=(x_u)_{u\in U}\), each \emph{moving point} \(x_u\)
has forgotten label \(u\). These terms refer to the projection under consideration.
The \emph{discriminantal arrangement} \(\mathcal H_z\) of Schechtman and
Varchenko~\cite[(5.1.2)--(5.1.3)]{SV} consists of the hyperplanes
\[
 H_{uv}(z)\coloneqq\{x\in\C^U\mid x_u=x_v\},\qquad
 H_{ui}(z)\coloneqq\{x\in\C^U\mid x_u=z_i\}
\]
for distinct \(u,v\in U\) and for \(u\in U,\ i\in A\), respectively. Thus
\[
 X_z\coloneqq\pi^{-1}(z)\cong\C^U\setminus\bigcup_{H\in\mathcal H_z}H,
 \qquad i_z\colon X_z\hookrightarrow X,\quad x\longmapsto(x,z).
\]
We use a tilde for logarithmic forms on \(X\). With \(d\log g\coloneqq dg/g\), put
\[
 \begin{aligned}
 \widetilde\omega_{ij}&\coloneqq d_X\log(z_i-z_j),&
 \widetilde\omega_{ui}&\coloneqq d_X\log(x_u-z_i),&
 \widetilde\omega_{uv}&\coloneqq d_X\log(x_u-x_v).
 \end{aligned}
\]
Here \(i,j\in A\) and \(u,v\in U\). Each pair of subscripts is unordered
and consists of distinct labels. On the base and the fibre, respectively, put
\[
 \begin{aligned}
 \text{on }Z\colon\quad
 \omega_{ij}&\coloneqq d_Z\log(z_i-z_j),
 &\pi^*\omega_{ij}&=\widetilde\omega_{ij},\\
 \text{on }X_z\colon\quad
 \omega_{ui}&\coloneqq i_z^*\widetilde\omega_{ui}
 =\frac{dx_u}{x_u-z_i},
 &\omega_{uv}&\coloneqq i_z^*\widetilde\omega_{uv}
 =\frac{dx_u-dx_v}{x_u-x_v}.
 \end{aligned}
\]
Since the \(z_i\) are constant on \(X_z\), \(i_z^*\widetilde\omega_{ij}=0\).
For \(H=H_{pq}(z)\in\mathcal H_z\) we also write \(\omega_H\coloneqq\omega_{pq}\).

We realize the \emph{Orlik--Solomon algebras} \(A^\bullet(X)\), \(A^\bullet(Z)\)
and \(A^\bullet(X_z)\) as the graded \(\C\)-algebras generated under exterior
product by the respective logarithmic forms above. The algebra
\(A^\bullet(X_z)=i_z^*A^\bullet(X)\) is the \emph{relative Orlik--Solomon algebra}
for \(\pi\).
Order \(A\sqcup U\) with \(A\) first. Arnol'd's logarithmic basis on \(X\)
\cite{Arnold} and its restriction to the fibre \cite[Prop.~1.3]{CohenDisc}
give
\begin{equation}\label{eq:ordered-fibre-monomials}
\begin{aligned}
 A^q(X)
 &=\bigoplus_{\substack{i_a,j_a\in A\sqcup U,\ i_a<j_a\\ j_1<\cdots<j_q}}
     \C\,(\widetilde\omega_{i_1j_1}\wedge\cdots\wedge\widetilde\omega_{i_qj_q}),\\
 A^q(X_z)
 &=\bigoplus_{\substack{i_a\in A\sqcup U,\ j_a\in U,\ i_a<j_a\\ j_1<\cdots<j_q}}
     \C\,(\omega_{i_1j_1}\wedge\cdots\wedge\omega_{i_qj_q}).
\end{aligned}
\end{equation}
Every other basis monomial on \(X\) contains a factor pulled back from \(Z\).
Thus restriction induces the isomorphism of graded algebras
\begin{equation}\label{eq:relative-os-kz}
 A^\bullet(X)/\langle\pi^*A^1(Z)\rangle
     \xrightarrow{\ \sim\ }A^\bullet(X_z),\qquad
 [\alpha]\longmapsto i_z^*\alpha .
\end{equation}

A \emph{flat} of a hyperplane arrangement is a nonempty intersection of a
subfamily of its hyperplanes, with the empty subfamily giving the ambient space.
The flats of the braid arrangement on \(T\) correspond to partitions \(\mathcal P\) of \(T\).
The corresponding flat is defined by the equalities \(x_p=x_q\) for all
\(p,q\) in each block of \(\mathcal P\) and has codimension \(|T|-|\mathcal P|\).
For \(T=A\sqcup U\), the \(z_i\) are pairwise distinct, so intersection
with the slice \(\C^U\times\{z\}\) gives the bijection
\cite[\S5.6, (5.6.1)--(5.6.3), pp.~165--166]{SV}
\[
 \begin{gathered}
 \left\{\mathcal P\text{ a partition of }A\sqcup U\mid
         |C\cap A|\le1\text{ for all }C\in\mathcal P\right\}
 \xrightarrow{\ \sim\ }\{L\mid L\text{ is a flat of }\mathcal H_z\},\\
 \mathcal P\longmapsto \bigcap_{C\in\mathcal P}\ \bigcap_{\{p,q\}\subseteq C} H_{pq}(z).
 \end{gathered}
\]
In the partition corresponding to \(L\), two labels lie in the same block
precisely when their coordinates agree on \(L\times\{z\}\).

\begin{defn}[Holonomy Lie algebra of a hyperplane arrangement]\label{d:fibre-holonomy}
Let \(\mathcal H\) be a finite arrangement of hyperplanes in a complex affine
space. Its \emph{holonomy Lie algebra} \(\mathfrak h(\mathcal H)\) is the
complex Lie algebra with one generator \(e_H\) of degree one for each
\(H\in\mathcal H\), subject to the \emph{holonomy relations}
\[
 \left[e_H,\sum_{\substack{H'\in\mathcal H\\ L\subseteq H'}}e_{H'}\right]=0
\]
for every codimension-two flat \(L\) of \(\mathcal H\) and every
\(H\in\mathcal H\) containing \(L\).
\end{defn}

This is Kohno's affine presentation of Chen's holonomy Lie algebra
\cite[\S2, proof of Prop.~2.1]{Kohno83}. In the projective presentation the
generator for the hyperplane at infinity equals \(-\sum_{H\in\mathcal H}e_H\)
and may be eliminated. For the complement \(Y\) of \(\mathcal H\), write
\(\mathfrak h(Y)\coloneqq\mathfrak h(\mathcal H)\). In particular,
\(\mathfrak h(X_z)=\mathfrak h(\mathcal H_z)\) for the discriminantal arrangement.

\begin{defn}[Drinfeld--Kohno Lie algebra]\label{d:DK}
For a finite set \(T\), the \emph{Drinfeld--Kohno Lie algebra} \(\talg_T\)
is the complex Lie algebra with a generator \(t_{pq}=t_{qp}\) for each
unordered pair of distinct labels in \(T\), subject to the relations
\begin{equation}\label{eq:DK}
 [t_{ij},t_{kl}]=0,\qquad [t_{ij},t_{ik}+t_{jk}]=0 ,
\end{equation}
where \(i,j,k,l\) are distinct in the first relation and \(i,j,k\) in the second.
Give each \(t_{pq}\) degree one and let \((\talg_T)_d\) be the span of the
Lie monomials of length \(d\), counting generators with multiplicity.
Since \eqref{eq:DK} is homogeneous of degree two, we have
\[
 \talg_T=\bigoplus_{d\ge1}(\talg_T)_d,\qquad
 [(\talg_T)_d,(\talg_T)_e]\subseteq(\talg_T)_{d+e},\qquad
 (\talg_T)_1=\bigoplus_{\{p,q\}\subseteq T}\C\,t_{pq}.
\]
\end{defn}

For the braid arrangement, Kohno's presentation \cite[Lem.~4.2]{Kohno}
gives the DK relations \eqref{eq:DK} and hence
\[
 \mathfrak h(\operatorname{Conf}_T)=\talg_T,\qquad
 e_{\{x_p=x_q\}}\longmapsto t_{pq}.
\]
On holonomy Lie algebras, \(\pi\colon(x,z)\mapsto z\) induces the \emph{forgetful projection}
\[
 p_U\coloneqq\pi_*\colon\talg_{A\sqcup U}\longrightarrow\talg_A,
 \qquad
 p_U(t_{pq})=
 \begin{cases}
   t_{pq}, & p,q\in A,\\
   0,      & \{p,q\}\cap U\ne\varnothing .
 \end{cases}
\]
Indeed, in degree one \(\pi_*\) is dual to the pullback
\(\pi^*\omega_{ij}=\widetilde\omega_{ij}\) for distinct \(i,j\in A\).
Since \(p_U\) sends each degree-one generator to itself or to zero, it
preserves the grading of Definition~\ref{d:DK}. Its kernel is the graded ideal
\[
 \kk_{A,U}\coloneqq\Ker p_U,\qquad
 (\kk_{A,U})_d\coloneqq\kk_{A,U}\cap(\talg_{A\sqcup U})_d\qquad(d\ge1).
\]
When the pair \((A,U)\) is fixed, we abbreviate \(\kk_{A,U}\) to \(\kk\) in the computations of this section.
For \(H=H_{pq}(z)\) in \(\mathcal H_z\), put \(t_H\coloneqq t_{pq}\in\kk_{A,U}\).

For a single forgotten label \(u\) and retained label set \(B\), write
\[
 \mathfrak f_u\coloneqq\kk_{B,\{u\}}
 =\Ker\bigl(\talg_{B\sqcup\{u\}}\longrightarrow\talg_B\bigr).
\]

\begin{lem}[Holonomy Lie algebras of the forgetful fibration]\label{l:fibre-holonomy}
The inclusion \(i_z\) and the projection \(\pi\) induce the split exact sequence of graded Lie algebras
\[
 0\longrightarrow\mathfrak h(\mathcal H_z)
 \xrightarrow{\ (i_z)_*\ }\talg_{A\sqcup U}
 \xrightarrow{\ p_U\ }\talg_A\longrightarrow0 .
\]
In particular, \((i_z)_*\) identifies \(\mathfrak h(\mathcal H_z)\) with
\(\kk_{A,U}\) by \(e_H\mapsto t_H\), with
\((\kk_{A,U})_1=\bigoplus_{H\in\mathcal H_z}\C\,t_H\).
The section sends \(t_{ij}\) to \(t_{ij}\) for \(i,j\in A\).
For a single forgotten label \(u\), \(\mathfrak f_u\) is freely generated
by the \(t_{us}\), \(s\in B\).
\end{lem}
\begin{proof}
Order \(U=\{u_1,\ldots,u_r\}\), put \(T_k\coloneqq A\sqcup\{u_1,\ldots,u_k\}\),
and let \(X_{k,z}\) be the fibre of \(\operatorname{Conf}_{T_k}\to Z\) over \(z\).
Forgetting \(u_k\) in either space has fibre a line punctured at the coordinates
indexed by \(T_{k-1}\). For these towers of fibre-type arrangements,
\cite[Thm.~4.5]{CCX} gives a free Lie ideal at each step in the
graded Lie algebra of the lower central series of the fundamental group.
Its presentation in \cite[Thm.~4.7]{CCX} is precisely the presentation of
Definition~\ref{d:fibre-holonomy}. Over \(\C\) this gives
\[
 \talg_{T_k}\cong\mathfrak f_{u_k}\rtimes\talg_{T_{k-1}},
 \qquad
 \mathfrak h(X_{k,z})\cong\mathfrak f_{u_k}\rtimes\mathfrak h(X_{k-1,z}),
\]
where \(\mathfrak f_{u_k}\) is free on
\(t_{u_ks}\) for \(s\in T_{k-1}\).
The inclusion \(X_{k,z}\hookrightarrow\operatorname{Conf}_{T_k}\) identifies
the two free ideals generator by generator, sending \(e_{H_{u_ks}(z)}\) to
\(t_{u_ks}\) by restriction of logarithmic forms. Since the inclusions commute
with forgetting \(u_k\) and \(X_{0,z}\) is a point, induction identifies
\(\mathfrak h(\mathcal H_z)\) with \(\kk_{A,U}\) via \((i_z)_*\).
The generators \(t_{ij}\) with \(i,j\in A\) satisfy \eqref{eq:DK} in
\(\talg_{A\sqcup U}\), giving the stated section.
\end{proof}

\subsection{The Orlik--Solomon algebra and cohomology with trivial coefficients}\label{s:ce-aomoto}
Write \(D^\vee\coloneqq\operatorname{Hom}_{\C}(D,\C)\).

\begin{defn}[Chevalley--Eilenberg chains and cochains]\label{d:ce-coefficients}
Let \(\mathfrak g\) be a complex Lie algebra. For a right
\(U(\mathfrak g)\)-module \(M\), the Chevalley--Eilenberg chains are
\(C_q^{\rm CE}(\mathfrak g,M)\coloneqq M\otimes_{\C}\bigwedge^q\mathfrak g\),
with boundary
\[
 \begin{aligned}
 \partial_{\rm CE}(m\otimes x_1\wedge\cdots\wedge x_q)
 &\coloneqq \sum_{i=1}^q(-1)^{i-1}m x_i\otimes\bigwedge_{k\ne i}x_k\\
 &\quad+\sum_{1\le i<j\le q}(-1)^{i+j}m\otimes[x_i,x_j]
              \wedge\bigwedge_{k\notin\{i,j\}}x_k .
 \end{aligned}
\]
The remaining factors retain their original order. In
\(C_\bullet^{\rm CE}(\mathfrak g,U(\mathfrak g))\) we always use the right
regular action for the boundary. Left multiplication on the first factor and
the usual augmentation in degree zero make this a free resolution of
the trivial left \(U(\mathfrak g)\)-module \(\C\).

For a left \(\mathfrak g\)-module \((N,\rho)\), put
\(n\cdot x\coloneqq-\rho(x)n\) for \(x\in\mathfrak g\). We use the conventions
\[
 \begin{aligned}
 C_q^{\rm CE}(\mathfrak g,N)
 &\coloneqq N\otimes_{U(\mathfrak g)}C_q^{\rm CE}(\mathfrak g,U(\mathfrak g))
 \cong\bigwedge^q\mathfrak g\otimes_{\C}N,\\
 C_{\rm CE}^q(\mathfrak g,N)
 &\coloneqq\operatorname{Hom}_{U(\mathfrak g)}
      \bigl(C_q^{\rm CE}(\mathfrak g,U(\mathfrak g)),N\bigr)
 \cong\operatorname{Hom}_{\C}\!\left(\bigwedge^q\mathfrak g,N\right).
 \end{aligned}
\]
The boundary for left coefficients is \(-\id_N\otimes\partial_{\rm CE}\),
so \(x\otimes n\mapsto\rho(x)n\) in degree one. The coboundary is
\(d_{\rm CE}f\coloneqq f\circ\partial_{\rm CE}\) on the free resolution.
For the dual action \(\rho^\vee(x)\lambda\coloneqq-\lambda\circ\rho(x)\),
evaluation gives
\[
 C_{\rm CE}^q(\mathfrak g,N^\vee)\cong C_q^{\rm CE}(\mathfrak g,N)^\vee,
 \qquad
 \langle\partial c,f\rangle=-\langle c,d_{\rm CE}f\rangle ,
\]
where \(c\in C_q^{\rm CE}(\mathfrak g,N)\), \(\partial\) is the boundary for left coefficients and
\(f\in C_{\rm CE}^{q-1}(\mathfrak g,N^\vee)\).

\end{defn}
We write \(H_q(\mathfrak g,N)\) and \(H^q(\mathfrak g,N)\) for the homology
and cohomology of these complexes.

\paragraph{From logarithmic forms to Lie algebra cohomology.}
The forms \(\omega_H\) span \(A^1(X_z)\) and have Poincar\'e residues
\(\operatorname{Res}_{H'}\omega_H=\delta_{H,H'}\). Their dual basis
corresponds to the generators \(e_H\mapsto t_H\) of Lemma~\ref{l:fibre-holonomy}.
Dualizing multiplication \(\wedge\colon\bigwedge^q A^1(X_z)\to A^q(X_z)\) gives
\begin{equation}\label{eq:os-dual-to-ce}
 \begin{aligned}
 j_1^{A,U}\colon A^1(X_z)^\vee
   &\xrightarrow{\sim}\kk_1\hookrightarrow\kk,
   \qquad \ell\longmapsto\sum_{H\in\mathcal H_z}\ell(\omega_H)t_H,\\
 j_q^{A,U}\colon A^q(X_z)^\vee
   &\xrightarrow{\ (\wedge)^\vee\ }\bigwedge^q\bigl(A^1(X_z)^\vee\bigr)
      \xrightarrow{\ \bigwedge^qj_1^{A,U}\ }\bigwedge^q\kk .
 \end{aligned}
\end{equation}
We write \(j_q\coloneqq j_q^{A,U}\) when the label sets are fixed, with \(j_0\coloneqq\id_{\C}\).
For any total order on \(\mathcal H_z\),
\[
 j_q\ell=\sum_{H_1<\cdots<H_q}
 \ell(\omega_{H_1}\wedge\cdots\wedge\omega_{H_q})\,
 t_{H_1}\wedge\cdots\wedge t_{H_q}\in\bigwedge^q\kk_1 .
\]
For a Chevalley--Eilenberg cochain
\(f\colon\bigwedge^q\kk\to\C\), write \(j_q^*f\coloneqq f\circ j_q\in A^q(X_z)\).

\begin{prop}[Cohomology ring of the fibre Lie algebra]\label{p:constant-os}
For the trivial module \(\C\), the maps \eqref{eq:os-dual-to-ce} induce
\begin{equation}\label{eq:constant-os}
 \begin{gathered}
 A^q(X_z)^\vee\xrightarrow{\ \sim\ }H_q(\kk,\C),
     \qquad \ell\longmapsto[j_q\ell],\\
 \operatorname{Ext}^\bullet_{U(\kk)}(\C,\C)
     =H^\bullet(\kk,\C)\xrightarrow[\ H(j_\bullet^*)\ ]{\ \sim\ }A^\bullet(X_z) .
 \end{gathered}
\end{equation}
The second is an isomorphism of graded algebras for the Yoneda product and
the exterior product, respectively.
\end{prop}

To prove the proposition we compare two free resolutions of \(\C\).
For each \(H\in\mathcal H_z\), the dual of left
multiplication by \(\omega_H\) is
\[
 m_H^\vee\colon A^q(X_z)^\vee\longrightarrow A^{q-1}(X_z)^\vee,
 \qquad (m_H^\vee\ell)(\xi)\coloneqq\ell(\omega_H\wedge\xi).
\]
The span of the defining quadratic relations in Definition~\ref{d:fibre-holonomy}
is the image of the dual of \(\bigwedge^2 A^1(X_z)\to A^2(X_z)\)
under \(e_H\wedge e_{H'}\mapsto[e_H,e_{H'}]\)
\cite[\S2, proof of Prop.~2.1]{Kohno83}. In particular,
\begin{equation}\label{eq:holonomy-relation}
 \sum_{\{H,H'\}\subseteq\mathcal H_z}
    (\omega_H\wedge\omega_{H'})\otimes[t_H,t_{H'}]=0
      \qquad\text{in }A^2(X_z)\otimes\kk .
\end{equation}
In each summand both factors change sign if the two hyperplanes are interchanged.

\begin{lem}[The Aomoto--Kohno resolution of the fibre]\label{l:fibre-koszul}
A free resolution of \(\C\) as a left \(U(\kk)\)-module is given by
\[
 P_q\coloneqq U(\kk)\otimes A^q(X_z)^\vee,\qquad
 \partial_P(a\otimes\ell)
    \coloneqq\sum_{H\in\mathcal H_z}a\,t_H\otimes m_H^\vee\ell\quad(q\ge1),
\]
with the usual augmentation \(P_0=U(\kk)\to\C\).
The maps \(\id\otimes j_q\) form a chain homotopy equivalence
\(P_\bullet\to C_\bullet^{\rm CE}(\kk,U(\kk))\) lifting \(\id_{\C}\).
\end{lem}
For the full braid arrangement, Kohno constructs this resolution and deduces
the constant-coefficient comparison \cite[Thm.~4.4 and Cor.~4.6]{Kohno}.
Shelton and Yuzvinsky prove exactness for central supersolvable arrangements
\cite[Cor.~4.7]{SY}. We give a direct proof for the fibres of the forgetful projection.
\begin{proof}
\emph{Compatibility with the differentials.}
For \(\ell\in A^q(X_z)^\vee\) and \(H_1<\cdots<H_q\), the coefficient of
\(t_{H_i}\otimes\bigwedge_{k\ne i}t_{H_k}\) in the first sum of
\(\partial_{\rm CE}(1\otimes j_q\ell)\) is
\[
 (-1)^{i-1}\ell(\omega_{H_1}\wedge\cdots\wedge\omega_{H_q})
 =\ell\!\left(\omega_{H_i}\wedge\bigwedge_{k\ne i}\omega_{H_k}\right)
 =(m_{H_i}^\vee\ell)\!\left(\bigwedge_{k\ne i}\omega_{H_k}\right).
\]
Thus, by \eqref{eq:os-dual-to-ce} in degree \(q-1\) and
\(\omega_H\wedge\omega_H=0\), the first sum is
\[
 \sum_H t_H\otimes j_{q-1}(m_H^\vee\ell)
       =(\id\otimes j_{q-1})\partial_P(1\otimes\ell).
\]

The bracket sum in \(\partial_{\rm CE}(1\otimes j_q\ell)\) vanishes by the holonomy
relation. For \(q\ge2\), fix the remaining \(q-2\) hyperplanes and let \(\xi\)
be the product of their forms in the chosen order. Applying
\(\alpha\mapsto\ell(\alpha\wedge\xi)\) to \eqref{eq:holonomy-relation} gives
\[
 \sum_{\{H,H'\}\subseteq\mathcal H_z}
       \ell(\omega_H\wedge\omega_{H'}\wedge\xi)[t_H,t_{H'}]=0 .
\]
For \(q=1\) the bracket sum is empty. Together the two computations give
\(\partial_{\rm CE}(\id\otimes j_q)=(\id\otimes j_{q-1})\partial_P\) by \(U(\kk)\)-linearity.
Since exterior multiplication onto \(A^q(X_z)\) is surjective, \(j_q\) is
injective by \eqref{eq:os-dual-to-ce}. Hence \(\partial_{\rm CE}^2=0\) implies \(\partial_P^2=0\).

\emph{Reduction to one forgotten point.}
Write \(P_\bullet(A,U)\) for the complex above ending in \(P_0=U(\kk)\),
without the augmentation. We show that forgetting one point induces
a quasi-isomorphism.
In degree \(q\), identify \(a\otimes\ell\) with the map
\(f\colon A^q(X_z)\to U(\kk)\), \(\xi\mapsto\ell(\xi)a\). In these coordinates
\[
 (\partial_P f)(\xi)=\sum_{H\in\mathcal H_z}f(\omega_H\wedge\xi)t_H .
\]

To construct the chain map for forgetting \(u\in U\), put
\(U'\coloneqq U\setminus\{u\}\) and \(S\coloneqq A\sqcup U'\).
Let \(B^\bullet\subseteq A^\bullet(X_z)\) be the pullback of the
Orlik--Solomon algebra of the fibre of \(\operatorname{Conf}_S\to Z\) over \(z\).
Taking \(u\) last in \eqref{eq:ordered-fibre-monomials} gives
\[
 A^q(X_z)=B^q\oplus\bigoplus_{s\in S}\omega_{us}\wedge B^{q-1},
 \qquad B^{-1}\coloneqq0 .
\]
Restriction to the first summand followed by projection of coefficients gives a surjection
\[
 \Pi_q\colon P_q(A,U)\longrightarrow P_q(A,U'),\qquad
 f\longmapsto\bigl(B^q\xrightarrow{\,f|_{B^q}\,}U(\kk)\longrightarrow U(\kk_{A,U'})\bigr).
\]
In the formula for \(\partial_P f\), projection kills the terms with \(t_{us}\)
and the remaining terms give the differential for \(U'\). Thus \(\Pi_\bullet\)
is a surjective chain map, and it suffices to prove that its kernel is exact.

\emph{Exactness of \(\Ker\Pi_\bullet\).}
Fix a cycle \(f\in\Ker\Pi_q\). To construct \(h\in\Ker\Pi_{q+1}\) with
\(\partial_P h=f\), we need the unique expansion of \(f(\beta)\) for \(\beta\in B^q\).
By definition of \(\Pi_q\), these values lie in \(\Ker\bigl(U(\kk)\to U(\kk_{A,U'})\bigr)\).
Restricting the split projection \(\talg_{S\sqcup\{u\}}\to\talg_S\)
of Lemma~\ref{l:fibre-holonomy} gives
\(\kk=\mathfrak f_u\rtimes\kk_{A,U'}\), with \(\mathfrak f_u\) free on the
\(t_{us}\), \(s\in S\).
The algebra \(U(\mathfrak f_u)\) is the free associative algebra on these generators.
By the Poincar\'e--Birkhoff--Witt theorem, the words in the \(t_{us}\) form a
basis of \(U(\kk)\) as a left \(U(\kk_{A,U'})\)-module. The projection takes
the coefficient of the empty word. Grouping the nonempty words by their last letter gives
\[
 \mu\colon\bigoplus_{s\in S}U(\kk)\xrightarrow{\ \sim\ }\Ker\bigl(U(\kk)\to U(\kk_{A,U'})\bigr),
 \qquad (a_s)_{s\in S}\longmapsto\sum_{s\in S}a_s t_{us}.
\]

The coefficients in \(\mu^{-1}(f(\beta))\) determine \(h\) so that
\(\partial_P h=f\) on \(B^q\). On the summands of \(A^{q+1}(X_z)\), set
\[
 h|_{B^{q+1}}\coloneqq0,\qquad
 \bigl(h(\omega_{us}\wedge\beta)\bigr)_{s\in S}
      \coloneqq\mu^{-1}(f(\beta))\quad(\beta\in B^q).
\]
These prescriptions are linear in \(\beta\) and give \(h\in\Ker\Pi_{q+1}\).
Since \(h\) vanishes on \(B^{q+1}\), applying \(\mu\) gives
\[
 (\partial_P h)(\beta)=\sum_{s\in S}h(\omega_{us}\wedge\beta)t_{us}=f(\beta).
\]

On the remaining summands \(\omega_{us}\wedge B^{q-1}\), the equality
\(\partial_P h=f\) follows from the cycle condition. The cycle
\(g\coloneqq f-\partial_P h\) vanishes on \(B^q\). For \(q\ge1\) and
\(\gamma\in B^{q-1}\), every term with \(\omega_H\in B^1\) in
\((\partial_Pg)(\gamma)\) vanishes because \(\omega_H\wedge\gamma\in B^q\). Hence
\[
 0=(\partial_Pg)(\gamma)=\sum_{s\in S}g(\omega_{us}\wedge\gamma)t_{us}.
\]
Injectivity of \(\mu\) forces each coefficient \(g(\omega_{us}\wedge\gamma)\)
to vanish. For \(q=0\) there are no remaining summands. Thus \(f=\partial_P h\)
on all of \(A^q(X_z)\), proving exactness of \(\Ker\Pi_\bullet\).

\emph{The augmentation and the homotopy equivalence.}
Each \(\Pi_\bullet\) is now a quasi-isomorphism. Forgetting the labels in \(U\)
in succession gives a quasi-isomorphism \(P_\bullet(A,U)\to P_\bullet(A,\varnothing)=\C[0]\).
Its degree-zero map is the usual augmentation \(U(\kk)\to\C\), so the augmented
complex is exact. Since each \(P_q\) is free, \(P_\bullet\) resolves \(\C\).
Finally, \(j_0=\id_\C\), so \(\id\otimes j_\bullet\) lifts \(\id_\C\) between
free resolutions and is therefore a chain homotopy equivalence.
\end{proof}

\begin{proof}[Proof of Proposition~\ref{p:constant-os}]
The entries of \(\partial_P\) lie in the augmentation ideal. Applying
\(\C\otimes_{U(\kk)}-\) to \(\id\otimes j_\bullet\) therefore gives the first
isomorphism in \eqref{eq:constant-os}.
Applying \(\operatorname{Hom}_{U(\kk)}(-,\C)\) gives the cochain homotopy equivalence
\(j_\bullet^*\colon C_{\rm CE}^\bullet(\kk,\C)\to(A^\bullet(X_z),0)\).
In degree \(q\) it is the composite
\[
 \operatorname{Hom}_{\C}(\bigwedge^q\kk,\C)
 \xrightarrow{\ \res\ }\bigwedge^q(\kk_1^\vee)
 \simeq\bigwedge^q A^1(X_z)
 \xrightarrow{\ \wedge\ }A^q(X_z) .
\]
Both restriction and exterior multiplication preserve products, so
\[
 j_{p+q}^*(f\wedge g)=j_p^*f\wedge j_q^*g .
\]
Let \(\Delta_{p,q}\) denote the \((p,q)\)-component of the shuffle
diagonal on \(C_\bullet^{\rm CE}(\kk,U(\kk))\) \cite[Ex.~7.3.8]{Weibel}.
For a \(q\)-cocycle \(g\), the maps \((\id\otimes g)\Delta_{p,q}\)
commute with the boundary since the diagonal is a chain map.
They lift \(g\), as composition with the augmentation at \(p=0\) gives \(g\).
Thus for a \(p\)-cocycle \(f\), the Yoneda product \([f][g]\) is represented by
\[
 f\circ(\id\otimes g)\Delta_{p,q}=(f\otimes g)\Delta_{p,q}=f\wedge g .
\]
\end{proof}

Writing \(\Omega^\bullet_{\rm dR}(X_z)\) for the smooth complex-valued forms, we obtain quasi-isomorphisms
of commutative differential graded algebras
\[
 C_{\rm CE}^\bullet(\kk,\C)\xrightarrow{\ j_\bullet^*\ }
 (A^\bullet(X_z),0)\lhook\joinrel\longrightarrow\Omega^\bullet_{\rm dR}(X_z).
\]
The right arrow is Brieskorn's comparison \cite[Lem.~5]{Brieskorn}.
For the ring presentation see \cite[Thm.~5.2]{OS} in the central case
and \cite[\S1.1, (1.1) and Thm.~1.2]{CohenDisc} for the discriminantal fibre.
In degree one, the functional dual to \(t_H\) on \(\kk_1\), extended
by zero in higher internal degrees, represents the class mapped to \(\omega_H\).

\subsection{Relative Aomoto complexes and cohomology with coefficients}\label{s:kernel-comparison}
Let \((N,\rho)\) be a left \(\kk\)-module.

\begin{defn}[Relative Aomoto complexes]
The relative Aomoto cochain and chain complexes of \((N,\rho)\) are given by
\begin{equation}\label{eq:relative-aomoto}
 \begin{aligned}
 C_\rho^q&\coloneqq A^q(X_z)\otimes N,
 &d_\rho^{\rm rel}(\xi\otimes n)&\coloneqq
       \sum_{H\in\mathcal H_z}(\omega_H\wedge\xi)\otimes\rho(t_H)n,\\
 C_q(\rho)&\coloneqq A^q(X_z)^\vee\otimes N,
 &\partial_\rho(\ell\otimes n)&\coloneqq
       \sum_{H\in\mathcal H_z}m_H^\vee\ell\otimes\rho(t_H)n .
 \end{aligned}
\end{equation}
The boundary is zero in degree zero. For fixed \((N,\rho)\),
\eqref{eq:relative-os-kz} identifies these complexes as \(z\) varies.
\end{defn}

For \(f\in C_{\rm CE}^q(\kk,N)\), the identification
\(\operatorname{Hom}_{\C}(A^q(X_z)^\vee,N)\cong A^q(X_z)\otimes N\) gives
\begin{equation}\label{eq:ce-evaluate}
 j_q^*f=f\circ j_q
  =\sum_{\substack{E\subseteq\mathcal H_z\\|E|=q}}
       (\omega_{H_1}\wedge\cdots\wedge\omega_{H_q})
           \otimes f(t_{H_1},\ldots,t_{H_q})
       \quad\text{in }A^q(X_z)\otimes N .
\end{equation}
For each \(E\) the same ordering \(H_1,\ldots,H_q\) is used in both
factors, so the summand is independent of that ordering.

For a connected commutative differential graded algebra with finite-dimensional
degree-one part, M\u{a}cinic, Papadima, Popescu and Suciu
\cite[Lem.~4.6]{MPPS} identify Aomoto cohomology with the cohomology of
the holonomy Lie algebra in degrees zero and one. For \(A^\bullet(X_z)\),
the resolution of Lemma~\ref{l:fibre-koszul} gives the comparison in every
degree, both for cohomology and for homology.

\begin{prop}[Comparison with Chevalley--Eilenberg complexes]\label{p:ce-aomoto}
For every \(\kk_{A,U}\)-module \((N,\rho)\) the maps in \eqref{eq:os-dual-to-ce} induce
the natural isomorphisms
\begin{equation}\label{eq:ce-aomoto}
 \begin{aligned}
 H^q(\kk_{A,U},N)&\xrightarrow[\ H^q(j_\bullet^*)\ ]{\ \sim\ }
       H^q(C_\rho^\bullet,d_\rho^{\rm rel}),\\
 H_q(C_\bullet(\rho),\partial_\rho)&\xrightarrow[\ H_q(j_\bullet\otimes\id_N)\ ]{\ \sim\ }
       H_q(\kk_{A,U},N).
 \end{aligned}
\end{equation}
Evaluation pairs \(C_q(\rho)\) with \(C_{\rho^\vee}^q\) and makes
\(\partial_\rho\) the negative adjoint of \(d_{\rho^\vee}^{\rm rel}\).
\end{prop}
\begin{proof}
Apply \(\operatorname{Hom}_{U(\kk)}(-,N)\) and \(N\otimes_{U(\kk)}-\)
to the homotopy equivalence \(\id\otimes j_\bullet\) of Lemma~\ref{l:fibre-koszul}.
Under
\[
 A^q(X_z)\otimes N\xrightarrow{\ \sim\ }\operatorname{Hom}_{U(\kk)}(P_q,N),
 \qquad \xi\otimes n\longmapsto(a\otimes\ell\mapsto\ell(\xi)\,a n),
\]
precomposition with \(\partial_P\) gives \(d_\rho^{\rm rel}\), and the
cochain map is \eqref{eq:ce-evaluate}. On chains we obtain
\(j_\bullet\otimes\id_N\) with source boundary \(\partial_\rho\), since
\(n\cdot t_H=-\rho(t_H)n\) and we negate both induced boundaries
as in Definition~\ref{d:ce-coefficients}.
For \(\ell\otimes n\in C_q(\rho)\) and
\(\xi\otimes\lambda\in C_{\rho^\vee}^{q-1}\) we have
\[
 \langle\partial_\rho(\ell\otimes n),\xi\otimes\lambda\rangle
   =\sum_H\ell(\omega_H\wedge\xi)\,\lambda(\rho(t_H)n)
   =-\langle\ell\otimes n,d_{\rho^\vee}^{\rm rel}(\xi\otimes\lambda)\rangle .
\]
\end{proof}

\subsection{Logarithmic connections and the total Aomoto complex}\label{s:total-aomoto}
For a smooth complex algebraic variety \(Y\), let \(\mathcal O_Y\) denote
the sheaf of holomorphic functions on \(Y\) in the analytic topology.

\begin{defn}[The category \(\mathrm{Pf}_T\)]\label{d:pfaff}
For a finite label set \(T\), objects of \(\mathrm{Pf}_T\) are trivial bundles
\(\mathcal O_{\operatorname{Conf}_T}\otimes_\C V\) with fixed trivialization,
\(\dim V<\infty\), and an integrable connection
\[
 \nabla\coloneqq d-\eta,\qquad
 \eta\coloneqq\sum_{\{p,q\}\subseteq T}\rho_{pq}\,d\log(x_p-x_q),
 \qquad \rho_{pq}=\rho_{qp}\in\operatorname{End}_\C(V).
\]
Horizontal sections satisfy the \emph{logarithmic Pfaffian system}
\(d\Phi=\eta\Phi\). Morphisms are constant bundle maps \(\id\otimes f\)
preserving the connections, equivalently \(\rho'_{pq}f=f\rho_{pq}\) for all pairs.
\end{defn}
By Kohno's criterion \cite[\S2, proof of Prop.~2.1]{Kohno83}, integrability
is equivalent to \eqref{eq:DK} for the residues \(\rho_{pq}\) of \(\eta\).
The residues of \(\nabla\) are \(-\rho_{pq}\). Thus we have the equivalence
\cite[Props.~4.5--4.6]{Hiroe}
\[
 \begin{aligned}
 \Xi_T\colon\mathrm{Pf}_T&\xrightarrow{\ \sim\ }\mathrm{Rep}_{\mathrm{fd}}(\talg_T),\\
 (\mathcal O_{\operatorname{Conf}_T}\otimes_\C V,d-\eta)&\longmapsto
 (V,t_{pq}\mapsto\rho_{pq}),\qquad \id\otimes f\longmapsto f .
 \end{aligned}
\]
Write \(\nabla_\rho\coloneqq d-\sum_{\{p,q\}\subseteq T}\rho(t_{pq})\,d\log(x_p-x_q)\)
for the connection of \(\Xi_T^{-1}(V,\rho)\).

Let \((N,\rho)\) be a \(\talg_{A\sqcup U}\)-module.

\begin{defn}[Total Aomoto complex]\label{d:total-aomoto}
The total Aomoto complex of \((N,\rho)\) is
\((A^\bullet(X)\otimes N,\widetilde d_\rho)\), where
\[
 \eta_\rho\coloneqq
 \sum_{\{a,b\}\subseteq A\sqcup U}\widetilde\omega_{ab}\otimes\rho(t_{ab}),
 \qquad
 \widetilde d_\rho\coloneqq\eta_\rho\wedge- .
\]
\end{defn}
The holonomy relations give \(\eta_\rho\wedge\eta_\rho=0\).
For finite-dimensional \(N\), the connections on \(X\) and \(X_z\) are
\[
 \nabla_\rho=d_X-\eta_\rho,\qquad
 i_z^*\nabla_\rho=d_{X_z}-\sum_{H\in\mathcal H_z}\omega_H\,\rho(t_H).
\]
Since the logarithmic forms are closed, the twisted de Rham differentials
on logarithmic forms are \(-\widetilde d_\rho\) and \(-d_\rho^{\rm rel}\),
respectively.

By \eqref{eq:relative-aomoto}, restriction to the fibre gives a surjective
map of complexes for any \(N\),
\[
 i_z^*\otimes\id_N\colon
 (A^\bullet(X)\otimes N,\widetilde d_\rho)
 \longrightarrow (C_\rho^\bullet,d_\rho^{\rm rel}).
\]
Lemma~\ref{l:lift-base-degree} computes the difference between the two
differentials under a degreewise section of this map.

Choose a total order on \(A\sqcup U\) with \(A\) first. On the ordered
basis of \(A^q(X_z)\) in \eqref{eq:ordered-fibre-monomials}, define
\[
 \begin{aligned}
 \lift_q\colon A^q(X_z)&\longrightarrow A^q(X),\\
 \omega_{i_1j_1}\wedge\cdots\wedge\omega_{i_qj_q}
 &\longmapsto
 \widetilde\omega_{i_1j_1}\wedge\cdots\wedge\widetilde\omega_{i_qj_q},
 \qquad i_a<j_a,\quad j_1<\cdots<j_q,\quad j_a\in U .
 \end{aligned}
\]
By construction \(i_z^*\lift_q=\id_{A^q(X_z)}\). Since \(A\) precedes \(U\), each
basis monomial on \(X\) splits uniquely after the factors with right
index in \(A\). This gives the multiplication isomorphism
\cite[Thm.~(3.8)]{Terao}
\begin{equation}\label{eq:base-degree-splitting}
 \bigoplus_{p+q=k}A^p(Z)\otimes A^q(X_z)\xrightarrow{\ \sim\ }A^k(X),
 \qquad \gamma\otimes\xi\longmapsto\pi^*\gamma\wedge \lift_q\xi .
\end{equation}
In \eqref{eq:base-degree-splitting} the summand indexed by \(p\) has
\emph{base degree} \(p\). On the basis \eqref{eq:ordered-fibre-monomials},
\[
 \operatorname{base\,degree}(\widetilde\omega_{i_1j_1}\wedge\cdots\wedge\widetilde\omega_{i_kj_k})
 =\#\{a:j_a\in A\}.
\]
For \(\{i,j\}\subseteq A\), let \(\operatorname{pr}_{ij}^q\colon A^{q+1}(X)\to A^q(X_z)\)
vanish in base degrees \(p\ne1\) and send
\(\widetilde\omega_{kl}\wedge \lift_q\xi\) to \(\delta_{\{i,j\},\{k,l\}}\,\xi\) in base degree one.
Extend \(\lift_q\) and \(\operatorname{pr}_{ij}^q\) to coefficients in \(N\) by
tensoring with \(\id_N\). Define \(T_{\rho,ij}\colon C_\rho^q\to C_\rho^q\)
to be the coefficient of \(\widetilde\omega_{ij}\) in the base-degree-one component:
\[
 T_{\rho,ij}v\coloneqq\operatorname{pr}_{ij}^q\bigl(\widetilde d_\rho(\lift_qv)\bigr).
\]

To see that these maps are independent of the chosen order, we describe
\(\im\lift_q\) in terms of flats. For the braid arrangement on \(A\sqcup U\)
and the fibre arrangement \(\mathcal H_z\), let \(A_P\) be the span of the wedges of \(q\)
logarithmic generators whose hyperplanes intersect in a given flat \(P\)
of codimension \(q\). The decomposition by flats
\cite[Lem.~1.3.2, (1.3.3)]{SV} gives
\[
 A^q(X)=\bigoplus_{\operatorname{codim}P=q}A_P ,
\]
where \(P\) ranges over flats of the full braid arrangement.

\begin{lem}[The image of the lift and independence of the order]\label{l:lift-order}
For any total order on \(A\sqcup U\) with \(A\) first, the lift \(\lift_q\) satisfies
\[
 \im\lift_q=
 \bigoplus_{\substack{\operatorname{codim}P=q\\
 P\cap(\C^U\times\{z\})\ne\varnothing}}A_P .
\]
In particular, \(\lift_q\), \(\operatorname{pr}_{ij}^q\) and \(T_{\rho,ij}\)
on relative cochains are independent of the choice of such an order.
\end{lem}
\begin{proof}
Consider a basis monomial in \eqref{eq:ordered-fibre-monomials} and its flat
\[
 \widetilde\omega_{i_1j_1}\wedge\cdots\wedge\widetilde\omega_{i_qj_q},
 \qquad P\coloneqq\bigcap_{a=1}^q\{x_{i_a}=x_{j_a}\},
 \qquad i_a<j_a,\quad j_1<\cdots<j_q .
\]
By definition, \(\im\lift_q\) is spanned by the basis monomials with
all \(j_a\) in \(U\). We show that
\[
 \{j_1,\ldots,j_q\}\subseteq U
 \quad\Longleftrightarrow\quad
 P\cap(\C^U\times\{z\})\ne\varnothing .
\]

Suppose first that all \(j_a\) lie in \(U\). We construct a point
\(p\in\C^{A\sqcup U}\) by prescribing the values of the coordinate
functions at \(p\). First set
\[
 x_s(p)\coloneqq z_s\quad(s\in A),\qquad
 x_u(p)\coloneqq0\quad(u\in U\setminus\{j_1,\ldots,j_q\}).
\]
Then, for \(a=1,\ldots,q\) in this order, set
\[
 x_{j_a}(p)\coloneqq x_{i_a}(p).
\]
Since \(i_a<j_a\) and \(j_1<\cdots<j_q\), the value on the right is
already determined at each step, and each value on the left is assigned
only once. Thus \(p\in P\cap(\C^U\times\{z\})\).

Conversely, if \(j_a\in A\) for some \(a\), then \(i_a\in A\) since
\(i_a<j_a\) and \(A\) comes first. Any \(p\in P\cap(\C^U\times\{z\})\)
would satisfy \(z_{i_a}=x_{i_a}(p)=x_{j_a}(p)=z_{j_a}\), contrary to \(z\in Z\).

By the direct sum decomposition above, the basis monomials with flat \(P\)
form a basis of \(A_P\). The equivalence therefore gives the asserted
description of \(\im\lift_q\). Both this subspace and the restriction map
are independent of the order, and
\[
 \lift_q=\bigl(i_z^*\vert_{\im\lift_q}\bigr)^{-1}.
\]
Thus \(\lift_q\) is independent of the order, as are the projections
\(\operatorname{pr}_{ij}^q\) in \eqref{eq:base-degree-splitting} and the
operators \(T_{\rho,ij}=\operatorname{pr}_{ij}^q\circ\widetilde d_\rho\circ\lift_q\).
\end{proof}

\begin{lem}[Base degree of the Aomoto differential]\label{l:lift-base-degree}
For \(v\in C_\rho^q\), the differential of its lift has base degree at most one.
Its components are given by
\begin{equation}\label{eq:retained-action}
 \widetilde d_\rho(\lift_qv)=\lift_{q+1}(d_\rho^{\rm rel}v)
          +\sum_{\{i,j\}\subseteq A}\widetilde\omega_{ij}\wedge \lift_q(T_{\rho,ij}v).
\end{equation}
\end{lem}
\begin{proof}
Each term of \(\widetilde d_\rho\) wedges a lifted basis monomial with
one \(\widetilde\omega_{ab}\), \(a<b\). The original right indices
\(j_1<\cdots<j_q\) all lie in \(U\). If \(b\notin\{j_1,\ldots,j_q\}\), reordering
the factors gives a basis monomial of base degree \(\#(\{b\}\cap A)\le1\).

If \(b=j_\nu\), equal factors give zero. Otherwise put
\(i=\min(a,i_\nu)\), \(j=\max(a,i_\nu)\), \(k=b\). Up to reordering,
the two factors with right index \(k\) are reduced by Arnol'd's relation
\[
 \widetilde\omega_{ik}\wedge\widetilde\omega_{jk}
 =\widetilde\omega_{ij}\wedge(\widetilde\omega_{jk}-\widetilde\omega_{ik}),\qquad i<j<k.
\]
In each term, removing \(\widetilde\omega_{ij}\) leaves the original set of distinct
right indices \(j_1,\ldots,j_q\) in \(U\). The additional right index has
decreased from \(k\) to \(j\). Since the order is finite, this reduction
terminates. Each resulting basis monomial has at most one right index in \(A\).

Finally \(i_z^*\widetilde d_\rho(\lift_qv)=d_\rho^{\rm rel}v\) determines the
base-degree-zero component. The coefficients in base degree one are
\(T_{\rho,ij}v\) by definition.
\end{proof}

\subsection{The quotient action on Lie algebra cohomology}\label{s:base-action}
For any \(\talg_{A\sqcup U}\)-module \(N\), the operators \(T_{\rho,ij}\)
of Lemma~\ref{l:lift-base-degree} define a \(\talg_A\)-action on the relative
Aomoto complex. We identify the induced action on \(H^q(\kk,N)\) with
the quotient action by comparing the first differentials of the Aomoto
and Hochschild--Serre spectral sequences. This comparison requires no
nonresonance hypothesis.

The filtration by degree in forms pulled back along \(\pi\colon X\to Z\) is
\[
 F_\pi^p A^n(X)\coloneqq \pi^*A^p(Z)\wedge A^{n-p}(X),\qquad
 F_\pi^p\coloneqq F_\pi^p A^\bullet(X)\otimes N
 \qquad (p,n\ge0),
\]
where \(A^j(X)\coloneqq0\) for \(j<0\). Each \(F_\pi^p\) is a subcomplex.

By \eqref{eq:base-degree-splitting}, the first two graded pieces in total
degree \(n\) are \(C_\rho^n\) and \(A^1(Z)\otimes C_\rho^{n-1}\);
their differentials are \(d_\rho^{\rm rel}\) and \(-\id\otimes d_\rho^{\rm rel}\),
respectively. The connecting map for
\(0\to F_\pi^1/F_\pi^2\to F_\pi^0/F_\pi^2\to F_\pi^0/F_\pi^1\to0\)
is the first differential
\[
 d_1^{0,q}\colon H^q(C_\rho^\bullet)\longrightarrow
 A^1(Z)\otimes H^q(C_\rho^\bullet),\qquad
 [v]\longmapsto\sum_{\{i,j\}\subseteq A}\omega_{ij}\otimes[T_{\rho,ij}v].
\]
Indeed, for a cocycle \(v\) the first term in \eqref{eq:retained-action} vanishes, so the image of \(\widetilde d_\rho(\lift_qv)\) in \(F_\pi^1/F_\pi^2\) represents \(d_1^{0,q}[v]\).

On the Chevalley--Eilenberg cochains of Definition~\ref{d:ce-coefficients}, the extension
\[
 0\longrightarrow\kk\longrightarrow\talg_{A\sqcup U}
   \xrightarrow{\ p_U\ }\talg_A\longrightarrow0
\]
gives the decreasing Hochschild--Serre filtration~\cite{HS}. For \(0\le p\le n+1\), put
\begin{equation}\label{eq:hs-filtration}
 F_{\rm HS}^p C_{\rm CE}^n(\talg_{A\sqcup U},N)\coloneqq
 \bigl\{g\in C_{\rm CE}^n(\talg_{A\sqcup U},N)\mid
 g(y_1,\ldots,y_n)=0\enspace
 \text{if }\#\{a\mid y_a\in\kk\}>n-p\bigr\}.
\end{equation}
Write \(\widetilde x\) for the image of \(x\in\talg_A\) under the section of
Lemma~\ref{l:fibre-holonomy}. In degree \(n\), restriction to \(\bigwedge^n\kk\)
identifies \(F_{\rm HS}^0/F_{\rm HS}^1\) with \(C_{\rm CE}^n(\kk,N)\).
For \(n\ge1\), the class of \(g\in F_{\rm HS}^1\) modulo \(F_{\rm HS}^2\)
is determined by \(x\mapsto g(\widetilde x,-)|_{\wedge^{n-1}\kk}\).
Extend a cocycle \(f\in C_{\rm CE}^q(\kk,N)\) to \(\widetilde f\) by zero
on arguments from the section. Then \(d_{\rm CE}\widetilde f\in F_{\rm HS}^1\),
and for \(y_1,\ldots,y_q\in\kk\),
\[
 \begin{aligned}
 (d_{\rm CE}\widetilde f)(\widetilde x,y_1,\ldots,y_q)
 &=\rho(\widetilde x)f(y_1,\ldots,y_q)
 -\sum_{\nu=1}^q f(y_1,\ldots,[\widetilde x,y_\nu],\ldots,y_q)\\
 &=(\theta_{\widetilde x}f)(y_1,\ldots,y_q),
 \end{aligned}
\]
where \(\theta_{\widetilde x}\) is the Lie derivative. Taking the class of
\(d_{\rm CE}\widetilde f\) modulo \(F_{\rm HS}^2\) gives the first differential
\[
 d_{1,{\rm HS}}^{0,q}\colon H^q(\kk,N)\longrightarrow
 \operatorname{Hom}_{\C}(\talg_A,H^q(\kk,N)),\qquad
 [f]\longmapsto\bigl(x\mapsto[\theta_{\widetilde x}f]\bigr).
\]
Evaluation at \(x\) therefore gives the quotient action of \(x\) on \(H^q(\kk,N)\).

Write \(\widetilde j_\bullet^*\) for the map \eqref{eq:ce-evaluate} on the
full braid arrangement, using \(\widetilde\omega_{ab}\) and \(t_{ab}\)
for \(\{a,b\}\subseteq A\sqcup U\). The holonomy relations make
\(\widetilde j_\bullet^*\colon C_{\rm CE}^\bullet(\talg_{A\sqcup U},N)
\to(A^\bullet(X)\otimes N,\widetilde d_\rho)\) a cochain map, as in
Lemma~\ref{l:fibre-koszul}. We have
\(\widetilde j_n^*(F_{\rm HS}^p)\subseteq F_\pi^p\), since for \(g\in F_{\rm HS}^p\)
each nonzero term in \(\widetilde j_n^*g\) contains at least \(p\) forms
\(\widetilde\omega_{ij}\) with \(i,j\in A\) by \eqref{eq:hs-filtration}.
For \(g\in C_{\rm CE}^{q+1}(\talg_{A\sqcup U},N)\) vanishing on
\(\bigwedge^{q+1}\kk\), the component of base degree one is
\begin{equation}\label{eq:filtered-j}
 \widetilde j_{q+1}^*g\bmod F_\pi^2
 =\sum_{\{i,j\}\subseteq A}\omega_{ij}\otimes
 j_q^*\!\left(g(t_{ij},-)|_{\wedge^q\kk}\right)
 \quad\text{in }A^1(Z)\otimes C_\rho^q .
\end{equation}
Indeed, place \(t_{ij}\) first in \eqref{eq:ce-evaluate} and
restrict the remaining forms to the fibre.

\begin{prop}[The \(\talg_A\)-action on relative cochains]\label{l:retained-action}
The assignment \(T_\rho(t_{ij})\coloneqq T_{\rho,ij}\) defines a representation
of \(\talg_A\) on \((C_\rho^\bullet,d_\rho^{\rm rel})\).
It induces the quotient action under Proposition~\ref{p:ce-aomoto}.
Explicitly, for every \(x\in\talg_A\)
and every cocycle \(f\in C_{\rm CE}^q(\kk_{A,U},N)\),
\[
 [T_\rho(x)j_q^*f]
   =[j_q^*(\theta_{\widetilde x}f)]
      \quad\text{in }H^q(C_\rho^\bullet).
\]
On homology \(t_{ij}\) acts by the map induced by the restriction
of \(-T_{\rho^\vee,ij}^{\mathsf t}\) to \(C_q(\rho)\).
\end{prop}
\begin{proof}
In \(\widetilde d_\rho^2 \lift_qv=0\), the components of base degrees one
and two in \eqref{eq:retained-action} give
\[
 T_{\rho,ij}d_\rho^{\rm rel}=d_\rho^{\rm rel}T_{\rho,ij},
 \qquad
 \left(\sum_{\{i,j\}\subseteq A}\omega_{ij}\otimes T_{\rho,ij}\right)^{\wedge2}=0 .
\]
The latter identity is equivalent to the DK relations \eqref{eq:DK}
for the operators \(T_{\rho,ij}\) by the holonomy relations of the braid arrangement.

Since \(\widetilde j_\bullet^*\) preserves the filtrations, it commutes with the
differentials \(E_1^{0,q}\to E_1^{1,q}\). In these bidegrees the comparison is
\[
 \begin{array}{ccc}
 H^q(\kk,N)&\xrightarrow{\ d_{1,{\rm HS}}^{0,q}\ }&
 \operatorname{Hom}_{\C}(\talg_A,H^q(\kk,N))\\
 \big\downarrow{\scriptstyle H^q(j_\bullet^*)}&&\big\downarrow\\
 H^q(C_\rho^\bullet)&\xrightarrow{\ d_1^{0,q}\ }&
 A^1(Z)\otimes H^q(C_\rho^\bullet).
 \end{array}
\]
By \eqref{eq:filtered-j}, the right vertical arrow sends
\(\varphi\) to \(\sum_{\{i,j\}\subseteq A}\omega_{ij}\otimes
 H^q(j_\bullet^*)(\varphi(t_{ij}))\). Comparing the \(\omega_{ij}\)-coefficients of the two paths
on \([f]\), using \eqref{eq:retained-action} on the Aomoto side, gives
\[
 [j_q^*(\theta_{\widetilde t_{ij}}f)]=[T_{\rho,ij}j_q^*f]
 \qquad(\{i,j\}\subseteq A).
\]
Since the \(t_{ij}\) generate \(\talg_A\), the comparison is equivariant.

For homology, apply Proposition~\ref{p:ce-aomoto} with coefficients in
\(N^\vee\). Invariance of the Chevalley--Eilenberg pairing identifies
the quotient action on homology with the negative transpose of the
quotient action on cohomology with dual coefficients. Since the coefficient operators in
\(\widetilde d_{\rho^\vee}\) are \(-\rho(t_{ab})^{\mathsf t}\), the transpose
preserves \(C_q(\rho)\) even for infinite-dimensional \(N\).
Thus \(-T_{\rho^\vee,ij}^{\mathsf t}|_{C_q(\rho)}\) induces the quotient
action on \(H_q(\kk_{A,U},N)\).
\end{proof}

\subsection{The Gauss--Manin connection}\label{s:gm-comparison}
Let \((N,\rho)\) be a finite-dimensional \(\talg_{A\sqcup U}\)-module and
let \(\mathcal L_\rho\coloneqq\ker\nabla_\rho\) be its local system on \(X\).
Local triviality of \(\pi\) makes
\(R^q\pi_*\mathcal L_\rho\) a local system with fibre
\(H^q(X_z,i_z^{-1}\mathcal L_\rho)\). The Gauss--Manin connection
\(\nabla^{\mathrm{GM}}\) on
\[
 \mathcal V_\rho^q\coloneqq\mathcal O_Z\otimes_{\C} R^q\pi_*\mathcal L_\rho
\]
has \(R^q\pi_*\mathcal L_\rho\) as its sheaf of horizontal sections.

On each fibre the logarithmic comparison map is
\[
 c_z^q\colon H^q(C_\rho^\bullet)\longrightarrow H^q(X_z,i_z^{-1}\mathcal L_\rho),
 \qquad [v]\longmapsto[v]_{\rm dR},
\]
where \([v]_{\rm dR}\) is the twisted de Rham class of the logarithmic form \(v\).
Write \(c^q\) for the resulting bundle map, using Proposition~\ref{p:ce-aomoto}
to identify its source on fibres with \(H^q(\kk,N)\).

For \(U\ne\varnothing\), fix \(z\in Z\). In the projective completion of \(\C^U\),
let \(\overline{\mathcal H}_z\) consist of the closures
\(\overline H\) of the hyperplanes \(H\in\mathcal H_z\) and the hyperplane
at infinity \(H_\infty\). The residues of the fibre connection are
\[
 P_{\overline H}\coloneqq-\rho(t_H)\quad(H\in\mathcal H_z),\qquad
 P_{H_\infty}\coloneqq-\sum_{H\in\mathcal H_z}P_{\overline H}.
\]
For each \(D\in\overline{\mathcal H}_z\), choose a homogeneous linear
equation \(\ell_D=0\). A nonempty intersection \(L\) of one or more of these
hyperplanes is a \emph{dense edge} if
\(\{\ell_D:D\supseteq L\}\) admits no partition into two nonempty sets
whose linear spans intersect only at zero~\cite{STV}.
Write \(\Spec(P)\) for the set of eigenvalues of \(P\).
The fibrewise nonresonance condition requires, for every \(z\in Z\)
and every dense edge \(L\) of \(\overline{\mathcal H}_z\), that
\begin{equation}\label{eq:gm-nonresonance}
 \Spec\!\left(
   \sum_{\substack{D\in\overline{\mathcal H}_z\\ L\subseteq D}}P_D
 \right)\cap\mathbb Z_{>0}=\varnothing .
\end{equation}
For \(U=\varnothing\) this condition is vacuous.

\begin{thm}[The Gauss--Manin connection on Lie algebra cohomology]\label{t:gm-comparison}
Let \((N,\rho)\) be a finite-dimensional \(\talg_{A\sqcup U}\)-module.
For \(q\ge0\), let \(\rho_q\) denote the natural action of the quotient
\(\talg_{A\sqcup U}/\kk_{A,U}\cong\talg_A\) on \(H^q(\kk_{A,U},N)\).
The logarithmic comparison induces a horizontal morphism, natural in \(N\),
\[
 \Xi_A^{-1}\bigl(H^q(\kk_{A,U},N),\rho_q\bigr)
 =\left(\mathcal O_Z\otimes H^q(\kk_{A,U},N),\,
 d_Z-\sum_{\{i,j\}\subseteq A}\omega_{ij}\rho_q(t_{ij})\right)
 \xrightarrow{\ c^q\ } (\mathcal V_\rho^q,\nabla^{\mathrm{GM}}).
\]
Under \eqref{eq:gm-nonresonance} this morphism is an isomorphism.
\end{thm}
\begin{proof}
We first prove horizontality by extending the relative Aomoto complex
over \(Z\) and comparing it with the twisted de Rham complex on \(X\).
Write \(\nabla_\rho^q\) for the flat connection
on \(\mathcal O_Z\otimes C_\rho^q\) associated with \(T_\rho\).
For a holomorphic \(p\)-form \(\gamma\) on \(Z\) and \(v\in C_\rho^q\),
extend the lift by \(\lift_q(\gamma\otimes v)\coloneqq\pi^*\gamma\wedge \lift_qv\).
Since \(d_X(\lift_qv)=0\), \eqref{eq:retained-action} and the Leibniz rule give
\begin{equation}\label{eq:aomoto-horizontal-lift}
 \begin{aligned}
 \nabla_\rho^q(\gamma\otimes v)
   &=d_Z\gamma\otimes v-
      \sum_{\{i,j\}\subseteq A}(\omega_{ij}\wedge\gamma)\otimes T_{\rho,ij}v,\\
 (d_X-\eta_\rho\wedge)\lift_q(\gamma\otimes v)
   &=\lift_q\bigl(\nabla_\rho^q(\gamma\otimes v)\bigr)
      +(-1)^{p+1}\pi^*\gamma\wedge \lift_{q+1}(d_\rho^{\rm rel}v).
 \end{aligned}
\end{equation}

On the twisted de Rham complex the Katz--Oda filtration in degree \(n\) is
\[
 F^p\bigl(\Omega_X^n\otimes N\bigr)\coloneqq
 \bigl(\pi^*\Omega_Z^p\wedge\Omega_X^{n-p}\bigr)\otimes N
 \qquad(0\le p\le n).
\]
By \eqref{eq:aomoto-horizontal-lift} the maps \(\lift_q\) give a morphism from
the total complex of \(\Omega_Z^p\otimes_{\C} C_\rho^q\), with differential
\(\nabla_\rho^q+(-1)^{p+1}(\id\otimes d_\rho^{\rm rel})\) in bidegree \((p,q)\)
and filtration by \(p\),
to the direct image of this filtered complex.

Compose the filtered morphism of \eqref{eq:aomoto-horizontal-lift} with
the canonical map to the filtered derived direct image. The differential
on the relative Aomoto complex in base degree zero is \(-d_\rho^{\rm rel}\).
By the relative Poincar\'e lemma, the relative twisted de Rham complex
resolves \(\pi^{-1}\mathcal O_Z\otimes_{\C}\mathcal L_\rho\).
Local triviality of \(\pi\) therefore gives, on the de Rham side,
\[
 E_1^{0,q}
 =R^q\pi_*(\pi^{-1}\mathcal O_Z\otimes_{\C}\mathcal L_\rho)
 \cong\mathcal O_Z\otimes_{\C}R^q\pi_*\mathcal L_\rho
 =\mathcal V_\rho^q .
\]
Since \(i_z^*\lift_qv=v\), the induced map on \(E_1^{0,q}\) is \(c^q\).
The map of filtered complexes commutes with the first differential,
which on the twisted de Rham side is the Gauss--Manin connection of Katz and Oda~\cite[(6)--(8), (13)]{KO}, with flat coefficients as in~\cite[\S1.3]{SVDerived}.
Identifying \(H^q(C_\rho^\bullet)\) with \(H^q(\kk,N)\) by Proposition~\ref{p:ce-aomoto}
and using Proposition~\ref{l:retained-action} for the quotient action, we obtain
the commutative square in bidegrees \((0,q)\) and \((1,q)\),
\[
 \begin{array}{ccc}
 \mathcal O_Z\otimes H^q(\kk,N)
 &\xrightarrow{\ d_Z-\sum_{\{i,j\}\subseteq A}\omega_{ij}\rho_q(t_{ij})\ }&
 \Omega_Z^1\otimes_{\C} H^q(\kk,N)\\
 \big\downarrow{\scriptstyle c^q} && \big\downarrow{\scriptstyle \id\otimes c^q}\\
 \mathcal V_\rho^q &\xrightarrow{\ \nabla^{\rm GM}\ }&
 \Omega_Z^1\otimes_{\mathcal O_Z}\mathcal V_\rho^q .
 \end{array}
\]
This proves horizontality. Naturality follows since
both \(j_\bullet^*\) and passage to twisted de Rham classes commute with
maps of coefficient modules.

For \(U\ne\varnothing\), the fibre map is an isomorphism under
\eqref{eq:gm-nonresonance} by the dense-edge criterion
\cite[Thm.~4.1 and Cor.~4.2]{STV} for the logarithmic comparison
of Esnault, Schechtman and Viehweg~\cite{ESV}. For \(U=\varnothing\) the
projection is the identity.
\end{proof}

\begin{rem}[Comparison with Terasoma's higher direct images]\label{r:completed-direct-images}
For \(f\colon M_{0,n}\to M_{0,m}\), Terasoma~\cite[\S4.1]{TerasomaBZ}
defines \(Rf_*\) by a bar resolution of the completed base algebra over
the completed algebra of the total space. Right multiplication on the
base algebra induces its left action on \(R^q f_*M\) for a continuous
module \(M\). Terasoma computes \(R^q f_*M\) over the completed
algebra associated with the fibre
\cite[Rem.~4.3 and Cor.~4.5]{TerasomaBZ}.
For \(p_U\) the same construction with ordinary enveloping algebras
gives the quotient action of Theorem~\ref{t:gm-comparison}.
Indeed, the Poincar\'e--Birkhoff--Witt theorem makes \(U(\talg_{A\sqcup U})\)
free as a right \(U(\kk_{A,U})\)-module. Hence induction and restriction
give
\[
 \begin{aligned}
 U(\talg_{A\sqcup U})\otimes_{U(\kk_{A,U})}\C&\cong U(\talg_A),\\
 H^q(\kk_{A,U},N)&\cong
 \operatorname{Ext}^q_{U(\talg_{A\sqcup U})}\bigl(U(\talg_A),N\bigr).
 \end{aligned}
\]
The action induced by right multiplication on \(U(\talg_A)\) is the quotient
action, as is seen in degree zero by evaluation at \(1\) and then by
deriving the functor of \(\kk_{A,U}\)-invariants.

For the augmentation ideal \(\mathfrak m\) of the completed de Rham algebra,
continuity on a finite-dimensional discrete module \(M\) implies
\(\mathfrak m^\ell M=0\) for some \(\ell\). Thus each generator acts
nilpotently, and on a line it acts by zero. Terasoma uses the nilpotent
filtration in the de Rham comparison~\cite[Props.~4.6--4.7]{TerasomaBZ}.
On the formal power series ring \(\C[[\alpha_1,\ldots,\alpha_\ell]]\)
of \cite[\S4.5, Def.~4.8]{TerasomaBZ}, multiplication by each \(\alpha_i\)
is topologically nilpotent for the \((\alpha_1,\ldots,\alpha_\ell)\)-adic topology.
In Theorem~\ref{t:gm-comparison}
the residues are complex matrices, and the proof of horizontality of
\(c^q\) uses no restriction on their spectra.
\end{rem}

\section{Middle convolution and one-point projections}\label{s:middle-convolution}
We extend Haraoka's middle convolution to several directions at once.
For each chosen label, we add an auxiliary point and give the pair a weight.
Forgetting these points induces a projection of Drinfeld--Kohno Lie algebras.
With coefficients determined by the input representation and the weights,
we construct an equivariant map from top homology to top cohomology of the kernel.
The image is a representation of the base Lie algebra and defines middle
convolution. We show that the comparison map can be computed by forgetting
the auxiliary points one at a time in any order.

\subsection{The Khoroshkin--Varchenko contravariant map}\label{s:flag-equivariance}
Fix \(X_z\) as in Section~\ref{s:relative-aomoto}, with \(r\coloneqq|U|\)
moving points \(x_u\) and discriminantal arrangement \(\mathcal H_z\).
For \(0\le q\le r\), a \emph{flag of length \(q\)} in \(\mathcal H_z\) is a chain of flats
\[
 F=(\C^U=L^0\supsetneq L^1\supsetneq\cdots\supsetneq L^q),
 \qquad \operatorname{codim}_{\C^U} L^j=j .
\]
The \emph{flag space} \(\mathcal F^q(\mathcal H_z)\) is the free
\(\C\)-vector space on these flags modulo the following \emph{gap relations}
\cite[(2.1.1)]{SV}. Omit one intermediate flat \(L^j\), with \(0<j<q\),
and fix the rest of the chain. Impose the relation
\[
 \sum_{\substack{L^{j-1}\supsetneq L\supsetneq L^{j+1}\\
                  L\text{ a flat of codimension }j}}
 (L^0,\ldots,L^{j-1},L,L^{j+1},\ldots,L^q)=0 .
\]

For a flag \(F\) ending at \(P\), write \((F,L)\) for its extension by a
flat \(L\subset P\) of codimension one in \(P\). The \emph{flag complex}
of \(\mathcal H_z\) has differential
\[
 d_{\rm Fl}\colon\mathcal F^q(\mathcal H_z)\longrightarrow
                      \mathcal F^{q+1}(\mathcal H_z),\qquad
 d_{\rm Fl}F\coloneqq\sum_{\substack{L\subset P\text{ a flat}\\
                           \operatorname{codim}_P L=1}}(F,L),
\]
with \(\mathcal F^q(\mathcal H_z)\coloneqq0\) for \(q>r\). Appending a flat preserves the gap
relations. In \(d_{\rm Fl}^2F\), the terms with a fixed last flat sum to
zero by the gap relation at the penultimate flat \cite[\S2.2, (2.2.1)]{SV}.
For the full braid arrangement in \(\C^{A\sqcup U}\) the same definitions
apply with maximal flag length \(|A|+r-1\).

For \(H_1,\ldots,H_q\in\mathcal H_z\), pair their ordered logarithmic
monomial with the flag \(F\) by
\[
 \big\langle F,\omega_{H_1}\wedge\cdots\wedge\omega_{H_q}\big\rangle
 \coloneqq
 \sum_{\substack{\sigma\in\mathfrak S_q\\
 L^j=H_{\sigma(1)}\cap\cdots\cap H_{\sigma(j)}\ (1\le j\le q)}}
 \operatorname{sgn}(\sigma).
\]
For example, if
\(H\cap H'\) has codimension two, the flag \(F=(\C^U,H,H\cap H')\)
pairs to \(1\) with \(\omega_H\wedge\omega_{H'}\) and to \(-1\) with
\(\omega_{H'}\wedge\omega_H\). In degree zero, \(\langle(\C^U),1\rangle=1\).

This pairing is perfect by \cite[(2.3.1)--(2.3.3), Thm.~2.4]{SV}, so
\[
 \mathcal F^q(\mathcal H_z)\xrightarrow{\ \sim\ }A^q(X_z)^\vee,
 \qquad F\longmapsto \langle F,-\rangle .
\]
For a \(\kk_{A,U}\)-module \((N,\rho)\), this identifies
\(\mathcal F^q(\mathcal H_z)\otimes N\) with the chain
group \(C_q(\rho)\) of Proposition~\ref{p:ce-aomoto}. Its boundary
\(\partial_\rho\) lowers degree, whereas \(d_{\rm Fl}\) raises it.
We use \(F\) also for the corresponding functional.

\begin{defn}[Khoroshkin--Varchenko contravariant map]
For a \(\kk_{A,U}\)-module \((N,\rho)\), the \emph{Khoroshkin--Varchenko
contravariant map} is given by
\begin{equation}\label{eq:kv-flag}
 \begin{aligned}
 S_\rho^q&\colon A^q(X_z)^\vee\otimes N\longrightarrow C_\rho^q,\\
 S_\rho^q(F\otimes n)&\coloneqq
 \sum_{\substack{H_1,\ldots,H_q\in\mathcal H_z\\
                   L^j\subseteq H_j\ (1\le j\le q)}}
    (\omega_{H_1}\wedge\cdots\wedge\omega_{H_q})
            \otimes \rho(t_{H_q})\cdots\rho(t_{H_1})n .
 \end{aligned}
\end{equation}
The associated \(\operatorname{End}_{\C}(N)\)-valued \emph{contravariant form}
on flags assigns to \(F,G\) the endomorphism
\(n\mapsto(G\otimes\id_N)S_\rho^q(F\otimes n)\).
\end{defn}
For finite-dimensional \(N\), \(S_\rho^q\) is the degree-\(q\) component of the \emph{quiver Shapovalov map}
\cite[\S\S2.5, 3.6, Prop.~3.9(iii), (3.44)]{KV}.
Formula \eqref{eq:kv-flag} respects the gap relations for arbitrary \(N\).
Indeed, applied to a gap relation, each form coefficient is a homogeneous
element of degree \(q\) in \(U(\kk_{A,U})\). By
\cite[Prop.~3.9(iii)]{KV} it acts by zero on the
regular module of \(U(\kk_{A,U})\) truncated above degree \(q\),
which is finite-dimensional because \(\kk_{A,U}\) has finitely many
generators in degree one. Evaluation at the class of \(1\) shows that
the coefficient itself is zero.
For each nonzero wedge in the sum, the defining linear parts of the
\(q\) hyperplanes are independent. Their intersection contains \(L^q\)
and has the same codimension, so it equals \(L^q\). Thus the
contravariant map takes a flag ending at \(L^q\) to the form summand indexed
by \(L^q\).
For an extension \((F,L)\), grouping the terms of \eqref{eq:kv-flag}
by their last hyperplane yields
\begin{equation}\label{eq:flag-extension}
 S_\rho^{q+1}((F,L)\otimes n)=
 \sum_{H\supseteq L}
 \bigl((\,{\cdot}\,\wedge\omega_H)\otimes\rho(t_H)\bigr) S_\rho^q(F\otimes n),
 \qquad S_\rho^0=\id_N .
\end{equation}

For a \(\talg_{A\sqcup U}\)-module \((N,\rho)\), write \(\widetilde S_\rho^q\)
for \eqref{eq:kv-flag} on the full braid arrangement, with
\(\widetilde\omega_H\coloneqq\widetilde\omega_{ab}\) when \(H\) is the hyperplane where the coordinates labelled \(a,b\) coincide.
Its recursion is
\eqref{eq:flag-extension} with \(H\) ranging over the hyperplanes of that arrangement.
Let \(\partial_{\rm OS}\) be the degree-\((-1)\) derivation of \(A^\bullet(X)\)
defined on generators by \(\partial_{\rm OS}\widetilde\omega_{ab}\coloneqq1\).
For homogeneous forms it satisfies
\(\partial_{\rm OS}(\alpha\wedge\beta)
=(\partial_{\rm OS}\alpha)\wedge\beta+(-1)^{\deg\alpha}\alpha\wedge\partial_{\rm OS}\beta\).

\begin{lem}[The deletion formula]\label{l:flag-deletion}
For every \(\talg_{A\sqcup U}\)-module \((N,\rho)\) and \(q\ge0\),
\begin{equation}\label{eq:flag-deletion}
 \partial_{\rm OS}\widetilde S_\rho^{q+1}
     =-\widetilde S_\rho^q(\widetilde d_{\rho^\vee})^{\mathsf t}
 \quad\text{on }(A^{q+1}(X))^\vee\otimes N .
\end{equation}
\end{lem}
\begin{proof}
For finite-dimensional \(N\), the quiver morphism
\cite[\S3.6, Prop.~3.9(iii), (3.44)]{KV} intertwines the deletion
operators on flags and forms. Summing over the possible last flats
gives on forms the alternating deletion \(\partial_{\rm OS}\)
by \cite[(3.42)]{KV}. Under the flag pairing the signed cutoffs
in \cite[(3.38)--(3.39)]{KV} give
\[
 F\otimes n\longmapsto
 \sum_{\{a,b\}\subseteq A\sqcup U}
   \bigl(F\circ(\widetilde\omega_{ab}\wedge-)\bigr)\otimes\rho(t_{ab})n
 =-(\widetilde d_{\rho^\vee})^{\mathsf t}(F\otimes n),
\]
because
\(\rho^\vee(t_{ab})=-\rho(t_{ab})^{\mathsf t}\).
For arbitrary \(N\), the transpose restricts to \(N\subset N^{\vee\vee}\)
on coefficients. Each entry of \eqref{eq:flag-deletion} is homogeneous
of degree \(q+1\) in \(U(\talg_{A\sqcup U})\), so the truncated regular
module argument following \eqref{eq:kv-flag} applies.
\end{proof}

Motivated by Poincar\'e--Lefschetz duality, place \(C_j(\rho)\) in
cochain degree \(2r-j\) with differential \(\partial_\rho\). Since
\(C_{2r-\bullet}(\rho)\) is concentrated in degrees \(r,\ldots,2r\)
and \(C_\rho^\bullet\) in degrees \(0,\ldots,r\), the following is a cochain map.
\[
 \Phi_{U,N}\colon C_{2r-\bullet}(\rho)\longrightarrow C_\rho^\bullet,\qquad
 \Phi_{U,N}^q\coloneqq
 \begin{cases}S_\rho^r & q=r,\\ 0 & q\ne r.\end{cases}
\]

\begin{prop}[Fibre restriction and equivariance of the contravariant map]\label{t:intrinsic-middle}
Let \((N,\rho)\) be a \(\talg_{A\sqcup U}\)-module. For a flag \(F\) of
length \(q\) in \(\mathcal H_z\), let \(\widetilde F\) be its lift to the
braid arrangement under the correspondence of flats in Section~\ref{s:relative-aomoto}.
Then for \(n\in N\),
\begin{subequations}
\begin{equation}\label{eq:flag-restriction}
 \widetilde S_\rho^q(\widetilde F\otimes n)=\lift_q S_\rho^q(F\otimes n),
 \qquad i_z^*\widetilde S_\rho^q=S_\rho^q\lift_q^{\mathsf t}.
\end{equation}
In top degree, for distinct \(i,j\in A\),
\begin{equation}\label{eq:flag-retained}
 \begin{aligned}
 \widetilde S_\rho^{r+1}\bigl((\operatorname{pr}_{ij}^r)^{\mathsf t}v\bigr)
   &=\widetilde\omega_{ij}\wedge \lift_r\bigl(T_{\rho,ij}S_\rho^r(v)\bigr)
        &&(v\in C_r(\rho)),\\
 T_{\rho,ij}S_\rho^r&=-S_\rho^r T_{\rho^\vee,ij}^{\mathsf t}.
 \end{aligned}
\end{equation}
\end{subequations}
The cochain map \(\Phi_{U,N}\) is \(\talg_A\)-equivariant and natural in \(N\).
The \emph{comparison map} \(\mathcal D^q_{U,N}\) is the unique map making
the following diagram commute, with vertical isomorphisms from
Proposition~\ref{p:ce-aomoto}.
\begin{equation}\label{eq:intrinsic-comparison}
 \begin{array}{ccc}
 H_{2r-q}(\kk_{A,U},N)
   &\xrightarrow{\ \mathcal D^q_{U,N}\ }& H^q(\kk_{A,U},N)\\[3pt]
 {\scriptstyle H_{2r-q}(j_\bullet\otimes\id_N)}\big\uparrow{\scriptstyle\sim}
   &&{\scriptstyle\sim}\big\downarrow{\scriptstyle H^q(j_\bullet^*)}\\[3pt]
 H_{2r-q}(C_\bullet(\rho))
   &\xrightarrow{\ H^q(\Phi_{U,N})\ }& H^q(C_\rho^\bullet).
 \end{array}
\end{equation}
\end{prop}
\begin{proof}
The terms of \eqref{eq:kv-flag} for \(\widetilde F\) restrict to those for
\(F\). The last flat of \(\widetilde F\) indexes a summand of \(\im\lift_q\)
by Lemma~\ref{l:lift-order}, so the first identity in \eqref{eq:flag-restriction}
follows. The flag pairing gives \(\lift_q^{\mathsf t}\widetilde F=F\).
If the last flat of a flag misses \(\C^U\times\{z\}\), the flag annihilates
\(\im\lift_q\) and its form summand restricts to zero. This proves the
second identity.

We deduce the first equality of \eqref{eq:flag-retained} from the flag
differential and the second from the deletion formula.
For scalar weights the contravariant map intertwines the flag and Aomoto
differentials \cite[Lem.~3.2.5]{SV}. With the wedge order in
\eqref{eq:flag-extension}, the corresponding identity for our coefficients is
\[
 \widetilde S_\rho^{q+1}(d_{\rm Fl}G\otimes n)
   =(-1)^q\widetilde d_\rho\widetilde S_\rho^q(G\otimes n).
\]
Indeed, let \(Q\) be the last flat of \(G\). Each hyperplane \(H\) not
containing \(Q\) contributes to exactly one extension, with last flat
\(Q\cap H\). A hyperplane containing \(Q\) satisfies \(\widetilde\omega_H\wedge A_Q=0\).
In both expressions \(\rho(t_H)\) acts last on the coefficient. The sign
moves \(\widetilde\omega_H\) from the right of a degree-\(q\) form to its left.

Suppose \(F\) has length \(r\), and let \(P\) be the last flat of
\(\widetilde F\). Each block of \(P\) contains exactly one label in \(A\).
The flats of codimension one in \(P\) therefore give
\[
 d_{\rm Fl}\widetilde F=\sum_{\{a,b\}\subseteq A}
                (\widetilde F,P\cap\{z_a=z_b\}).
\]
Every degree-\((r+1)\) basis product contains a factor \(\widetilde\omega_{ij}\) with \(i,j\in A\) by
\eqref{eq:base-degree-splitting}. In the summand indexed by
\(P\cap\{z_a=z_b\}\) the only such factor is \(\widetilde\omega_{ab}\).

The equality \(z_i=z_j\) first occurs at the last step of the extended
flag. Moving \(\widetilde\omega_{ab}\) to this position in the flag pairing gives
\[
 \big\langle(\widetilde F,P\cap\{z_i=z_j\}),\widetilde\omega_{ab}\wedge \lift_r\xi\big\rangle
 =(-1)^r\delta_{\{a,b\},\{i,j\}}\langle F,\xi\rangle
 \qquad (\xi\in A^r(X_z)).
\]
This flag pairs to zero with products of base degree at least two. Hence
\((\operatorname{pr}_{ij}^r)^{\mathsf t}F=(-1)^r(\widetilde F,P\cap\{z_i=z_j\})\).
Projecting the flag differential identity in degree \(r\) now gives
\[
 \begin{aligned}
 \operatorname{pr}_{ij}^r\widetilde S_\rho^{r+1}
        (\operatorname{pr}_{ij}^r)^{\mathsf t}(F\otimes n)
 &=(-1)^r\operatorname{pr}_{ij}^r\widetilde S_\rho^{r+1}
                         (d_{\rm Fl}\widetilde F\otimes n)\\
 &=\operatorname{pr}_{ij}^r\widetilde d_\rho \lift_r S_\rho^r(F\otimes n)
   =T_{\rho,ij}S_\rho^r(F\otimes n).
 \end{aligned}
\]

The image of the extended flag lies in
\((\widetilde\omega_{ij}\wedge \lift_r(A^r(X_z)))\otimes N\) by the computation
of its last flat above. Its coefficient therefore proves the first
identity in \eqref{eq:flag-retained}.
On this summand \(\operatorname{pr}_{ij}^r=i_z^*\partial_{\rm OS}\), since
\(i_z^*\partial_{\rm OS}(\widetilde\omega_{ij}\wedge\beta)=i_z^*\beta\).
Lemma~\ref{l:flag-deletion} and \eqref{eq:flag-restriction} give
\[
 \begin{aligned}
 T_{\rho,ij}S_\rho^r
 &=i_z^*\partial_{\rm OS}\widetilde S_\rho^{r+1}(\operatorname{pr}_{ij}^r)^{\mathsf t}\\
 &=-S_\rho^r(\operatorname{pr}_{ij}^r\widetilde d_{\rho^\vee}\lift_r)^{\mathsf t}
   =-S_\rho^r T_{\rho^\vee,ij}^{\mathsf t}.
 \end{aligned}
\]
By Proposition~\ref{l:retained-action}, the second identity in
\eqref{eq:flag-retained} is precisely equivariance of \(\Phi_{U,N}\).
Naturality follows from the products of generators in \eqref{eq:kv-flag}.
Taking cohomology gives the assertion for \(\mathcal D^q_{U,N}\).
\end{proof}

\subsection{Middle cohomology and the convolution functor}\label{s:mc-definition}
\begin{defn}[Middle cohomology]\label{d:mid}
For a \(\talg_{A\sqcup U}\)-module \(N\) and \(q\in\mathbb Z\), the
\emph{middle cohomology} of \(N\) in degree \(q\) for \(p_U\) is the
image of the comparison map in \eqref{eq:intrinsic-comparison},
\begin{equation}\label{eq:midimage}
 H^q_{\rm mid}(\kk_{A,U},N)\coloneqq\im\mathcal D^q_{U,N}.
\end{equation}
\end{defn}
This vanishes for \(q\ne r\). Write \(\mathcal D_{U,N}\coloneqq\mathcal D^r_{U,N}\).
It sends a cycle \(v\) to \([S_\rho^r(v)]\) under the identifications
\[
 H_r(\kk_{A,U},N)\cong\Ker\partial_\rho=(\im d_{\rho^\vee}^{\rm rel})^\perp,
 \qquad H^r(\kk_{A,U},N)\cong C_\rho^r/\im d_\rho^{\rm rel},
\]
where the images are taken in degree \(r\) and
\[
 W^\perp\coloneqq
 \{v\in C_r(\rho)\mid \lambda(v)=0\text{ for all }\lambda\in W\}
 \qquad (W\subseteq C_{\rho^\vee}^r).
\]
Evaluation against \(C_{\rho^\vee}^r\)
separates vectors in \(C_r(\rho)\) even for infinite-dimensional \(N\).
Moreover, \(C_r(\rho^\vee)=(C_\rho^r)^\vee\) and
\(\partial_{\rho^\vee}=-(d_\rho^{\rm rel})^{\mathsf t}\), so
\(H_r(\kk_{A,U},N^\vee)\cong(C_\rho^r/\im d_\rho^{\rm rel})^\vee\).

For a set of directions \(I\subseteq A\), let \(U_I\coloneqq\{u_i:i\in I\}\) be a
disjoint copy of \(I\), and put \(U_J\coloneqq\{u_j:j\in J\}\) for \(J\subseteq I\).
Write \((x,z)\in\operatorname{Conf}_{A\sqcup U_I}\) with coordinates
\(x_{u_i}\) for \(i\in I\) and \(z_s\) for \(s\in A\).
The \emph{output projection} \(\pi_{I,\rm out}(x,z)\coloneqq z\) induces the forgetful
map \(p_{U_I}\colon\talg_{A\sqcup U_I}\to\talg_A\).

\begin{defn}[Input projection]\label{d:input-projection}
The \emph{input projection} on configuration spaces is
\[
 \pi_{I,\rm in}\colon\operatorname{Conf}_{A\sqcup U_I}\longrightarrow
 \operatorname{Conf}_A,\qquad (x,z)\longmapsto y,\qquad
 y_s\coloneqq\begin{cases}
      z_s,     & s\in A\setminus I,\\
      x_{u_s}, & s\in I .
     \end{cases}
\]
On holonomy Lie algebras, \(p_{I,\rm in}\coloneqq(\pi_{I,\rm in})_*
\colon\talg_{A\sqcup U_I}\to\talg_A\) is the projection forgetting the
original labels in \(I\) followed by the isomorphism
\(\talg_{(A\setminus I)\sqcup U_I}\xrightarrow{\sim}\talg_A\) that fixes
\(A\setminus I\) and relabels \(u_i\) as \(i\). For distinct \(p,q\in A\sqcup U_I\),
\[
 p_{I,\rm in}(t_{pq})=
 \begin{cases}
  0,      & \{p,q\}\cap I\ne\varnothing,\\
  t_{pq}, & p,q\in A\setminus I,\\
  t_{is}, & \{p,q\}=\{u_i,s\},\quad i\in I,\ s\in A\setminus I,\\
  t_{ij}, & \{p,q\}=\{u_i,u_j\},\quad i,j\in I,\ i\ne j .
 \end{cases}
\]
\end{defn}

In Katz's coordinates \(v_i\coloneqq x_{u_i}-z_i\) for \(i\in I\) and \(v_s\coloneqq0\) for
\(s\in A\setminus I\), the input is \(y=z+v\) and the output projection is
the addition map \((y,-v)\mapsto y-v=z\)~\cite[Ch.~2]{Katz}.
For weights \(\mathbf a=(a_i)_{i\in I}\in(\C^\times)^I\), the weight factor
in the Selberg-type integral transform \eqref{eq:euler-integral} is \(\prod_{i\in I}(-v_i)^{a_i}\).

For a finite-dimensional \(\talg_A\)-module \((V,\rho)\), the pullback
\(p_{I,\rm in}^*V\) is \(V\) with action \(\rho\circ p_{I,\rm in}\).
Let \(\C_{\mathbf a}\) be the one-dimensional \(\talg_{A\sqcup U_I}\)-module
on which \(t_{iu_i}\) acts by \(a_i\) for each \(i\in I\) and all other
generators act by zero.

\begin{defn}[Multidirectional middle convolution]\label{d:mc}
The twisted input module and the holonomy Lie algebra of the output fibre are
\begin{equation}\label{eq:WI}
 W_I(V,\mathbf a)\coloneqq p_{I,\rm in}^*V\otimes\C_{\mathbf a},\qquad
 \kk_I\coloneqq\kk_{A,U_I}=\Ker p_{U_I}.
\end{equation}
Each \(t_{iu_i}\) acts by zero on \(p_{I,\rm in}^*V\) and hence by
\(a_i\id\) on \(W_I(V,\mathbf a)\).
The \emph{multidirectional middle convolution} in directions \(I\)
with weights \(\mathbf a\) is the endofunctor of finite-dimensional
\(\talg_A\)-modules given by
\[
 \mc_{I,\mathbf a}(V)\coloneqq H^{|I|}_{\rm mid}(\kk_I,W_I(V,\mathbf a)).
\]
For \(f\colon V\to V'\), the map
\(H^{|I|}(\kk_I,p_{I,\rm in}^*f\otimes\id_{\C_{\mathbf a}})\)
restricts to the middle images by Proposition~\ref{t:intrinsic-middle},
defining \(\mc_{I,\mathbf a}(f)\).
\end{defn}
For \(I=\varnothing\), both projections are the identity and \(S_\rho^0=\id_V\),
so \(\mc_\varnothing=\id\).

Write \(\rho_W\) for the action on \(W_I(V,\mathbf a)\) and put \(r\coloneqq|I|\).
The inclusion of the middle image and Theorem~\ref{t:gm-comparison}
give horizontal maps
\[
 \Xi_A^{-1}\bigl(\mc_{I,\mathbf a}(V)\bigr)
 \lhook\joinrel\longrightarrow
 \Xi_A^{-1}\bigl(H^r(\kk_I,W_I(V,\mathbf a))\bigr)
 \xrightarrow{\ c^r\ }(\mathcal V_{\rho_W}^r,\nabla^{\mathrm{GM}}).
\]
Under \eqref{eq:gm-nonresonance} the second map is an isomorphism,
so the composite realizes middle convolution as a subconnection.

For a Lie algebra character \(\chi\colon\talg_A\to\C\), write
\(\C_\chi\) for the line on which \(x\) acts by \(\chi(x)\).
Since the pullback character \(\chi\circ p_U\) vanishes on \(\kk_{A,U}\), tensoring \(N\)
with \(p_U^*\C_\chi\) preserves the relative differential and the contravariant map.
By \eqref{eq:retained-action}, the added term
\(\widetilde\omega_{ij}\otimes\chi(t_{ij})\id\) in \(\eta_\rho\) increases
\(T_{\rho,ij}\) by \(\chi(t_{ij})\id\).
We obtain a natural \(\talg_A\)-isomorphism
\begin{equation}\label{eq:base-twist-mid}
 H^r_{\rm mid}(\kk_{A,U},N\otimes p_U^*\C_\chi)
 \cong H^r_{\rm mid}(\kk_{A,U},N)\otimes\C_\chi .
\end{equation}

\subsection{One-point projections and one-direction middle convolution}\label{s:one-point-projections}
Let \(B\ne\varnothing\) be the set of retained labels and \(u\notin B\)
the label to be forgotten. For \(z\in\operatorname{Conf}_B\), the fibre is
\(\C\setminus\{z_s:s\in B\}\).
The flags \((\C,\{z_s\})\) are dual to the logarithmic forms \(dx_u/(x_u-z_s)\).
The holonomy Lie algebra \(\mathfrak f_u\) is free on the \(t_{us}\),
\(s\in B\) (Lemma~\ref{l:fibre-holonomy}). For any \(\mathfrak f_u\)-module \(E\),
these bases identify degree-one chains and cochains with
\(E^{\oplus B}\coloneqq\bigoplus_{s\in B}E\). The only differentials are
\(\varepsilon_u(v)\coloneqq\sum_s t_{us}v_s\) on chains and \(d_um\coloneqq(t_{us}m)_s\) on cochains, so
Proposition~\ref{p:ce-aomoto} gives
\begin{equation}\label{eq:deg}
 \begin{aligned}
 H^0(\mathfrak f_u,E)&\cong\Ker d_u
   =\{m\in E\mid t_{us}m=0\text{ for every }s\in B\},\\
 H_0(\mathfrak f_u,E)&\cong\coker\varepsilon_u
   =E\big/\sum_{s\in B}t_{us}E,\\
 H_1(\mathfrak f_u,E)&\cong\Ker\varepsilon_u
   =\Bigl\{(v_s)_{s\in B}\in E^{\oplus B}\ \Bigm|\
                \sum_{s\in B}t_{us}v_s=0\Bigr\},\\
 H^1(\mathfrak f_u,E)&\cong\coker d_u
   =E^{\oplus B}\big/\bigl\{(t_{us}m)_{s\in B}\mid m\in E\bigr\}.
 \end{aligned}
\end{equation}
Two tuples represent the same cohomology class precisely when their
difference is \((t_{us}m)_s\) for a single \(m\in E\).
If some \(t_{us}\) acts invertibly, then \(H^0(\mathfrak f_u,E)=H_0(\mathfrak f_u,E)=0\).
If \(t_{us}\) acts invertibly on all three terms of a short exact sequence,
the long exact sequences and freeness of \(\mathfrak f_u\) show that both
\(H_1(\mathfrak f_u,-)\) and \(H^1(\mathfrak f_u,-)\) preserve its exactness.

For a \(\talg_{B\sqcup\{u\}}\)-module \((N,\rho)\), the contravariant map
\eqref{eq:kv-flag} gives, in the coordinates of \eqref{eq:deg},
\begin{equation}\label{eq:explicit}
 \mathcal D_{\{u\},N}\colon\Ker\varepsilon_u\longrightarrow\coker{d_u},
 \qquad v\longmapsto[(t_{us}v_s)_{s\in B}].
\end{equation}

\begin{prop}[The action of \(\talg_B\) in degree one]\label{l:two-term}
On \(N^{\oplus B}\), denote the \(\talg_B\)-actions of
Proposition~\ref{l:retained-action} on degree-one chains and cochains
by \(\cdot\) and \(\star\), respectively.
For distinct \(i,j\in B\), the entries at \(i\) are
\begin{equation}\label{eq:actions}
 (t_{ij}\cdot v)_i=(t_{ij}+t_{uj})v_i-t_{uj}v_j,\qquad
 (t_{ij}\star f)_i=(t_{ij}+t_{uj})f_i-t_{ui}f_j .
\end{equation}
The entries at \(j\) follow by interchanging \(i,j\). At \(s\notin\{i,j\}\)
the action is that of \(t_{ij}\) on the \(s\)-coordinate. The map
\(v\mapsto(t_{us}v_s)_s\) intertwines the two actions. The chain action for \(N\) and the cochain action for \(N^\vee\)
preserve the evaluation pairing
\begin{equation}\label{eq:one-point-pairing}
 N^{\oplus B}\times (N^\vee)^{\oplus B}\longrightarrow\C,
 \qquad (v,\lambda)\longmapsto\sum_{s\in B}\lambda_s(v_s).
\end{equation}
\end{prop}
\begin{proof}
The lift of the cochain \(f=(f_s)_{s\in B}\) is
\(\lift_1f=\sum_{s\in B}\widetilde\omega_{us}\otimes f_s\). By Arnol'd's relation
\(\widetilde\omega_{ui}\wedge\widetilde\omega_{uj}=\widetilde\omega_{ij}\wedge(\widetilde\omega_{uj}-\widetilde\omega_{ui})\),
the projection in \eqref{eq:base-degree-splitting} gives
\[
 \operatorname{pr}_{ij}^1\bigl(\widetilde d_\rho(\lift_1f)\bigr)
 =\sum_{s\in B}\omega_{us}\otimes t_{ij} f_s
 +(\omega_{uj}-\omega_{ui})\otimes(t_{ui}f_j-t_{uj}f_i).
\]
By \eqref{eq:retained-action}, the \(\omega_{us}\)-coefficients on the right are the entries
of \(T_{\rho,ij}f=t_{ij}\star f\). Taking the negative transpose for the dual
module \(N^\vee\) gives the chain formula and the invariance of
\eqref{eq:one-point-pairing}, which descends to homology and cohomology
by Proposition~\ref{p:ce-aomoto}.
Equivariance of \(S_\rho^1(v)=(t_{us}v_s)_s\) follows from \eqref{eq:flag-retained}.
\end{proof}

\begin{rem}[Aomoto and Terasoma]\label{r:aomoto-terasoma}
The chain and cochain actions in \eqref{eq:actions} recover the recurrence
formulas for Gauss--Manin connection matrices of
Aomoto~\cite[Lem.~1.3, (1.6)]{Aomoto} and
Terasoma~\cite[Prop.~3.4(2), (3.3)]{TerasomaSelberg}, respectively.
In particular, Terasoma's operation \(\operatorname{Ind}\)~\cite[\S3.2, after Rem.~3.5]{TerasomaSelberg}
gives the action on degree-one Aomoto cochains.
For convolution in a single direction \(d\), we shall see in
Proposition~\ref{l:coordinates} that this recurrence gives formula~\eqref{eq:G}
for the induced action of \(t_{ij}\) on middle cohomology when
\(i,j\in A\setminus\{d\}\) are distinct.
\end{rem}

We now describe the kernel and cokernel of \(\mathcal D_{\{u\},N}\)
for an arbitrary \(\talg_{B\sqcup\{u\}}\)-module \(N\).
For any finite label set \(S\), put \(S^+\coloneqq S\sqcup\{\infty\}\) with
one additional label \(\infty\). Set \(t_{u\infty}\coloneqq-\sum_{s\in B}t_{us}\).
For \(s\in B^+\) consider the subalgebra \(\C t_{us}\subseteq\mathfrak f_u\).
A cocycle with coordinates \(f_s\coloneqq f(t_{us})\) has
\(f_\infty=-\sum_{s\in B}f_s\). Pullback along \(\C t_{us}\hookrightarrow\mathfrak f_u\) sends
\([f]\) to \(f_s+t_{us}N\) in \(H^1(\C t_{us},N)=N/t_{us}N\).

For each \(s\in B^+\) and distinct \(i,j\in B\), set
\begin{equation}\label{eq:local-section}
 (t_{ij})_s\coloneqq
 \begin{cases}
 t_{ij}+t_{uj}, & s=i,\\
 t_{ij}+t_{ui}, & s=j,\\
 t_{ij},         & s\notin\{i,j\}
 \end{cases}
\end{equation}
The assignment \(t_{ij}\mapsto(t_{ij})_s\) defines a section of \(p_{\{u\}}\)
whose image centralizes \(t_{us}\).
For \(s\in B\), this map replaces the label \(s\) by the pair \(\{s,u\}\).
Each relation in \eqref{eq:DK} involving \(s\) expands into the original
relation, its copy with \(u\) in place of \(s\), and brackets of disjoint
pairs. The other relations are unchanged. The lifts centralize \(t_{us}\)
by \([t_{sj}+t_{uj},t_{us}]=0\) and the disjoint-pair relations.
For \(s=\infty\), the section sends \(t_{ij}\) to itself and centralizes
\(t_{u\infty}\) since \([t_{ij},t_{ui}+t_{uj}]=0\).
These sections define the \(\talg_B\)-actions on
\(H^q(\C t_{us},N)\).

\begin{prop}[The exact sequence for one projection]\label{l:local-sequence}
The comparison map \(\mathcal D_{\{u\},N}\) fits into the following exact sequence of \(\talg_B\)-modules
\begin{equation}\label{eq:local-sequence}
\begin{aligned}
 0\longrightarrow H^0(\mathfrak f_u,N)
 &\xrightarrow{\ \res^0\ }\bigoplus_{s\in B^+}H^0(\C t_{us},N)
 \xrightarrow{\ \delta^0\ }H_1(\mathfrak f_u,N)
 \xrightarrow{\ \mathcal D_{\{u\},N}\ }H^1(\mathfrak f_u,N)\\
 &\xrightarrow{\ \res^1\ }\bigoplus_{s\in B^+}H^1(\C t_{us},N)
 \xrightarrow{\ \delta^1\ }H_0(\mathfrak f_u,N)\longrightarrow0 .
\end{aligned}
\end{equation}
The components of \(\res^q\) are the pullbacks along the inclusions
\(\C t_{us}\hookrightarrow\mathfrak f_u\), and
\[
 \delta^0((k_s)_s)\coloneqq(k_s-k_\infty)_{s\in B},\qquad
 \delta^1(([m_s])_s)\coloneqq-\Bigl[\sum_{s\in B^+}m_s\Bigr].
\]
\end{prop}
\begin{proof}
Apply the snake lemma to the following two exact rows of vector spaces,
with the indicated vertical maps.
\[
\begin{array}{ccccccccc}
 0 &\longrightarrow& N &\xrightarrow{\ \mathrm{diag}\ }& N^{\oplus B^+}
   &\xrightarrow{\ k\mapsto(k_s-k_\infty)_{s\in B}\ }& N^{\oplus B} &\longrightarrow& 0\\
 &&\big\downarrow{\scriptstyle{d_u}}&&
 \big\downarrow{\scriptstyle\oplus_s t_{us}}&&
 \big\downarrow{\scriptstyle-\varepsilon_u}\\
 0 &\longrightarrow& N^{\oplus B} &\xrightarrow{\ f\mapsto(f,-\sum_{s\in B}f_s)\ }& N^{\oplus B^+}
   &\xrightarrow{\ -\sum\ }& N &\longrightarrow& 0 .
\end{array}
\]
The squares commute by \(t_{u\infty}=-\sum_{s\in B}t_{us}\).
For \(v\in\Ker\varepsilon_u\), the snake-lemma lift is
\[
 v\longleftarrow(v,0)\longmapsto
 \bigl((t_{us}v_s)_{s\in B},0\bigr)\longleftarrow(t_{us}v_s)_{s\in B}.
\]
Thus the connecting map sends \(v\) to \([(t_{us}v_s)_{s\in B}]\), as in
\eqref{eq:explicit}. The maps on kernels and cokernels are the stated
restrictions and the maps \(\delta^0,\delta^1\).

For the equivariance, let \(\iota_s\colon\C t_{us}\hookrightarrow\mathfrak f_u\)
be the inclusion. Via the generator \(t_{us}\), both \(H^0(\C t_{us},N)\)
and \(H_1(\C t_{us},N)\) identify with \(\Ker t_{us}\). Writing
\(t_{u\infty}=-\sum_{s\in B}t_{us}\) in terms of the free generators
of \(\mathfrak f_u\), we obtain
\[
 \sum_{s\in B^+} t_{us}\otimes k_s
   =\sum_{s\in B}t_{us}\otimes(k_s-k_\infty).
\]
Thus \(\delta^0=\sum_s(\iota_s)_*\) on \(H_1\). Evaluation at \(t_{us}\) gives
\(H^1(\C t_{us},N)\cong N/t_{us}N=H_0(\C t_{us},N)\).
Under this identification \((\iota_s)_*\) sends \(m_s+t_{us}N\) to the class of \(m_s\) in
\(N/\mathfrak f_u N\), so \(\delta^1=-\sum_s(\iota_s)_*\) on \(H_0\).
Each inclusion induces equivariant maps on homology and cohomology for
its lift \eqref{eq:local-section}. On the homology and cohomology of \(\mathfrak f_u\) each lift induces
the quotient action since the Lie derivative of an element of \(\mathfrak f_u\)
acts trivially there. Equivariance of the comparison follows from
Proposition~\ref{t:intrinsic-middle}.
\end{proof}

In degree one, middle cohomology consists of the classes whose pullbacks
to \(\C t_{us}\) vanish for every \(s\in B^+\), including \(s=\infty\):
\begin{equation}\label{eq:middle-restriction}
 H^1_{\rm mid}(\mathfrak f_u,N)=\Ker\res^1\cong H_1(\mathfrak f_u,N)/\im\delta^0 .
\end{equation}
This is the Lie algebra analogue of the description of parabolic group
cohomology in \cite[Lem.~1.2]{DW}.

For \(d\in A\), identify a scalar \(a\in\C^\times\) with the
weight on \(\{d\}\) of value \(a\), and write
\(\mc_{d,a}\coloneqq\mc_{\{d\},a}\).
Put \(N\coloneqq W_{\{d\}}(V,a)\) and apply the exact sequence with \(B=A\) and \(u=u_d\). Since \(t_{u_d d}\) acts by \(a\), \(H_1(\C t_{u_d d},N)=0\). The description of \(\delta^0\) by inclusions gives
\begin{equation}\label{eq:one-homological-quotient}
 \mc_{d,a}(V)\cong\coker\!\left(
 \bigoplus_{s\in A^+\setminus\{d\}}H_1(\C t_{u_d s},W_{\{d\}}(V,a))
 \longrightarrow H_1(\kk_{A,\{u_d\}},W_{\{d\}}(V,a))\right).
\end{equation}

\begin{prop}[Comparison with Haraoka]\label{p:comparison}
For \(d\in A\) and \(a\in\C^\times\), the functor
\(\Xi_A^{-1}\circ\mc_{d,a}\circ\Xi_A\) on \(\mathrm{Pf}_A\) is naturally
isomorphic to Haraoka's middle convolution in the \(z_d\)-direction
with parameter \(a\) \cite[Def.~2.2, (19)]{Haraoka}.
For the empty tuple of poles we use the zero direct sum in the residue model.
\end{prop}
\begin{proof}
When \(A=\{d\}\), \(\varepsilon_{u_d}=a\id_V\) in \eqref{eq:deg}, so \(H_1(\mathfrak f_{u_d},W_{\{d\}}(V,a))=0\).
Assume \(|A|\ge2\).
The poles in \(z_d\) are \(z_i\) for \(i\ne d\). Their coincidences
\(z_i=z_j\) already belong to the braid arrangement
\cite[Def.~1.3 and Ex.~1.4(i)]{OshimaStable}. Hence the closure required
in \cite[Thm.~4.7]{Hiroe} is the braid arrangement itself. In the notation
of \cite[\S2.1, Def.~2.5]{Hiroe}, the original generators are
\(t_{u_d i}\) for \(i\ne d\), the additional generator is \(t_{u_d d}\),
and the generator at infinity is \(t_{u_d\infty}\). The additional
generator acts by \(a\) on \(W_{\{d\}}(V,a)\). Thus
\eqref{eq:one-homological-quotient} is Hiroe's homological convolution,
which \cite[Thm.~4.7]{Hiroe} identifies with Haraoka's functor under \(\Xi_A\).
\end{proof}

\subsection{Factorization through a one-point projection}

Let \(B,U\) be disjoint finite sets with \(B\ne\varnothing\) and
\(r\coloneqq|U|\ge1\), and let \((N,\rho)\) be a \(\talg_{B\sqcup U}\)-module.
Fix \(u\in U\) and put \(U'\coloneqq U\setminus\{u\}\). We forget \(U'\) first
and \(u\) last. Over \(z'\in\operatorname{Conf}_{B\sqcup\{u\}}\)
with image \(z\in\operatorname{Conf}_B\), the projections and their fibres are
\[
 \begin{gathered}
 X\coloneqq\operatorname{Conf}_{B\sqcup U}\xrightarrow{\ \pi_{U'}\ }
 \operatorname{Conf}_{B\sqcup\{u\}}\xrightarrow{\ \pi_{\{u\}}\ }\operatorname{Conf}_B,
 \qquad \pi_U\coloneqq\pi_{\{u\}}\circ\pi_{U'},\\
 X_{z'}\coloneqq\{x\in X_z:x_u=z'_u\}\ \hookrightarrow\
 X_z\xrightarrow{\ x\mapsto x_u\ }\C\setminus\{z_s:s\in B\}.
 \end{gathered}
\]
On holonomy Lie algebras, \(p_U=(\pi_U)_*=p_{\{u\}}\circ p_{U'}\).
The first projection retains \(u\) and the second forgets it, so \(x_u\)
is fixed on \(X_{z'}\) and varies on the punctured line over \(z\).
Restrict the splitting \eqref{eq:base-degree-splitting} for \(\pi_{U'}\) to \(X_z\).
By \eqref{eq:relative-os-kz}, the base factor becomes the Orlik--Solomon
algebra of the punctured line. For the inclusions \(i_z\colon X_z\hookrightarrow X\)
and \(i_{z'}\colon X_{z'}\hookrightarrow X\), we have
\[
 i_z^*\widetilde\omega_{us}=\frac{dx_u}{x_u-z_s},\qquad
 i_{z'}^*\widetilde\omega_{us}=0\qquad(s\in B).
\]
In total degree \(r\) only bidegree \((1,r-1)\) remains, giving
\begin{equation}\label{eq:last-point-coordinates}
 \bigoplus_{s\in B} A^{r-1}(X_{z'})\xrightarrow{\ \sim\ }A^r(X_z),
 \qquad (\xi_s)_{s\in B}\longmapsto
 i_z^*\!\left(\sum_{s\in B}\widetilde\omega_{us}\wedge \lift_{r-1}(\xi_s)\right).
\end{equation}
Here \(\lift_{r-1}\) lifts forms from \(X_{z'}\) to \(X\).
In this subsection the subscripts \(U\) and \(U'\) on the contravariant
maps and differentials indicate the fibres \(X_z\) and \(X_{z'}\),
respectively, as in \(S_{U,\rho}^q\) and \(S_{U',\rho}^q\).

\begin{cor}[The top-degree contravariant map when \(u\) is forgotten last]\label{l:flag-last}
In the coordinates \eqref{eq:last-point-coordinates} on forms and the
dual coordinates on flags, the contravariant maps on \(X_z\) and \(X_{z'}\) satisfy
\begin{equation}\label{eq:flag-last}
 S_{U,\rho}^r\bigl((v_s)_{s\in B}\bigr)
 =\bigl(T_{\rho,us}S_{U',\rho}^{r-1}(v_s)\bigr)_{s\in B},
 \qquad v_s\in A^{r-1}(X_{z'})^\vee\otimes N .
\end{equation}
\end{cor}
\begin{proof}
For \(\alpha\in A^r(X)\), the \(s\)-entry of \(i_z^*\alpha\) in \eqref{eq:last-point-coordinates}
is \(\operatorname{pr}_{us}^{r-1}\alpha\). Transposing gives the first
identity below. For the next two, use \eqref{eq:flag-restriction} and
\(i_z^*\lift_r=\id\) for \(\pi_U\), then \eqref{eq:flag-retained} for \(\pi_{U'}\).
\[
 \begin{aligned}
 (i_z^*)^{\mathsf t}(v_s)_s
   &=\sum_{s\in B}(\operatorname{pr}_{us}^{r-1})^{\mathsf t}v_s,\\
 S_{U,\rho}^r((v_s)_s)
   &=i_z^*\widetilde S_\rho^r
      \left(\sum_{s\in B}(\operatorname{pr}_{us}^{r-1})^{\mathsf t}v_s\right)\\
   &=i_z^*\!\left(\sum_{s\in B}\widetilde\omega_{us}\wedge
          \lift_{r-1}\bigl(T_{\rho,us}S_{U',\rho}^{r-1}(v_s)\bigr)\right).
 \end{aligned}
\]
\end{proof}

\begin{prop}[The comparison on top homology and cohomology]\label{l:last-projection}
Consider the extension
\[
 0\longrightarrow\kk'\longrightarrow\kk_{B,U}
 \xrightarrow{\ p_{U'}\ }\mathfrak f_u\longrightarrow0,\qquad
 \kk'\coloneqq\kk_{B\sqcup\{u\},U'} .
\]
The following diagram of \(\talg_B\)-modules commutes for every
\(\talg_{B\sqcup U}\)-module \(N\). The vertical maps are the
Hochschild--Serre edge isomorphisms, and the last row uses \eqref{eq:deg}.
\[
 \begin{array}{@{}c@{\;}c@{\;}c@{\;}c@{\;}c@{}}
 H_r(\kk_{B,U},N)&
 \multicolumn{3}{c}{\xrightarrow{\hspace{6em}\mathcal D_{U,N}\hspace{6em}}}&
 H^r(\kk_{B,U},N)\\
 {\scriptstyle\sim}\big\downarrow &&&& \big\downarrow{\scriptstyle\sim}\\
 H_1(\mathfrak f_u,H_{r-1}(\kk',N))&
 \xrightarrow{\ H_1(\mathfrak f_u,\mathcal D_{U',N})\ }&
 H_1(\mathfrak f_u,H^{r-1}(\kk',N))&
 \xrightarrow{\ \mathcal D_{\{u\},H^{r-1}(\kk',N)}\ }&
 H^1(\mathfrak f_u,H^{r-1}(\kk',N))\\[3pt]
 (v_s)_s&\longmapsto&(\mathcal D_{U',N}(v_s))_s&
 \longmapsto&[(t_{us}\mathcal D_{U',N}(v_s))_s].
 \end{array}
\]
\end{prop}
\begin{proof}
\emph{The comparison in Aomoto coordinates.}
In \eqref{eq:last-point-coordinates} write a top Aomoto chain as
\(c=(c_s)_s\), with \(c_s\in A^{r-1}(X_{z'})^\vee\otimes N\).
A cochain of degree \(r-1\) has coordinates \((a,(b_s)_s)\), where
\(a\) and \(b_s\) are fibre cochains on \(X_{z'}\) of degrees
\(r-1\) and \(r-2\), respectively. The \(b_s\) are absent for \(r=1\).
By \eqref{eq:retained-action} and its negative transpose for dual coefficients,
\[
 \begin{aligned}
 \partial_{U,\rho}c
    &=\left(-\sum_s T_{\rho^\vee,us}^{\mathsf t}c_s,
                     (-\partial_{U',\rho}c_s)_s\right),\\
 d_{U,\rho}^{\rm rel}(a,(b_s)_s)
    &=(T_{\rho,us}a-d_{U',\rho}^{\rm rel}b_s)_s .
 \end{aligned}
\]
Put \(E\coloneqq H^{r-1}(A^\bullet(X_{z'})\otimes N,d_{U',\rho}^{\rm rel})\).
On \(E\) the punctured-line differentials are
\(\varepsilon_u(([\eta_s])_s)=\sum_s[T_{\rho,us}\eta_s]\) and
\(d_u[a]=([T_{\rho,us}a])_s\).
The top row below uses the Aomoto complexes of \(X_z\). The left vertical
map sends \([c]\) to \((c_s)_s\) since there are no incoming boundaries.
The right sends \([(\xi_s)_s]\) to \([([\xi_s])_s]\) since the \(b_s\)
vary independently and the same \(a\) contributes to every entry of \(d_u[a]\).
\[
 \begin{array}{@{}c@{\;}c@{\;}c@{\;}c@{\;}c@{}}
 H_r(C_\bullet(\rho))&
 \multicolumn{3}{c}{\xrightarrow{\quad[c]\mapsto[S_{U,\rho}^r(c)]\quad}}&
 H^r(C_\rho^\bullet)\\
 {\scriptstyle\sim}\big\downarrow &&&& \big\downarrow{\scriptstyle\sim}\\
 \left\{(c_s)_s\,\middle|\,
    \begin{gathered}\partial_{U',\rho}c_s=0\ (s\in B)\\[-2pt]
       \textstyle\sum_s T_{\rho^\vee,us}^{\mathsf t}c_s=0\end{gathered}\right\}
 &\longrightarrow&\Ker\varepsilon_u
 &\longrightarrow&E^{\oplus B}/d_u E\\[3pt]
 (c_s)_s&\longmapsto&\bigl([S_{U',\rho}^{r-1}(c_s)]\bigr)_s&&\\
 &&([\eta_s])_s&\longmapsto&\bigl[([T_{\rho,us}\eta_s])_s\bigr].
 \end{array}
\]
The first arrow lands in \(\Ker\varepsilon_u\) by \eqref{eq:flag-retained},
since \(\sum_s T_{\rho,us}S_{U',\rho}^{r-1}(c_s)
=-S_{U',\rho}^{r-1}(\sum_s T_{\rho^\vee,us}^{\mathsf t}c_s)=0\).
The square commutes by \eqref{eq:flag-last} of Corollary~\ref{l:flag-last}.

\emph{The Hochschild--Serre edge maps.}
To identify the vertical maps, compare the Hochschild--Serre filtration
\eqref{eq:hs-filtration} for \(\kk'\subset\kk_{B,U}\) with the filtration by degree in the base
forms \(i_z^*\widetilde\omega_{us}\). On the Hochschild--Serre \(E_2\)-pages \cite{HS,Weibel}
only \((1,r-1)\) contributes in total degree \(r\), since
\(\mathfrak f_u\) is free and the fibre complexes for \(U'\) have length
\(r-1\). For \([f]\in H^r(\kk_{B,U},N)\), the restriction of \(f\) to
\(\kk'\) is a coboundary because \(H^r(\kk',N)=0\). Choose
\(g\in C_{\rm CE}^{r-1}(\kk',N)\) with \(d_{\rm CE}g=f|_{\wedge^r\kk'}\),
extend it to a cochain \(\widetilde g\) on \(\kk_{B,U}\), and replace \(f\) by
\(f-d_{\rm CE}\widetilde g\). Then \(f|_{\wedge^r\kk'}=0\). Put
\(f_s\coloneqq f(t_{us},-)\vert_{\wedge^{r-1}\kk'}\).
The edge map gives the first formula below. For the second, extend \(f\)
to \(\widetilde f\) by zero on arguments from the section \(\talg_B\).
Apply \eqref{eq:filtered-j} for \(p_{U'}\) and use
\(i_z^*\widetilde j_r^*\widetilde f=(j_r^{B,U})^*f\).
Only terms of base degree one survive, since
\[
 i_z^*\widetilde\omega_{st}=0\quad(s,t\in B,\ s\ne t),\qquad
 i_z^*(\widetilde\omega_{us}\wedge\widetilde\omega_{ut})=0\quad(s,t\in B).
\]
Taking their coefficients gives
\[
 \begin{gathered}
 [f]\longmapsto \bigl[([f_s])_s\bigr]\in H^1(\mathfrak f_u,H^{r-1}(\kk',N)),
 \qquad [f_s]\in H^{r-1}(\kk',N),\\
 \bigl((j_r^{B,U})^*f\bigr)_s=(j_{r-1}^{B\sqcup\{u\},U'})^*f_s .
 \end{gathered}
\]
These coefficients determine the
cohomological vertical map. Pairing the same identity for
\(N^\vee\) against \(c=(c_s)_s\) gives the homological edge map
\[
 [(j_r^{B,U}\otimes\id_N)c]\longmapsto
 \bigl([(j_{r-1}^{B\sqcup\{u\},U'}\otimes\id_N)c_s]\bigr)_s
 \in H_1(\mathfrak f_u,H_{r-1}(\kk',N)),
\]
because the evaluation pairing in bidegree \((1,r-1)\) is the sum of
the pairings on the \(s\)-components. These pairings detect homology
classes for arbitrary \(N\), since algebraic duality is exact over \(\C\)
and cochains with coefficients in \(N^\vee\) are dual to chains with coefficients in \(N\) by Definition~\ref{d:ce-coefficients}.
Finally, Proposition~\ref{l:retained-action} identifies the actions of
\(-T_{\rho^\vee,us}^{\mathsf t}\) and \(T_{\rho,us}\) with \(t_{us}\)
on fibre homology and cohomology. By \eqref{eq:intrinsic-comparison}
and \eqref{eq:explicit}, the lower arrows are those of the proposition.
Naturality of the edge maps gives \(\talg_B\)-equivariance.
\end{proof}

\begin{cor}[Duality for the comparison map and middle convolution]\label{c:duality}
Let \(A,U\) be disjoint finite sets with \(A\ne\varnothing\), put
\(r\coloneqq|U|\), and let \(N\) be a finite-dimensional \(\talg_{A\sqcup U}\)-module. Under
the evaluation dualities of Proposition~\ref{p:ce-aomoto}, the transpose
of the comparison map satisfies
\begin{equation}\label{eq:comparison-transpose}
 \mathcal D_{U,N}^{\mathsf t}=(-1)^r\mathcal D_{U,N^\vee}
 \colon H_r(\kk_{A,U},N^\vee)\longrightarrow H^r(\kk_{A,U},N^\vee).
\end{equation}
For \(I\subseteq A\) and \(\mathbf a\in(\C^\times)^I\), it follows that
\((\mc_{I,\mathbf a}(V))^\vee\cong\mc_{I,-\mathbf a}(V^\vee)\)
naturally in the finite-dimensional \(\talg_A\)-module \(V\).
\end{cor}
\begin{proof}
We prove \((S_{U,\rho}^r)^{\mathsf t}=(-1)^r S_{U,\rho^\vee}^r\) by
induction on \(r\), starting with \(S_{\varnothing,\rho}^0=\id_N\).
For \(r>0\), fix \(u\in U\) and set \(U'\coloneqq U\setminus\{u\}\).
By Corollary~\ref{l:flag-last} with \(B=A\), the \(s\)-th diagonal block in dual
coordinates is \(T_{\rho,us}S_{U',\rho}^{r-1}\). The induction hypothesis
and \eqref{eq:flag-retained} for \(\rho^\vee\) give
\[
 \bigl(T_{\rho,us}S_{U',\rho}^{r-1}\bigr)^{\mathsf t}
 =(-1)^{r-1} S_{U',\rho^\vee}^{r-1} T_{\rho,us}^{\mathsf t}
 =(-1)^r T_{\rho^\vee,us} S_{U',\rho^\vee}^{r-1}.
\]
These are the blocks of \((-1)^r S_{U,\rho^\vee}^r\).
The evaluation pairing of Proposition~\ref{p:ce-aomoto} pairs homology with
cohomology, giving \eqref{eq:comparison-transpose} by
\eqref{eq:intrinsic-comparison}. Taking images and using
\(W_I(V,\mathbf a)^\vee\cong W_I(V^\vee,-\mathbf a)\) proves the
duality of middle convolutions.
\end{proof}

\section{Convolution in two stages}\label{s:iter}
We compare simultaneous middle convolution in the directions
\(I=J\sqcup K\) with successive middle convolution, first in \(J\)
and then in \(K\). Theorem~\ref{t:cohomological-partition} shows
that the former is a natural subquotient of the latter and that
the two are naturally isomorphic if two connecting homomorphisms
vanish. Section~\ref{s:spectral} gives a sufficient condition for their
vanishing in terms of the spectra of the sums
\(\sum_{\{s,t\}\subseteq S}\rho(t_{st})\) for \(S\subseteq I\).

\subsection{Base change under deletion of a label from the base}\label{s:base-change}
Let \(B,U\) be disjoint label sets, put \(r\coloneqq|U|\), and fix
\(h\in B\) such that \(B'\coloneqq B\setminus\{h\}\ne\varnothing\).
Forgetting \(h\) commutes with forgetting \(U\). Put
\(p_h^U\coloneqq p_{\{h\}}|_{\kk_{B,U}}\), the left vertical map in
\[
 \begin{array}{ccccc}
 \kk_{B,U}&\hookrightarrow&\talg_{B\sqcup U}
    &\xrightarrow{p_U}&\talg_B\\
 {\scriptstyle p_h^U}\big\downarrow&&{\scriptstyle p_{\{h\}}}\big\downarrow
    &&{\scriptstyle p_{\{h\}}}\big\downarrow\\
 \kk_{B',U}&\hookrightarrow&\talg_{B'\sqcup U}
    &\xrightarrow{p_U}&\talg_{B'} .
 \end{array}
\]

\begin{prop}[Base change for middle cohomology]\label{p:delete-label}
Cohomological pullback along \(p_h^U\) induces a natural isomorphism
\[
 p_{\{h\}}^*\circ H^r_{\rm mid}(\kk_{B',U},-)
 \xrightarrow{\ \sim\ }
 H^r_{\rm mid}(\kk_{B,U},-)\circ p_{\{h\}}^*
\]
of functors from \(\talg_{B'\sqcup U}\)-modules to \(\talg_B\)-modules.
\end{prop}

\begin{proof}
For a \(\talg_{B'\sqcup U}\)-module \(N'\), set \(N\coloneqq p_{\{h\}}^*N'\).
We prove by induction on \(r\) that
\[
 \mathcal D_{U,N}=(p_h^U)^*\circ\mathcal D_{U,N'}\circ(p_h^U)_*
 \colon H_r(\kk_{B,U},N)\longrightarrow H^r(\kk_{B,U},N).
\]
For \(r=0\) all three maps on the right are identities. For \(U=\{u\}\),
the map on free Lie algebras sends \(t_{uh}\) to zero and fixes the
\(t_{us}\) for \(s\in B'\). In the coordinates of \eqref{eq:deg},
\((p_h^U)_*\) drops the \(h\)-entry and \((p_h^U)^*\) inserts a zero there.
The formula \(\mathcal D_{\{u\},N}(v)=[(t_{us}v_s)_{s\in B}]\)
of \eqref{eq:explicit} gives the assertion since \(t_{uh}N=0\).

For \(r>1\), choose \(u\in U\) and forget \(U'\coloneqq U\setminus\{u\}\) first.
The restriction for this projection is
\[
 p_h^{U'}=p_{\{h\}}|_{\kk_{B\sqcup\{u\},U'}}\colon
 \kk_{B\sqcup\{u\},U'}\longrightarrow\kk_{B'\sqcup\{u\},U'} .
\]
Under the Hochschild--Serre edge isomorphism of
Proposition~\ref{l:last-projection}, a top homology class is a
tuple \(v=(v_s)_{s\in B}\) with entries in \(H_{r-1}(\kk_{B\sqcup\{u\},U'},N)\)
satisfying \(\sum_{s\in B}t_{us}v_s=0\).
Naturality of the edge maps and \eqref{eq:deg} give
\[
 (p_h^U)_*(v_s)_{s\in B}
     =\bigl((p_h^{U'})_*v_s\bigr)_{s\in B'},\qquad
 (p_h^U)^*[(y_s)_{s\in B'}]
     =\bigl[((p_h^{U'})^*y_s)_{s\in B'},0_h\bigr],
\]
where \(y_s\in H^{r-1}(\kk_{B'\sqcup\{u\},U'},N')\) and
\(0_h\) denotes the zero entry at \(h\).
By naturality of the quotient action, \((p_h^{U'})^*\) intertwines the actions of \(\talg_{B\sqcup\{u\}}\) via \(p_{\{h\}}\). Hence
\(t_{us}(p_h^{U'})^*y=(p_h^{U'})^*(t_{us}y)\) for \(s\in B'\)
and \(t_{uh}(p_h^{U'})^*y=0\).
By the induction hypothesis, the tuple representing
\(\mathcal D_{U,N}(v)\) in Proposition~\ref{l:last-projection} has entries
\[
 t_{us}\mathcal D_{U',N}(v_s)
 =\begin{cases}
  (p_h^{U'})^*\!\left(t_{us}\mathcal D_{U',N'}((p_h^{U'})_*v_s)\right),
       &s\in B',\\
  0,   &s=h .
 \end{cases}
\]
Its class is \((p_h^U)^*\mathcal D_{U,N'}(p_h^U)_*v\), as required.

Inclusion of the labels \(B'\sqcup U\) splits \(p_h^U\). Hence \((p_h^U)_*\)
is surjective and \((p_h^U)^*\) is injective, giving the asserted
isomorphism on images. It is natural in \(N'\) and \(\talg_B\)-equivariant
by the displayed morphism of extensions.
\end{proof}

\subsection{Middle convolution for a partition of the directions}\label{s:partition-comparison}
Fix \(I=J\sqcup K\) with \(j\coloneqq |J|>0\), \(k\coloneqq |K|>0\).
For \(S\subseteq I\), write \(\mathbf a_S\) for the restriction of
\(\mathbf a\in(\C^\times)^I\) to \(S\).
Forgetting \(U_J\) first gives the exact sequence
\[
 0\longrightarrow\kk_{A\sqcup U_K,U_J}\longrightarrow\kk_I
 \xrightarrow{\ p_{U_J}\ }\kk_K\longrightarrow0 .
\]

\begin{lem}[Middle convolution and twisted pullback]\label{l:stage-coefficients}
There is a natural isomorphism of functors from finite-dimensional
\(\talg_A\)-modules to finite-dimensional \(\talg_{A\sqcup U_K}\)-modules
\[
 \mc_{J,\mathbf a_J}\circ W_K(-,\mathbf a_K)
 \cong W_K(-,\mathbf a_K)\circ\mc_{J,\mathbf a_J}.
\]
Here \(\mc_{J,\mathbf a_J}\) acts on modules over \(\talg_{A\sqcup U_K}\)
on the left and over \(\talg_A\) on the right.
\end{lem}
\begin{proof}
Since the input projections for \(J\) and \(K\) replace disjoint sets of
labels and the weight factors multiply, we have
\[
 W_J(W_K(V,\mathbf a_K),\mathbf a_J)\cong W_I(V,\mathbf a).
\]
Thus the left-hand side evaluated at \(V\) is naturally isomorphic to
\(H^j_{\rm mid}(\kk_{A\sqcup U_K,U_J},W_I(V,\mathbf a))\).
The input projections \(p_{K,\rm in}\) of Definition~\ref{d:input-projection} delete each
\(h\in K\) and rename \(u_h\) as \(h\). Since \(J\cap K=\varnothing\),
these operations commute with forgetting \(U_J\). By \eqref{eq:WI},
\[
 \begin{array}{ccc}
 \talg_{A\sqcup U_I}&\xrightarrow{p_{K,\rm in}}&\talg_{A\sqcup U_J}\\
 {\scriptstyle p_{U_J}}\big\downarrow&&\big\downarrow{\scriptstyle p_{U_J}}\\
 \talg_{A\sqcup U_K}&\xrightarrow{p_{K,\rm in}}&\talg_A
 \end{array}
 \qquad
 W_I(V,\mathbf a)\cong
 p_{K,\rm in}^*W_J(V,\mathbf a_J)\otimes p_{U_J}^*\C_{\mathbf a_K}.
\]
Applying Proposition~\ref{p:delete-label} for each \(h\in K\) to the
first factor and \eqref{eq:base-twist-mid} to the second gives
\[
 H^j_{\rm mid}(\kk_{A\sqcup U_K,U_J},W_I(V,\mathbf a))
 \cong p_{K,\rm in}^*\mc_{J,\mathbf a_J}(V)\otimes\C_{\mathbf a_K}
 =W_K(\mc_{J,\mathbf a_J}(V),\mathbf a_K).
\]
\end{proof}

For a finite-dimensional \(\talg_A\)-module \(V\), Lemma~\ref{l:stage-coefficients}
identifies the image of \(\mathcal D_{U_J,W_I(V,\mathbf a)}\) with the
twisted input for the second stage. Write its factorization through this image as
\[
 H_j(\kk_{A\sqcup U_K,U_J},W_I(V,\mathbf a)) \xrightarrow{\ q_J\ } W_K(\mc_{J,\mathbf a_J}(V),\mathbf a_K) \xrightarrow{\ \iota_J\ } H^j(\kk_{A\sqcup U_K,U_J},W_I(V,\mathbf a)) .
\]
The short exact sequences associated with the surjection \(q_J\) and the
injection \(\iota_J\) give the following exact sequences, where the unlabelled
arrows are induced by \(q_J\) and \(\iota_J\), respectively:
\[
\begin{gathered}
 H_k(\kk_K,H_j(\kk_{A\sqcup U_K,U_J},W_I(V,\mathbf a)))\longrightarrow H_k(\kk_K,W_K(\mc_{J,\mathbf a_J}(V),\mathbf a_K))
   \xrightarrow{\Delta_{J,K,!}} H_{k-1}(\kk_K,\Ker q_J),\\
 H^{k-1}(\kk_K,\coker\iota_J)\xrightarrow{\Delta_{J,K,*}}H^k(\kk_K,W_K(\mc_{J,\mathbf a_J}(V),\mathbf a_K))
   \longrightarrow H^k(\kk_K,H^j(\kk_{A\sqcup U_K,U_J},W_I(V,\mathbf a))).
\end{gathered}
\]
We write \(\Delta_{J,K,!}(V,\mathbf a)\) and \(\Delta_{J,K,*}(V,\mathbf a)\)
when specifying the input and weights.

\begin{thm}[Convolution in stages]\label{t:cohomological-partition}
Fix a set of \(r\) directions \(I\subseteq A\) and weights \(\mathbf a\in(\C^\times)^I\),
and let \(V\) be a finite-dimensional \(\talg_A\)-module.
For each ordered partition \(I=J\sqcup K\) into two nonempty subsets, simultaneous
convolution is the following natural subquotient of
\(\mc_{K,\mathbf a_K}\bigl(\mc_{J,\mathbf a_J}(V)\bigr)\cong\im\mathcal D_{U_K,W_K(\mc_{J,\mathbf a_J}(V),\mathbf a_K)}\).
\begin{equation}\label{eq:subquotient}
 \mc_{I,\mathbf a}(V)\cong
 \frac{\mathcal D_{U_K,W_K(\mc_{J,\mathbf a_J}(V),\mathbf a_K)}(\Ker\Delta_{J,K,!})}
      {\mathcal D_{U_K,W_K(\mc_{J,\mathbf a_J}(V),\mathbf a_K)}(\Ker\Delta_{J,K,!})\cap\im\Delta_{J,K,*}} .
\end{equation}
In particular, for every order \((i_1,\ldots,i_r)\) of \(I\),
\(\mc_{I,\mathbf a}(V)\) is a natural subquotient of
\(\bigl(\mc_{i_r,a_{i_r}}\circ\cdots\circ\mc_{i_1,a_{i_1}}\bigr)(V)\).
For fixed \(J,K\), on the full subcategory of inputs satisfying
\begin{equation}\label{eq:partition-cohomological}
 \Delta_{J,K,!}=0,\qquad \Delta_{J,K,*}=0 ,
\end{equation}
there is a natural isomorphism
\begin{equation}\label{eq:partition}
 \mc_{I,\mathbf a}(V)\cong\mc_{K,\mathbf a_K}\bigl(\mc_{J,\mathbf a_J}(V)\bigr).
\end{equation}

On the full subcategory of modules \(V\) satisfying
\begin{equation}\label{eq:factor-cohomology}
 \Delta_{S\setminus\{i\},\{i\},!}(V,\mathbf a_S)=0,\qquad
 \Delta_{S\setminus\{i\},\{i\},*}(V,\mathbf a_S)=0
 \qquad(i\in S\subseteq I,\ |S|\ge2),
\end{equation}
the functor \(\mc_{I,\mathbf a}\) preserves injective and surjective module
maps and, for every order \((i_1,\ldots,i_r)\) of \(I\), admits the natural factorization
\[
 \mc_{I,\mathbf a}\cong
 \mc_{i_r,a_{i_r}}\circ\cdots\circ\mc_{i_1,a_{i_1}} .
\]
\end{thm}
\begin{proof}
Forget \(U_J\) first and use the same order on \(U_K\) for both projections.
Under the Hochschild--Serre edge isomorphisms of Proposition~\ref{l:last-projection},
the comparison for \(U_I\) is \(H_k(\kk_K,\iota_J q_J)\) followed by the
comparison for \(U_K\). Naturality with respect to \(\iota_J\) gives the composite
\begingroup\setlength{\multlinegap}{5pt}
\begin{multline*}
 H_k(\kk_K,H_j(\kk_{A\sqcup U_K,U_J},W_I(V,\mathbf a)))\xrightarrow{H_k(\kk_K,q_J)}
 H_k(\kk_K,W_K(\mc_{J,\mathbf a_J}(V),\mathbf a_K))\\
 \xrightarrow{\mathcal D_{U_K,W_K(\mc_{J,\mathbf a_J}(V),\mathbf a_K)}}
 H^k(\kk_K,W_K(\mc_{J,\mathbf a_J}(V),\mathbf a_K))\xrightarrow{H^k(\kk_K,\iota_J)} H^k(\kk_K,H^j(\kk_{A\sqcup U_K,U_J},W_I(V,\mathbf a))).
\end{multline*}
\endgroup
The middle arrow has image \(\mc_{K,\mathbf a_K}\bigl(\mc_{J,\mathbf a_J}(V)\bigr)\)
by Lemma~\ref{l:stage-coefficients}. For the outer arrows, exactness gives
\[
 \im H_k(\kk_K,q_J)=\Ker\Delta_{J,K,!},\qquad
 \Ker H^k(\kk_K,\iota_J)=\im\Delta_{J,K,*}.
\]
This gives \eqref{eq:subquotient} naturally in \(V\). If both connecting maps
vanish, the image of the composite equals the image of the middle arrow, giving \eqref{eq:partition}.

For \(r\le1\) the assertion is immediate. Otherwise take \(J=\{i_1\}\).
By induction on \(K\) with input \(\mc_{i_1,a_{i_1}}(V)\), the two-stage convolution
is a functorial quotient of a submodule of the ordered iterate. Pulling back the
numerator and denominator of \eqref{eq:subquotient} along this quotient map
gives the required natural subquotient.
Under \eqref{eq:factor-cohomology}, apply \eqref{eq:partition} to
\(\{i_1,\ldots,i_m\}=\{i_1,\ldots,i_{m-1}\}\sqcup\{i_m\}\)
for \(2\le m\le r\) to obtain the natural factorization.

In one direction \(W_{\{i\}}(-,a_i)\) is exact, and \(t_{iu_i}=a_i\id\) is
invertible, so \(H_1\) and \(H^1\) are exact on these coefficients by \eqref{eq:deg}.
On comparison images, surjectivity follows from \(H_1\) and injectivity
from \(H^1\) by naturality. Factorization gives both properties for
\(\mc_{I,\mathbf a}\) (cf.~\cite[Prop.~2.6]{Hiroe}).
\end{proof}

Condition~\eqref{eq:partition-cohomological} holds in particular if
\[
 H_{k-1}(\kk_K,\Ker q_J)=0,\qquad H^{k-1}(\kk_K,\coker\iota_J)=0 .
\]
By evaluation duality the first vanishing is equivalent to
\(H^{k-1}(\kk_K,(\Ker q_J)^\vee)=0\).
For \(K=\{h\}\) the two tests reduce to the vanishing of the invariants
of \((\Ker q_J)^\vee\) and \(\coker\iota_J\) under \(\kk_{A,\{u_h\}}\).
For irreducible inputs see Theorem~\ref{t:irreducible}.

\begin{ex}[Dependence of a composite of middle convolutions on the order]\label{e:stages-resonant}
Take \(A\coloneqq\{1,2\}\) and \(I\coloneqq A\). Let \(V\) be a line with \(t_{12}|_V=c\ne0\).
With the chosen direction listed first, the cycle equation at weight
\(a\ne0\) is \(av_1+cv_2=0\). By \eqref{eq:explicit} its solutions map
onto the span of \((-c,c)\) modulo \(\C(a,c)\).
Thus the convolution vanishes if \(a+c=0\). Otherwise it is a line on which
\(t_{12}\) acts by \(a+c\), by \eqref{eq:actions}. For \(c=-1\) and
\((a_1,a_2)=(2,1)\), the orders \((1,2)\) and \((2,1)\) yield ranks one and
zero, respectively. Their common subquotient \(\mc_{I,\mathbf a}(V)\)
therefore vanishes by Theorem~\ref{t:cohomological-partition}.
\end{ex}

\subsection{A spectral condition for factorization}\label{s:spectral}
For a subset \(S\) of a finite label set \(B\), put
\(c_S\coloneqq\sum_{\{s,t\}\subseteq S}t_{st}\in\talg_B\), with the sum over
unordered pairs. For \(x\in\talg_B\) and a finite-dimensional
\(\talg_B\)-module \(N\), write \(\Spec_N(x)\coloneqq\Spec(x|_N)\).

\begin{lem}[Spectral bound after forgetting one point]\label{l:spectra}
Let \(u\notin B\) and let \(N\) be a finite-dimensional
\(\talg_{B\sqcup\{u\}}\)-module. Equip \(N^{\oplus B}\) with either of the two actions in
Proposition~\ref{l:two-term}. For every \(S\subseteq B\),
\begin{equation}\label{eq:spec-push}
 \Spec_{N^{\oplus B}}(c_S)\subseteq\Spec_N(c_S)\cup\Spec_N(c_{S\cup\{u\}}).
\end{equation}
\end{lem}
\begin{proof}
On chains, \(c_S\) acts on the coordinates outside \(S\) by its action on
\(N\). For \(s\in S\), equation~\eqref{eq:actions} gives
\[
 (c_S\cdot v)_s=c_{S\cup\{u\}}v_s-\sum_{t\in S}t_{ut}v_t .
\]
For nonempty \(S\), the diagonal in \(N^{\oplus S}\) carries the action of \(c_S\)
on \(N\), and the quotient carries the componentwise action of
\(c_{S\cup\{u\}}\), as in \cite[Prop.~3.4, (3.10)]{AH}.
The spectra on these subquotients give \eqref{eq:spec-push} on chains
(the case \(S=\varnothing\) has \(c_S=0\)). On cochains,
\eqref{eq:one-point-pairing} gives the negative transpose of the chain
action for \(N^\vee\). Negating its spectrum gives the same inclusion
for the cochain term.
\end{proof}
For KZ-type equations, Oshima~\cite{Oshima17} describes how a one-direction
middle convolution transforms the conjugacy classes of the residues.
For the resulting spectra with multiplicities, see \cite[Lem.~5.8 and Thm.~5.1]{Oshima}.

\begin{cor}[Spectral bound for successive projections]\label{c:iterated-spectra}
Let \(V\) be a finite-dimensional \(\talg_A\)-module and
\(\mathbf a\in(\C^\times)^I\). For \(P\subseteq S\subseteq I\), choose
an ordering \(i_1,\ldots,i_p\) of \(P\) and factor the projection as
\[
 p_{U_P}=p_{\{u_{i_p}\}}\circ\cdots\circ p_{\{u_{i_1}\}}
 \colon \talg_{A\sqcup U_S}\longrightarrow\talg_{A\sqcup U_{S\setminus P}} .
\]
Start with \(W_S(V,\mathbf a_S)\). At the step \(p_{\{u_i\}}\), let
\(\mathfrak f_{u_i}\) denote its kernel and replace the current module
\(E\) by any subquotient of
\[
 H_1(\mathfrak f_{u_i},E)\qquad\text{or}\qquad H^1(\mathfrak f_{u_i},E).
\]
For every resulting module \(N\) and every \(T\subseteq A\sqcup U_{S\setminus P}\),
\begin{equation}\label{eq:iterated-spectra}
 \Spec_N(c_T)\subseteq
 \bigcup_{R\subseteq P}\Spec_{W_S(V,\mathbf a_S)}(c_{T\cup U_R}).
\end{equation}
\end{cor}
\begin{proof}
For \(P=\varnothing\) the two sides coincide. Let \(i\) be the last index
in the ordering and \(E\) the module just before the last projection.
By \eqref{eq:deg}, \(H_1(\mathfrak f_{u_i},E)\) is a submodule of the
degree-one chains and \(H^1(\mathfrak f_{u_i},E)\) is a quotient of the
degree-one cochains. Since passing to a
subquotient cannot enlarge the spectrum, Lemma~\ref{l:spectra} gives
\[
 \Spec_N(c_T)\subseteq\Spec_E(c_T)\cup\Spec_E(c_{T\cup\{u_i\}}).
\]
Applying induction to the two sets on the right gives the terms in
\eqref{eq:iterated-spectra} with \(i\notin R\) and \(i\in R\), respectively.
\end{proof}

\begin{cor}[A spectral criterion for convolution in stages]\label{t:partition}
Let \((V,\rho)\) be a finite-dimensional \(\talg_A\)-module and
\(\mathbf a\in(\C^\times)^I\). Suppose
\begin{equation}\label{eq:spec-test}
 \det(a_i\id_V+\rho(c_S))\ne0\qquad(i\in S\subseteq I).
\end{equation}
For every ordered bipartition \(S=J\sqcup K\) of a subset of \(I\) into
nonempty parts, both connecting maps
\(\Delta_{J,K,!}(V,\mathbf a_S)\) and \(\Delta_{J,K,*}(V,\mathbf a_S)\)
vanish. In particular, \eqref{eq:factor-cohomology} holds.
\end{cor}
\begin{proof}
Fix \(S=J\sqcup K\), with \(j\coloneqq|J|\) and \(k\coloneqq|K|\). In the factorization
\(p_{U_S}=p_{U_K}\circ p_{U_J}\), order the indices as
\(i_1,\ldots,i_{j+k}\), with the indices of \(J\) first.
We show that \(H_k(\kk_K,-)\) preserves exactness of the first sequence
below and \(H^k(\kk_K,-)\) preserves exactness of the second.
\[
\begin{gathered}
 0\to\Ker q_J\to H_j(\kk_{A\sqcup U_K,U_J},W_S(V,\mathbf a_S))
 \xrightarrow{q_J} W_K(\mc_{J,\mathbf a_J}(V),\mathbf a_K)\to0,\\
 0\to W_K(\mc_{J,\mathbf a_J}(V),\mathbf a_K)
 \xrightarrow{\iota_J} H^j(\kk_{A\sqcup U_K,U_J},W_S(V,\mathbf a_S))
 \to\coker\iota_J\to0 .
\end{gathered}
\]
For \(p_{U_J}\), the Hochschild--Serre edge isomorphisms of
Proposition~\ref{l:last-projection} give
\[
\begin{aligned}
 H_j(\kk_{A\sqcup U_K,U_J},W_S(V,\mathbf a_S))
 &\cong H_1(\mathfrak f_{u_{i_j}},\ldots H_1(\mathfrak f_{u_{i_1}},W_S(V,\mathbf a_S))\ldots),\\
 H^j(\kk_{A\sqcup U_K,U_J},W_S(V,\mathbf a_S))
 &\cong H^1(\mathfrak f_{u_{i_j}},\ldots H^1(\mathfrak f_{u_{i_1}},W_S(V,\mathbf a_S))\ldots).
\end{aligned}
\]
Every term of the first short exact sequence is a subquotient of the
displayed homology group, and every term of the second is a subquotient
of the displayed cohomology group.

For \(h=i_{j+1},\ldots,i_{j+k}\) in turn, apply
\(H_1(\mathfrak f_{u_h},-)\) to the first sequence and
\(H^1(\mathfrak f_{u_h},-)\) to the second.
At the step \(h=i_\ell\), put \(P\coloneqq\{i_1,\ldots,i_{\ell-1}\}\supseteq J\).
For any term \(N\) of either sequence just before this step,
Corollary~\ref{c:iterated-spectra} with \(T=\{h,u_h\}\) gives
\[
\begin{aligned}
 \Spec_N(t_{hu_h})
 &\subseteq\bigcup_{R\subseteq P}
 \Spec_{W_S(V,\mathbf a_S)}(c_{\{h,u_h\}\cup U_R})\\
 &=\bigcup_{R\subseteq P}\bigl(a_h+\Spec_V(c_{\{h\}\cup R})\bigr).
\end{aligned}
\]
Indeed, \(p_{S,\rm in}\) forgets \(h\) and relabels \(u_i\) as \(i\),
and only \(t_{hu_h}\) contributes to the twist in \eqref{eq:WI}. Thus
\[
 c_{\{h,u_h\}\cup U_R}\big|_{W_S(V,\mathbf a_S)}
 =a_h\id_V+\rho(c_{\{h\}\cup R}).
\]

Since \(h\in\{h\}\cup R\subseteq I\), condition \eqref{eq:spec-test}
makes \(t_{hu_h}\) invertible on every such \(N\).
For \(\mathfrak f_{u_h}=\kk_{A\sqcup U_{S\setminus(P\cup\{h\})},\{u_h\}}\),
the exactness criterion after \eqref{eq:deg} applies at each step to
\(H_1(\mathfrak f_{u_h},-)\) on the first sequence and
\(H^1(\mathfrak f_{u_h},-)\) on the second. Combining the \(k\) steps
by Proposition~\ref{l:last-projection} gives
\[
\begin{aligned}
 H_k(\kk_K,q_J)\text{ is surjective}
 &\quad\Longrightarrow\quad \Delta_{J,K,!}=0,\\
 H^k(\kk_K,\iota_J)\text{ is injective}
 &\quad\Longrightarrow\quad \Delta_{J,K,*}=0 .
\end{aligned}
\]
\end{proof}

\begin{ex}[Factorization when the determinant vanishes]\label{e:stages-vanishing}
Take \(A\coloneqq\{1,2,3\}\), \(I\coloneqq\{1,2\}\), and \((a_1,a_2)\coloneqq(1,1)\).
Let \(V\) be a line with \((t_{12}|_V,t_{13}|_V,t_{23}|_V)=(-1,1,1)\).
Then \(a_i+t_{12}|_V=0\) for both \(i\in I\).

First forget \(u_1\), so \(J=\{1\}\). The generators \(t_{u_1s}\), for \(s=1,2,3,u_2\) in that order, act by the scalars
\(\mathbf b\coloneqq(1,0,1,-1)\). By \eqref{eq:explicit}, \(q_J\) takes a cycle \(v\)
to the class of \(y\coloneqq(b_sv_s)_s\), where \(y_2=0\) and \(\sum_s y_s=0\).
Every such \(y\) occurs. Since \(\sum_s b_s=1\), each class modulo
\(\C\mathbf b\) with second coordinate zero contains exactly one such \(y\).
Consequently \(\Ker q_J=\{(0,v_2,0,0)\}\), and \([f]\mapsto f_2\)
identifies \(\coker\iota_J\) with \(\C\). By \eqref{eq:actions},
\(t_{u_2 3}\) acts by \(1\) on both, so
\(H_0(\kk_{A,\{u_2\}},\Ker q_J)=H^0(\kk_{A,\{u_2\}},\coker\iota_J)=0\).
By symmetry in \(1,2\), \eqref{eq:partition} holds for either choice of the first direction.

Represent classes in \(\im\iota_J\) by \((0,0,p,q)\), subtracting \(f_1\mathbf b\) from \(f\).
In these coordinates \eqref{eq:actions} gives
\[
 t_{u_2 1}(p,q)=(q,0),\qquad t_{u_2 2}(p,q)=(p,q),\qquad
 t_{u_2 3}(p,q)=(-q,p+2q).
\]
The operator \(t_{u_2\infty}\) is their negative sum, \((p,q)\mapsto(-p,-p-3q)\).
Thus \(t_{u_2 1},t_{u_2 3},t_{u_2\infty}\) have ranks \(1,2,2\), respectively.
By the one-direction rank formula \eqref{eq:rank} and the factorization above,
\(\dim\mc_{I,\mathbf a}(V)=1+2+2-2=3\).
\end{ex}

\section{Multidirectional composition, inversion and irreducibility}\label{s:composition}

We give sufficient conditions under which the composition and inversion
laws for Katz's middle convolution in one variable extend to multidirectional
middle convolution (Theorem~\ref{t:generic}). Under the inversion hypotheses,
one can invert the convolution in any subset of directions by reversing
the signs of the corresponding weights.
Proposition~\ref{p:generic-admissibility}
characterizes the modules that satisfy the hypotheses for inversion on
a nonempty Zariski open set of weights.
For an irreducible input and nonzero weights, the convolution is either
zero or irreducible. In the latter case, it factors according to every
ordered partition of the directions (Theorem~\ref{t:irreducible}).

\subsection{Residues and admissibility in one direction}\label{s:one-law}

We use the residues of \(\eta\) in \(d\Phi=\eta\Phi\).
Thus the residue along \(z_i=z_j\) is \(\rho(t_{ij})\), and that of the
connection \(d-\eta\) is \(-\rho(t_{ij})\) (Definition~\ref{d:pfaff}).

Fix \(d\in A\) and \(a\in\C^\times\). The kernel
\(\mathfrak f_d=\Ker(\talg_A\to\talg_{A\setminus\{d\}})\) is freely
generated by \(t_{dt}\) for \(t\in A\setminus\{d\}\). Define characters of \(\mathfrak f_d\) by
\[
 \chi_{d,s,a}(t_{dt})\coloneqq-a\delta_{st}
       \quad(s,t\in A\setminus\{d\}),\qquad \chi_{d,\infty,a}\coloneqq 0 .
\]

\begin{defn}[One-direction admissibility]\label{d:admissible}
A finite-dimensional \(\talg_A\)-module \((M,\rho_M)\) is \emph{admissible in
direction \(d\) at weight \(a\)} if
\begin{equation*}\tag{\(\admtag{d}{a}\)}\label{eq:one-direction-admissibility}
 H^0(\mathfrak f_d,M\otimes\C_{-\chi_{d,s,a}})=0,\qquad
 H_0(\mathfrak f_d,M\otimes\C_{-\chi_{d,s,a}})=0
 \qquad(s\in A^+\setminus\{d\}).
\end{equation*}
\end{defn}
Equivalently, the restriction of \(M\) to \(\mathfrak f_d\) has neither a
submodule nor a quotient isomorphic to \(\C_{\chi_{d,s,a}}\) for any
\(s\in A^+\setminus\{d\}\). For the coordinate description, write
\[
 T_{d,t}(M,a)\coloneqq\rho_M(t_{dt})\quad(t\in A\setminus\{d\}),\qquad
 T_{d,\infty}(M,a)\coloneqq-a\id_M-\sum_{t\in A\setminus\{d\}}T_{d,t}(M,a).
\]
The two vanishings at \(s\) are equivalent, respectively, to
\begin{equation}\label{eq:local-adm-coordinates}
 \bigcap_{t\in A^+\setminus\{d,s\}}\Ker T_{d,t}(M,a)=0,\qquad
 \sum_{t\in A^+\setminus\{d,s\}}T_{d,t}(M,a)M=M .
\end{equation}
At \(s=\infty\) the twist is trivial. For finite \(s\), the twisted action of \(t_{ds}\) is
\[
 a\id_M+T_{d,s}(M,a)
 =-T_{d,\infty}(M,a)-\sum_{t\in A\setminus\{d,s\}}T_{d,t}(M,a).
\]
Replacing this operator by \(T_{d,\infty}(M,a)\) preserves both the common
kernel and the sum of images.

Let \((V,\rho)\) be a finite-dimensional \(\talg_A\)-module.
Put \(H_d\coloneqq\bigoplus_{s\in A\setminus\{d\}}t_{ds}V\), where \(t_{ds}V\coloneqq\im\rho(t_{ds})\).
Write \(\iota_{d,s}\colon t_{ds}V\to H_d\) and \(\operatorname{pr}_{d,s}\colon H_d\to t_{ds}V\) for the inclusion and projection of the \(s\)-th summand.
Define the maps \(\mathsf p_d,\mathsf q_d\) and, for \(\lambda\in\C\), the endomorphism \(L_{d,\lambda}\) of \(H_d\) by
\begin{equation}\label{eq:coordinate-maps}
 \begin{aligned}
 \mathsf p_d &\colon V\longrightarrow H_d, & v&\longmapsto (\rho(t_{ds})v)_{s\in A\setminus\{d\}},\\
 \mathsf q_d &\colon H_d\longrightarrow V, & z&\longmapsto \sum_{s\in A\setminus\{d\}} z_s,
 \end{aligned}
 \qquad L_{d,\lambda}\coloneqq \lambda\id_{H_d}+\mathsf p_d\mathsf q_d .
\end{equation}
For \(|A|\ge2\), \eqref{eq:one-homological-quotient} and \cite[Thm.~2.10]{Hiroe}
identify \(\mc_{d,a}(V)|_{\mathfrak f_d}\) with the additive middle convolution
of \(V|_{\mathfrak f_d}\) \cite[Defs.~3.1--3.2]{DR}. Under
\(V/\Ker\rho(t_{ds})\cong t_{ds}V\), Yamakawa's injection
\cite[(MC~1)--(MC~2)]{Yamakawa} is \(P^a\colon H_d/\Ker L_{d,a}\to H_d\),
\([z]\mapsto L_{d,a}z\).

\begin{prop}[Coordinates for one direction]\label{l:coordinates}
There is a natural identification of vector spaces
\begin{equation}\label{eq:rank}
 \mc_{d,a}(V)\cong\im L_{d,a}\subseteq H_d,\qquad
 \dim\mc_{d,a}(V)=\sum_{s\in A^+\setminus\{d\}}\operatorname{rank}T_{d,s}(V,a)-\dim V .
\end{equation}
On \(M\coloneqq\im L_{d,a}\), the generators act by
\begin{equation}\label{eq:ops}
 t_{ds}z=\psi_{d,s}^a z_s,\qquad
 \psi_{d,s}^a\coloneqq L_{d,a}\iota_{d,s} \quad (s\in A\setminus\{d\}).
\end{equation}
For distinct \(i,j\in A\setminus\{d\}\) and \(z\in M\),
\begin{equation}\label{eq:G}
 (t_{ij}z)_s=
 \begin{cases}
 \rho(t_{ij}+t_{di}+t_{dj})z_s-\rho(t_{ds})(z_i+z_j),&s\in\{i,j\},\\
 \rho(t_{ij})z_s,&s\notin\{i,j\}.
 \end{cases}
\end{equation}
\end{prop}
\begin{proof}
Put \(u\coloneqq u_d\) and \(N\coloneqq W_{\{d\}}(V,a)\).
On \(N\), we have \(t_{ud}=a\id_V\), \(t_{us}=\rho(t_{ds})\) and
\(t_{ds}=0\) for \(s\ne d\) by \eqref{eq:WI}.
By \eqref{eq:deg} and \(a\ne0\), each class in \(H^1(\mathfrak f_u,N)\)
has a unique representative with \(f_d=0\). Scaling its other entries by
\(a\) gives
\[
 H^1(\mathfrak f_u,N)\xrightarrow{\ \sim\ }\bigoplus_{s\in A\setminus\{d\}}V,
 \qquad [f]\longmapsto\bigl(af_s-\rho(t_{ds})f_d\bigr)_{s\ne d}.
\]
For a cycle \(v\), put \(z_s\coloneqq\rho(t_{ds})v_s\) for \(s\ne d\).
Then \(av_d=-\mathsf q_dz\), so the comparison \eqref{eq:explicit} becomes
\[
 v\longmapsto[(t_{us}v_s)_{s\in A}]
 \longmapsto\bigl(az_s-\rho(t_{ds})av_d\bigr)_{s\ne d}
 =L_{d,a}z .
\]
Every \(z\in H_d\) occurs. Choose \(v_s\) with \(\rho(t_{ds})v_s=z_s\)
for \(s\ne d\) and set \(v_d=-a^{-1}\mathsf q_dz\). This identifies
\(\mc_{d,a}(V)\) naturally with \(\im L_{d,a}\) in the coordinates of
\(P^a\) above. The dimension in \eqref{eq:rank} follows by rank--nullity
from the inverse isomorphisms
\[
 \Ker L_{d,a}\underset{-a^{-1}\mathsf p_d}{\overset{\mathsf q_d}{\rightleftarrows}}
 \Ker(a\id_V+\mathsf q_d\mathsf p_d)=\Ker T_{d,\infty}(V,a).
\]

For \(z\in\im L_{d,a}\), take the representative with \(f_d=0\) and
\(af_s=z_s\) for \(s\ne d\). By \eqref{eq:actions}, the \(d,s\) entries of
\(t_{ds}\star f\) are \(-z_s,z_s\), respectively, and the others vanish.
In the above coordinates this gives Yamakawa's formula \cite[Def.~1.1]{Yamakawa}
\[
 t_{ds}z=a\iota_{d,s}z_s+\mathsf p_d z_s
        =L_{d,a}\iota_{d,s}z_s .
\]
For distinct \(i,j\ne d\), the \(d\)-entry of \(t_{ij}\star f\) is zero.
As \(t_{ij}\) acts on \(N\) by \(\rho(t_{ij})\), \eqref{eq:actions} gives
\[
 a(t_{ij}\star f)_i=\rho(t_{ij}+t_{dj})z_i-\rho(t_{di})z_j,\qquad
 a(t_{ij}\star f)_s=\rho(t_{ij})z_s\quad(s\notin\{d,i,j\}).
\]
Interchanging \(i,j\) gives the \(j\)-entry, proving \eqref{eq:G}
in these coordinates (cf.~\cite[\S4.1]{Hiroe}).
\end{proof}

For \(A=\{d\}\), both groups in \(\admcond{d}{a}\) equal \(V\) since \(\mathfrak f_d=0\).

\begin{lem}[Admissibility in coordinates]\label{l:coordinate-tests}
Put \(M\coloneqq\im L_{d,a}\). For each \(s\in A\setminus\{d\}\), the kernel and image conditions
on \(V\) in \eqref{eq:local-adm-coordinates} are equivalent, respectively,
to injectivity of \(\psi_{d,s}^a\) and
\(\operatorname{pr}_{d,s} M=t_{ds}V\). At \(s=\infty\) they are equivalent, respectively, to
injectivity of \(\mathsf p_d\) and surjectivity of \(\mathsf q_d\).
\end{lem}
\begin{proof}
For \(s\in A\setminus\{d\}\), the \(s\)-th column and row of
\(L_{d,a}=a\id_{H_d}+\mathsf p_d\mathsf q_d\) give
\[
 \begin{aligned}
  (\psi_{d,s}^a h)_t
     &=\begin{cases}(a\id+\rho(t_{ds}))h,&t=s,\\ \rho(t_{dt}) h,&t\ne s,\end{cases}
     &&(h\in t_{ds}V),\\
  \operatorname{pr}_{d,s} M
     &=\rho(t_{ds})\Bigl((a\id+\rho(t_{ds}))V+\sum_{t\in A\setminus\{d,s\}}\rho(t_{dt})V\Bigr).
 \end{aligned}
\]
Since \(a\ne0\), we have \(\Ker(a\id+\rho(t_{ds}))\subseteq t_{ds}V\) and
\(\Ker\rho(t_{ds})\subseteq(a\id+\rho(t_{ds}))V\).
Replacing the shifted residue as in \eqref{eq:local-adm-coordinates} now gives
\[
 \Ker\psi_{d,s}^a=\bigcap_{t\in A^+\setminus\{d,s\}}\Ker T_{d,t}(V,a),\qquad
 t_{ds}V/\operatorname{pr}_{d,s}M
 \cong V\Big/\sum_{t\in A^+\setminus\{d,s\}}T_{d,t}(V,a)V .
\]
For \(s=\infty\), the assertions follow from
\(\Ker \mathsf p_d=\bigcap_{t\in A\setminus\{d\}}\Ker \rho(t_{dt})\) and \(\im \mathsf q_d=\sum_{t\in A\setminus\{d\}}\rho(t_{dt})V\).
\end{proof}

We use the equivariant maps of \cite[Thms.~2.15--2.16]{Hiroe} and
check their bijectivity at fixed weights in Yamakawa's coordinates.
\begin{prop}[One-direction composition at fixed weights]\label{l:transport}
Let \(a,b\in\C^\times\) and \(M\coloneqq\mc_{d,a}(V)\). Suppose the two groups in \(\admcond{d}{a}\) vanish for \(V\) at every \(s\in A\setminus\{d\}\).
\begin{enumerate}
\item\label{part:one-addition} If \(a+b\ne0\), there is a natural \(\talg_A\)-isomorphism
\(\mc_{d,b}(M)\xrightarrow{\sim}\mc_{d,a+b}(V)\).
\item\label{part:one-inverse} If \(b=-a\) and these groups also vanish at \(s=\infty\),
there is a natural \(\talg_A\)-isomorphism
\(\mc_{d,-a}(M)\xrightarrow{\sim}V\).
\item\label{part:one-return} Under the hypotheses of \textup{(\ref{part:one-inverse})},
\(M\) is admissible in direction \(d\) at weight \(-a\).
\end{enumerate}
\end{prop}
\begin{proof}
For \(A=\{d\}\), \(M=0\) and admissibility at infinity forces \(V=0\).
Assume \(|A|\ge2\). By Lemma~\ref{l:coordinate-tests}, the hypotheses at
finite \(s\ne d\) make \(\psi_{d,s}^a\) injective and
\(\operatorname{pr}_{d,s}|_M\) surjective. For \(m_s\in t_{ds}V\), choose \(m\in M\) with
\(\operatorname{pr}_{d,s}m=m_s\). Then \eqref{eq:ops} gives the isomorphism
\(t_{ds}V\xrightarrow{\sim}t_{ds}M\), \(m_s\mapsto\psi_{d,s}^a m_s=t_{ds}m\).
In these coordinates \eqref{eq:coordinate-maps} for \(M\) gives
\[
 {\mathsf p}'_d\colon M\hookrightarrow H_d,\qquad
 {\mathsf q}'_d\colon H_d\to M,\quad z\mapsto\sum_s\psi_{d,s}^a z_s=L_{d,a}z,
 \qquad L'_{d,b}\coloneqq b\id_{H_d}+{\mathsf p}'_d{\mathsf q}'_d=L_{d,a+b}.
\]

\emph{(\ref{part:one-addition})--(\ref{part:one-inverse}) Composition and inversion.}
In the direct sum coordinates of \cite[Prop.~2.8]{Hiroe}, we use the
\(\talg_A\)-equivariant map with the positive sign in \cite[proof of Thm.~2.16]{Hiroe}
\[
 (v_{ij})_{i,j}\longmapsto(w_i)_i,\qquad
 w_i\coloneqq av_{ii}+\sum_j\rho(t_{dj})v_{ij}\qquad(i,j\in A\setminus\{d\}).
\]
By Proposition~\ref{l:coordinates}, row \(i\) represents
\(m^{(i)}\coloneqq L_{d,a}((\rho(t_{dj})v_{ij})_j)\in M\). Its diagonal entry is
\[
 m^{(i)}_i=a\rho(t_{di})v_{ii}+\rho(t_{di})\sum_j\rho(t_{dj})v_{ij}
 =\rho(t_{di})w_i .
\]
Since \(t_{di}m^{(i)}=\psi_{d,i}^a m^{(i)}_i\), the tuple for the second
convolution in \(H_d\) is \((m^{(i)}_i)_i\). For \(a+b\ne0\),
\[
 L'_{d,b}((m^{(i)}_i)_i)=L_{d,a+b}((\rho(t_{di})w_i)_i),
\]
so the induced map is the identity on \(\im L_{d,a+b}\).

For \(b=-a\), compose with \((w_i)_i\mapsto\sum_i\rho(t_{di})w_i\)
as in \cite[Thm.~2.15, (5)]{Hiroe}. At infinity Lemma~\ref{l:coordinate-tests}
gives \(\Ker\mathsf p_d=0\) and \(\im\mathsf q_d=V\). Since
\(L'_{d,-a}((m^{(i)}_i)_i)=\mathsf p_d\sum_i\rho(t_{di})w_i\),
the composite is \(\mathsf p_d^{-1}\colon\mathsf p_d V\xrightarrow{\sim}V\).
Both maps are natural by their componentwise formulas.

\emph{(\ref{part:one-return}) Admissibility of \(M\).}
By Lemma~\ref{l:coordinate-tests}, injectivity of \({\mathsf p}'_d\) and
surjectivity of \({\mathsf q}'_d\) give admissibility at infinity.
At each finite \(s\ne d\), the same lemma applies since
\[
 L'_{d,-a}\iota_{d,s}=\mathsf p_d|_{t_{ds}V}\ \text{is injective},\qquad
 \operatorname{pr}_{d,s}(\im L'_{d,-a})=\operatorname{pr}_{d,s}(\mathsf p_d V)=t_{ds}V .
\]
\end{proof}

\begin{rem}[Dettweiler--Reiter conditions]\label{r:dr-fixed-weights}
For finite \(s\), \eqref{eq:local-adm-coordinates} gives the additive
Dettweiler--Reiter conditions \((*)\) and \((**)\) of
\cite[\S3, App.~A]{DR00} and \cite[Thm.~2.11]{Hiroe} with shifted residue
\(\rho(t_{ds})+a\id_V\). For \(|A|\ge2\), imposing the unshifted conditions
at all finite \(s\) gives the two conditions at infinity in Proposition~\ref{l:transport}.
\end{rem}

\subsection{Composition and inversion}\label{s:fixed-inverse}

Fix \(I\subseteq A\). To allow cancellation of weights, set
\begin{equation}\label{eq:weight-support}
 \operatorname{supp}\mathbf w\coloneqq\{i\in I:w_i\ne0\},\qquad
 \mc_{\mathbf w}\coloneqq\mc_{\operatorname{supp}\mathbf w,\,\mathbf w_{\operatorname{supp}\mathbf w}}
 \qquad(\mathbf w\in\C^I).
\end{equation}
For \(J\subseteq I\), we use \eqref{eq:weight-support} with \(J\) in place of \(I\)
to define \(\mc_{\mathbf w_J}\). In particular,
\(\mc_{\mathbf 0}=\mc_\varnothing=\id\). In one direction put \(\mc_{i,0}\coloneqq\id\).

For \((M,\mathbf w)\), we apply \eqref{eq:factor-cohomology} to \(M\)
with direction set \(\operatorname{supp}\mathbf w\) and weights
\(\mathbf w_{\operatorname{supp}\mathbf w}\). The condition tests every
subset of the support of size at least two, so it passes to
\((M,\mathbf w_J)\) for every \(J\subseteq\operatorname{supp}\mathbf w\).

\begin{defn}[Composition in a prescribed order]\label{d:composition-order}
Let \(\mathbf a,\mathbf b\in\C^I\), and fix an order
\(\sigma=(i_1,\ldots,i_m)\) of \(\operatorname{supp}\mathbf b\).
Write \(\mathbf 1_i\) for the \(i\)-th coordinate vector of \(\C^I\) and set
\begin{equation}\label{eq:intermediate-weights}
 \mathbf w_\sigma^{(k)}\coloneqq\mathbf a+\sum_{\ell=1}^{k}b_{i_\ell}\mathbf 1_{i_\ell}
 \qquad(0\le k\le m).
\end{equation}
Let \(\mathcal C^\sigma_{I;\mathbf a,\mathbf b}\) be the full subcategory of
finite-dimensional \(\talg_A\)-modules \(V\) with the following properties.
\begin{enumerate}
\item\label{part:composition-factor} The pairs
\((\mc_{\mathbf a}(V),\mathbf b)\) and
\((V,\mathbf w_\sigma^{(k)})\), \(0\le k\le m\), satisfy \eqref{eq:factor-cohomology}.
\item\label{part:composition-local} For \(1\le k\le m\), omit direction \(i_k\) by putting
\begin{equation}\label{eq:step-input}
 N_k^\sigma(V)\coloneqq\mc_{\mathbf w_\sigma^{(k-1)}-a_{i_k}\mathbf 1_{i_k}}(V),
\end{equation}
since the \(i_k\)-th component of \(\mathbf w_\sigma^{(k-1)}\) is \(a_{i_k}\).
If \(a_{i_k}\ne0\), the two degree-zero groups in \(\admcond{i_k}{a_{i_k}}\)
vanish on \(N_k^\sigma(V)\) for every \(s\in A\setminus\{i_k\}\).
When \(a_{i_k}+b_{i_k}=0\), they also vanish for \(s=\infty\).
\end{enumerate}
\end{defn}

\begin{samepage}
\begin{defn}[Admissibility at fixed weights]\label{d:multi-admissible}
For \(\mathbf a\in(\C^\times)^I\), let \(\mathcal A_{I,\mathbf a}\)
be the full subcategory of finite-dimensional \(\talg_A\)-modules \(V\)
satisfying the following conditions.
\begin{enumerate}
\item\label{part:admissible-factor} Both \((V,\mathbf a)\) and
\((\mc_{\mathbf a}(V),-\mathbf a)\) satisfy \eqref{eq:factor-cohomology}.
\item\label{part:admissible-partials} For each \(J\subsetneq I\) and
\(i\in I\setminus J\), \(\mc_{\mathbf a_J}(V)\) is admissible in direction \(i\) at weight \(a_i\).
\end{enumerate}
\end{defn}
\end{samepage}

\begin{thm}[Composition and inversion]\label{t:generic}
Fix \(I\subseteq A\).
\begin{enumerate}
\item\label{part:addition} \emph{Composition.}
For \(\mathbf a,\mathbf b\in\C^I\) and any order \(\sigma\) of
\(\operatorname{supp}\mathbf b\), there is a natural isomorphism of functors
from \(\mathcal C^\sigma_{I;\mathbf a,\mathbf b}\) to
\(\mathrm{Rep}_{\mathrm{fd}}(\talg_A)\),
\begin{equation}\label{eq:fixed-law}
 \mc_{\mathbf b}\circ\mc_{\mathbf a}\cong\mc_{\mathbf a+\mathbf b}.
\end{equation}

\item\label{part:cancellation} \emph{Partial inversion.}
For \(\mathbf a\in(\C^\times)^I\) and \(K\subseteq I\), there is an
isomorphism natural in \(V\in\mathcal A_{I,\mathbf a}\),
\begin{equation}\label{eq:partial-inverse}
 \mc_{-\mathbf a_K}\bigl(\mc_{\mathbf a}(V)\bigr)\cong \mc_{\mathbf a_{I\setminus K}}(V).
\end{equation}
The functor \(\mc_{\mathbf a}\colon\mathcal A_{I,\mathbf a}\to
\mathcal A_{I,-\mathbf a}\) is an equivalence with quasi-inverse \(\mc_{-\mathbf a}\).

\end{enumerate}
\end{thm}

\begin{proof}[Proof of Theorem~\ref{t:generic}\textup{(\ref{part:addition})}]
Fix \(V\in\mathcal C^\sigma_{I;\mathbf a,\mathbf b}\).
Factor the outer convolution \(\mc_{\mathbf b}\) on \(\mc_{\mathbf a}(V)\)
in the order \(\sigma\) by \eqref{eq:factor-cohomology}.
For \(1\le k\le m\) and \(i=i_k\), the weights
\(\mathbf w_\sigma^{(k-1)}\) and \(\mathbf w_\sigma^{(k)}\) agree away
from \(i\) by \eqref{eq:intermediate-weights}. Factor each convolution
with \(i\) last whenever \(i\) belongs to its support.
With \(N_k^\sigma(V)\) as in \eqref{eq:step-input}, we obtain
\[
 \begin{aligned}
 \mc_{i,b_i}\bigl(\mc_{\mathbf w_\sigma^{(k-1)}}(V)\bigr)
   &\cong \mc_{i,b_i}\bigl(\mc_{i,a_i}(N_k^\sigma(V))\bigr)\\
   &\cong \mc_{i,a_i+b_i}(N_k^\sigma(V))
    \cong \mc_{\mathbf w_\sigma^{(k)}}(V).
 \end{aligned}
\]
The outer isomorphisms use \eqref{eq:factor-cohomology} and the zero-weight
convention~\eqref{eq:weight-support}. The middle isomorphism is the identity
if \(a_i=0\). Otherwise Definition~\ref{d:composition-order}
supplies the hypotheses of Proposition~\ref{l:transport}, including the
condition at infinity if \(a_i+b_i=0\).
Composing these natural isomorphisms from \(\mathbf w_\sigma^{(0)}=\mathbf a\)
to \(\mathbf w_\sigma^{(m)}=\mathbf a+\mathbf b\) proves \eqref{eq:fixed-law}.
\end{proof}

\begin{proof}[Proof of Theorem~\ref{t:generic}\textup{(\ref{part:cancellation})}]
Take \(b_i=-a_i\) for \(i\in K\) and \(b_i=0\) elsewhere.
For any order \(\sigma=(i_1,\ldots,i_m)\) of \(K\), the intermediate
weight \(\mathbf w_\sigma^{(k)}\) is \(\mathbf a\) restricted to
\(I\setminus\{i_1,\ldots,i_k\}\) and extended by zero. For
\(V\in\mathcal A_{I,\mathbf a}\), condition~\eqref{eq:factor-cohomology}
for \((V,\mathbf w_\sigma^{(k)})\) and \((\mc_{\mathbf a}(V),\mathbf b)\) follows by
restriction from \((V,\mathbf a)\) and \((\mc_{\mathbf a}(V),-\mathbf a)\), respectively.
The input \(N_k^\sigma(V)=\mc_{\mathbf w_\sigma^{(k)}}(V)\) is admissible
in direction \(i_k\) by Definition~\ref{d:multi-admissible}.
Thus \(V\in\mathcal C^\sigma_{I;\mathbf a,\mathbf b}\), and
\eqref{eq:fixed-law} gives \eqref{eq:partial-inverse}.

In particular, \(\mc_{-\mathbf a}\bigl(\mc_{\mathbf a}(V)\bigr)\cong V\), so the two pairs in
Definition~\ref{d:multi-admissible}\textup{(\ref{part:admissible-factor})}
for \(\mc_{\mathbf a}(V)\) at \(-\mathbf a\) are the original pairs in reverse order up
to isomorphism. For \(J\subsetneq I\) and \(i\in I\setminus J\), partial
inversion and \eqref{eq:factor-cohomology} for \((V,\mathbf a)\) give
\[
 \mc_{-\mathbf a_J}\bigl(\mc_{\mathbf a}(V)\bigr)
 \cong\mc_{\mathbf a_{I\setminus J}}(V)
 \cong\mc_{i,a_i}\bigl(\mc_{\mathbf a_{I\setminus(J\cup\{i\})}}(V)\bigr).
\]
The input on the right is admissible in direction \(i\) at \(a_i\).
By Proposition~\ref{l:transport}\textup{(\ref{part:one-return})}, the left
side is admissible in the same direction at \(-a_i\).
This proves \(\mc_{\mathbf a}(V)\in\mathcal A_{I,-\mathbf a}\).
Taking \(K=I\) in \eqref{eq:partial-inverse} at \(\mathbf a\) and at
\(-\mathbf a\) gives the two natural isomorphisms defining the equivalence.
\end{proof}

\subsection{Admissibility at general weights}\label{s:general-law}
For a fixed input, a statement holds for \emph{general weights} if it holds
on a nonempty Zariski open subset of \((\C^\times)^I\).

\begin{lem}[Degree-zero vanishing in the remaining directions]\label{l:other-fibre}
Let \((V,\rho)\) be a finite-dimensional \(\talg_A\)-module,
\(d,h\in A\) distinct, and \(a\ne0\).
If the \(H^0\) condition in \(\admcond{d}{a}\) holds on \(V\) at \(s=h\), then
\[
 H^0(\mathfrak f_h,V)=0\quad\Longrightarrow\quad
 H^0(\mathfrak f_h,\mc_{d,a}(V))=0.
\]
Under the \(H_0\) condition at \(s=h\), the same implication holds for \(H_0\).
\end{lem}
\begin{proof}
Suppose \(H^0(\mathfrak f_h,V)=0\) and take
\(z\in(\im L_{d,a})^{\mathfrak f_h}\). Then
\(t_{dh}z=\psi_{d,h}^a z_h=0\) by \eqref{eq:ops}.
By \eqref{eq:local-adm-coordinates} and Lemma~\ref{l:coordinate-tests},
\(\psi_{d,h}^a\) is injective, so
\(z_h=0\). For \(s\in A\setminus\{d,h\}\), equation \eqref{eq:G} gives
\[
 0=(t_{hs}z)_t=
 \begin{cases}
 -\rho(t_{dh})z_s,&t=h,\\
 \rho(t_{hs}+t_{dh})z_s,&t=s,\\
 \rho(t_{hs})z_t,&t\notin\{h,s\}.
 \end{cases}
\]
Hence \(\rho(t_{dh})\) and every \(\rho(t_{hs})\) for \(s\in A\setminus\{d,h\}\)
kill each entry of \(z\). These operators represent the generators of
\(\mathfrak f_h\), so each entry lies in \(V^{\mathfrak f_h}=0\).
The image condition on \(V\) is dual to the kernel condition on \(V^\vee\)
at weight \(-a\). The assertion for \(H_0\) follows by applying the first
assertion to \(V^\vee\) and using Corollary~\ref{c:duality}.
\end{proof}

\begin{prop}[Admissibility at general weights]\label{p:generic-admissibility}
For a finite-dimensional \(\talg_A\)-module \(V\), the following are equivalent.
\begin{enumerate}
\item \(H^0(\mathfrak f_i,V)=H_0(\mathfrak f_i,V)=0\) for every \(i\in I\).
\item \(V\in\mathcal A_{I,\mathbf a}\) for general
\(\mathbf a\in(\C^\times)^I\).
\item \(V\in\mathcal A_{I,\mathbf a}\) for some
\(\mathbf a\in(\C^\times)^I\).
\end{enumerate}
\end{prop}
\begin{proof}
In this proof write \(V_J\coloneqq\mc_{\mathbf a_J}(V)\) for \(J\subseteq I\),
so \(V_\varnothing=V\). Assume (1). In the Aomoto complexes defining \(V_J\), the differentials,
contravariant maps and actions of the DK generators have entries in \(\C[\mathbf a_J]\).
Row reduction over \(\C(\mathbf a_J)\) gives matrices for the induced
action on \(V_J\) which specialize wherever the chosen pivots and
denominators are nonzero. On a common nonempty open set,
\eqref{eq:spec-test} holds on \(V\) and, for every \(J\subseteq I\) and \(j\in I\setminus J\),
\[
 \begin{aligned}
  -a_j&\notin\Spec_{V_J}(t_{js}) &&(s\in A\setminus\{j\}),\\
  a_i-a_j&\notin\Spec_{V_J}(c_S) &&(i,j\in S\subseteq I,\ i\ne j).
 \end{aligned}
\]
Indeed, the determinants in \eqref{eq:spec-test} are monic in \(a_i\).
The action on \(V_J\) is independent of \(a_j\), so the determinants
in the display have nonzero leading coefficient in \(a_j\).
Simultaneous nonvanishing of these finitely many pivots, denominators
and determinants defines the required open set.

Corollary~\ref{t:partition} gives \eqref{eq:factor-cohomology} for
\((V,\mathbf a)\). Since \(-a_j\notin\Spec_{V_J}(t_{js})\), the action of \(t_{js}\)
is invertible on \(V_J\otimes\C_{-\chi_{j,s,a_j}}\), giving both finite-label
vanishings in \(\admcond{j}{a_j}\). Fix \(j\in I\setminus J\) for the condition
at \(s=\infty\). For \(P\subsetneq J\) and \(d\in J\setminus P\),
the same exclusion gives \(-a_d\notin\Spec_{V_P}(t_{dj})\).
Lemma~\ref{l:other-fibre} therefore carries the vanishings of
\(H^0(\mathfrak f_j,-)\) and \(H_0(\mathfrak f_j,-)\) from \(V_P\) to
\(\mc_{d,a_d}(V_P)\cong V_{P\cup\{d\}}\). Starting with (1) at \(P=\varnothing\)
proves both vanishings for \(V_J\).

For \((V_I,-\mathbf a)\) the test \eqref{eq:spec-test} requires
\(a_i\notin\Spec_{V_I}(c_S)\) for \(i\in S\subseteq I\).
For \(i\in S\subseteq P\subseteq I\) and \(j\in S\setminus\{i\}\), factor
\(V_P\) with \(j\) last and put \(P'\coloneqq P\setminus\{j\}\).
On \(W_{\{j\}}(V_{P'},a_j)\), the elements \(c_S\) and \(c_{S\cup\{u_j\}}\)
act by \(c_{S\setminus\{j\}}\) and \(c_S+a_j\id\), respectively.
Applying \eqref{eq:spec-push} to the degree-one cochains containing
\(V_P\) as a subquotient gives
\[
 \Spec_{V_P}(c_S)
 \subseteq \Spec_{V_{P'}}(c_{S\setminus\{j\}})
          \cup \{a_j+\lambda:\lambda\in\Spec_{V_{P'}}(c_S)\}.
\]
Since \(a_i-a_j\notin\Spec_{V_{P'}}(c_S)\), the second set excludes \(a_i\).
Starting at \(P=I\) and removing each \(j\in S\setminus\{i\}\) would
therefore place any eigenvalue \(a_i\) of \(c_S|_{V_I}\) in the spectrum
of \(c_{\{i\}}=0\). Since \(a_i\ne0\), Corollary~\ref{t:partition}
gives \eqref{eq:factor-cohomology} for \((V_I,-\mathbf a)\), proving (2).

Condition (2) implies (3). Taking \(J=\varnothing\)
and \(s=\infty\) in Definition~\ref{d:multi-admissible} shows that (3)
implies (1).
\end{proof}

\subsection{Irreducibility}\label{s:irred}

By Theorem~\ref{t:cohomological-partition}, simultaneous convolution is a
subquotient of every ordered composition of one-direction convolutions.
To prove Theorem~\ref{t:irreducible}, we first show that each one-direction
convolution preserves irreducibility whenever its image is nonzero.
The key is to use the action of all the generators of \(\talg_A\), including
the \(t_{ij}\) with \(i,j\ne d\) for the chosen direction \(d\).

\begin{prop}[One direction on an irreducible input]\label{l:simple-step}
For an irreducible finite-dimensional \(\talg_A\)-module \((V,\rho)\),
\(d\in A\) and \(a\in\C^\times\), the module \(\mc_{d,a}(V)\) is irreducible or zero.
\end{prop}
\begin{proof}
Put \(M\coloneqq\im L_{d,a}\). For a nonzero \(\talg_A\)-submodule \(Y\subseteq M\), set
\(Y_s\coloneqq\operatorname{pr}_{d,s}Y\) and \(Y_\Sigma\coloneqq\sum_{s\in A\setminus\{d\}}Y_s\subseteq V\).
For \(z\in Y\), the \(t\)-coordinate of \(t_{ds}z\) is
\(\rho(t_{dt})z_s+\delta_{st}az_s\in Y_t\). When \(s=t\), the term
\(az_s\) also lies in \(Y_s\), so \(\rho(t_{dt})Y_s\subseteq Y_t\) for all \(s,t\).
For distinct \(i,j\in A\setminus\{d\}\) and \(z\in Y\), we have
\((t_{ij}z)_s\in Y_s\). For \(s\notin\{i,j\}\) this entry is
\(\rho(t_{ij})z_s\). For \(s\in\{i,j\}\), equation~\eqref{eq:G} gives
\[
 (t_{ij}z)_s-\rho(t_{ij})z_s
 =\underbrace{\rho(t_{di})z_s}_{\in Y_i}
  +\underbrace{\rho(t_{dj})z_s}_{\in Y_j}
  -\underbrace{\rho(t_{ds})(z_i+z_j)}_{\in Y_s}.
\]
Thus \(\rho(t_{ij})Y_s\subseteq Y_\Sigma\)
for all \(s\). The nonzero subspace \(Y_\Sigma\) is stable under every
generator of \(\talg_A\) and hence equals \(V\). It follows that
\(t_{dt}V=\rho(t_{dt})Y_\Sigma\subseteq Y_t\subseteq t_{dt}V\) for each \(t\).
Using \eqref{eq:ops} once more, we obtain
\[
 M=L_{d,a}H_d
   =\sum_{t\in A\setminus\{d\}}L_{d,a}\iota_{d,t}Y_t
   =\sum_{t\in A\setminus\{d\}}t_{dt}Y\subseteq Y.
\]
Thus every nonzero submodule \(Y\subseteq M\) equals \(M\), proving
irreducibility whenever \(\mc_{d,a}(V)\ne0\).
\end{proof}

The one-direction result of \cite[Cor.~2.14]{Hiroe} assumes the
Dettweiler--Reiter conditions and irreducibility of \(V|_{\mathfrak f_d}\).
Marin proves the latter when \(V\) admits a symmetric group action with
\(\sigma\rho(t_{ij})\sigma^{-1}=\rho(t_{\sigma(i)\sigma(j)})\) and each
transposition \((i\,j)\) acts by a polynomial in \(\rho(t_{ij})\)
\cite[Def.~5.10, Prop.~5.11]{Marin}. Proposition~\ref{l:simple-step}
uses only irreducibility over \(\talg_A\), through the actions
\eqref{eq:ops} and \eqref{eq:G}.

\begin{lem}[Nonvanishing in one direction]\label{l:simple-admissibility}
Let \((V,\rho)\) be an irreducible finite-dimensional \(\talg_A\)-module,
\(d\in A\) and \(a\in\C^\times\). Then \(\mc_{d,a}(V)\ne0\) if and only if
\(V\) is admissible in direction \(d\) at weight \(a\).
\end{lem}
\begin{proof}
For \(s\in A^+\setminus\{d\}\), extend \(\chi_{d,s,a}\) from \(\mathfrak f_d\) to
\(\talg_A\) by assigning zero to
the generators \(t_{ij}\) with \(i,j\ne d\). This respects \eqref{eq:DK}
since a character annihilates brackets. The twist
\(\widetilde V\coloneqq V\otimes\C_{-\chi_{d,s,a}}\) is irreducible.
As \(\mathfrak f_d\) is an ideal, \(\widetilde V^{\mathfrak f_d}\) and
\(\mathfrak f_d \widetilde V\) are \(\talg_A\)-submodules. Thus either
\(H^0(\mathfrak f_d,\widetilde V)\ne0\) or \(H_0(\mathfrak f_d,\widetilde V)\ne0\)
implies \(\mathfrak f_d \widetilde V=0\). In this case \(\mathfrak f_d\) acts on
\(V\) by the character \(\chi_{d,s,a}\). At \(s=\infty\) all
\(\rho(t_{dt})\) vanish, so \(H_d=0\). At a finite \(s\), the only nonzero
\(\rho(t_{dt})\) is \(\rho(t_{ds})=-a\id_V\), so \(H_d=V\)
and \(L_{d,a}=a\id_V+\rho(t_{ds})=0\).
Hence failure of admissibility gives \(\mc_{d,a}(V)=0\) by \eqref{eq:rank}.
Conversely, admissibility gives \(\mc_{d,-a}\bigl(\mc_{d,a}(V)\bigr)\cong V\ne0\)
by Proposition~\ref{l:transport}(\ref{part:one-inverse}).
\end{proof}

\begin{thm}[Factorization and partial inversion on irreducible inputs]\label{t:irreducible}
Fix \(I\subseteq A\) and let \(V\) range over the irreducible finite-dimensional
\(\talg_A\)-modules.
\begin{enumerate}
\item For fixed \(\mathbf a\in(\C^\times)^I\), \(\mc_{\mathbf a}(V)\) is irreducible or zero.
On the full subcategory where \(\mc_{\mathbf a}(V)\ne\nobreak 0\), every ordered
partition \(I=I_1\sqcup\cdots\sqcup I_m\) gives a natural isomorphism
\[
 \mc_{\mathbf a}(V)\cong
 \bigl(\mc_{\mathbf a_{I_m}}\circ\cdots\circ\mc_{\mathbf a_{I_1}}\bigr)(V).
\]
\item\label{part:irred-inverse} On the same subcategory, every ordering
\((i_1,\ldots,i_k)\) of \(K\subseteq I\) gives a natural isomorphism
\[
 \bigl(\mc_{i_k,-a_{i_k}}\circ\cdots\circ\mc_{i_1,-a_{i_1}}\bigr)
 \bigl(\mc_{\mathbf a}(V)\bigr)
 \cong \mc_{\mathbf a_{I\setminus K}}(V).
\]
The simultaneous convolution \(\mc_{-\mathbf a_K}\bigl(\mc_{\mathbf a}(V)\bigr)\)
is either zero or isomorphic to \(\mc_{\mathbf a_{I\setminus K}}(V)\).
This isomorphism is natural on the full subcategory where the simultaneous
convolution is nonzero.
\item\label{part:irred-general} For fixed \(V\), \(\mc_{\mathbf a}(V)\ne0\)
for general \(\mathbf a\in(\C^\times)^I\) if and only if
\[
 H^0(\mathfrak f_i,V)=H_0(\mathfrak f_i,V)=0\qquad(i\in I).
\]
If this condition fails, \(\mc_{\mathbf a}(V)=0\) for every \(\mathbf a\in(\C^\times)^I\).
\end{enumerate}
\end{thm}
\begin{proof}
Let \(V\) be irreducible. Every iterate of the one-direction convolutions
on \(V\) is irreducible or zero by Proposition~\ref{l:simple-step}.
The same holds for \(\mc_{\mathbf a}(V)\), a subquotient of each iterate
by Theorem~\ref{t:cohomological-partition}.

Suppose \(\mc_{\mathbf a}(V)\ne0\). For \(I=J\sqcup K\) with both parts
nonempty, \eqref{eq:subquotient} gives natural maps
\[
 \mc_{\mathbf a_K}\bigl(\mc_{\mathbf a_J}(V)\bigr)
 \ \hookleftarrow\ \mathcal D_{U_K,W_K(\mc_{\mathbf a_J}(V),\mathbf a_K)}(\Ker\Delta_{J,K,!})
 \ \twoheadrightarrow\ \mc_{\mathbf a}(V).
\]
All three modules are nonzero. Applying the preceding assertion first to
\(\mc_{\mathbf a_J}(V)\) and then to its convolution in \(K\) shows that
the leftmost module is irreducible. Both arrows are therefore isomorphisms.
For an ordered partition, take \(K=I_m\) and repeat the argument for
\(\mc_{\mathbf a_J}(V)\) with \(J=I_1\sqcup\cdots\sqcup I_{m-1}\).

In particular, \(\mc_{\mathbf a_S}(V)\ne0\) for every \(S\subseteq I\).
For \(i\in S\), placing \(i\) last gives
\[
 \mc_{\mathbf a_S}(V)
 \cong\mc_{i,a_i}\bigl(\mc_{\mathbf a_{S\setminus\{i\}}}(V)\bigr)\ne0 .
\]
By Lemma~\ref{l:simple-admissibility}, the irreducible input
\(\mc_{\mathbf a_{S\setminus\{i\}}}(V)\) is admissible in direction \(i\)
at \(a_i\). Proposition~\ref{l:transport}\textup{(\ref{part:one-inverse})} gives
\[
 \mc_{i,-a_i}\bigl(\mc_{\mathbf a_S}(V)\bigr)
 \cong\mc_{\mathbf a_{S\setminus\{i\}}}(V)
\]
naturally in \(V\). Iteration proves the first assertion of
\textup{(\ref{part:irred-inverse})}. If \(\mc_{-\mathbf a_K}\bigl(\mc_{\mathbf a}(V)\bigr)\)
is nonzero, the ordered partition result applied to the irreducible
input \(\mc_{\mathbf a}(V)\) identifies this convolution with the same iterate.

Finally, the ideal argument in the proof of Lemma~\ref{l:simple-admissibility}
at \(s=\infty\) shows that \(H^0(\mathfrak f_i,V)=H_0(\mathfrak f_i,V)=0\)
precisely when \(\mathfrak f_i\) acts nontrivially. If some \(\mathfrak f_i\)
acts trivially, the iterate starting with \(i\) vanishes by \eqref{eq:rank},
so \(\mc_{\mathbf a}(V)=0\).
If both groups vanish for every \(i\in I\), Proposition~\ref{p:generic-admissibility}
gives \(V\in\mathcal A_{I,\mathbf a}\) for general \(\mathbf a\).
For these weights \eqref{eq:partial-inverse} gives
\(\mc_{-\mathbf a}\bigl(\mc_{\mathbf a}(V)\bigr)\cong V\ne0\),
so \(\mc_{\mathbf a}(V)\ne0\).
\end{proof}

\section[Rank-one coefficients and the Knizhnik--Zamolodchikov equations]{Rank-one coefficients and the\\Knizhnik--Zamolodchikov equations}\label{s:kz}
When each simple root occurs once, Theorems~\ref{t:gm-comparison}
and~\ref{t:sv-isomorphism} identify the connections on top Lie algebra
cohomology and on the dual KZ module with the same Gauss--Manin connection
for sufficiently large \(|\kappa|\). Comparing their residues gives an
isomorphism of the first two connections for every \(\kappa\ne0\)
(Corollary~\ref{c:dk-kz}). The tensor product of Shapovalov forms then
induces our comparison map up to a nonzero scalar (Corollary~\ref{c:sv-kz}).

We give a rank criterion for middle cohomology to realize the reduced
dual KZ system (Corollary~\ref{c:middle-reduced-kz}). Under the matching
condition~\eqref{eq:kz-matching}, this middle cohomology is a character twist
of middle convolution of a one-dimensional module (Corollary~\ref{c:reduced-kz}).

Throughout this section
\(U=\{u_1,\ldots,u_r\}\), \(r\ge1\), and \(|A|\ge2\).

\subsection{Rank-one coefficients and the KZ connection}\label{s:kz-multilinear}
Let \(\C_{\mathbf b}\) be the one-dimensional \(\talg_{A\sqcup U}\)-module
with character \(\rho(t_{st})=b_{st}=b_{ts}\), and put
\(b_H\coloneqq b_{st}\) for \(H=H_{st}(z)\).
Since the coefficient space is \(\C\), the relative Aomoto complexes
in \eqref{eq:relative-aomoto} take the form
\[
 \begin{aligned}
 C_\rho^q&=A^q(X_z),&
 d_{\mathbf b}&\coloneqq d_\rho^{\rm rel}
 =\Bigl(\sum_{H\in\mathcal H_z}b_H\omega_H\Bigr)\wedge-,\\
 C_q(\rho)&=A^q(X_z)^\vee,&
 \partial_\rho&=-d_{-\mathbf b}^{\mathsf t}=d_{\mathbf b}^{\mathsf t}.
 \end{aligned}
\]
Thus the spaces of top coboundaries and top cycles are
\[
 B_{\mathbf b}\coloneqq d_{\mathbf b}(A^{r-1}(X_z)),\qquad
 Z_{\mathbf b}\coloneqq\Ker\bigl(\partial_\rho|_{A^r(X_z)^\vee}\bigr)
 =B_{\mathbf b}^{\perp}.
\]
The identifications following Definition~\ref{d:mid} now give
\[
 H_r(\kk_{A,U},\C_{\mathbf b})\cong Z_{\mathbf b},\qquad
 H^r(\kk_{A,U},\C_{\mathbf b})\cong A^r(X_z)/B_{\mathbf b}
 \cong Z_{\mathbf b}^\vee .
\]
The last isomorphism is one of vector spaces. For the \(\talg_A\)-actions,
evaluation instead gives
\(H^r(\kk_{A,U},\C_{\mathbf b})\cong H_r(\kk_{A,U},\C_{-\mathbf b})^\vee\).
Under Proposition~\ref{p:constant-os}, \(d_{\mathbf b}\) is left cup
product with the class of the character \(t_H\mapsto b_H\) in
\(H^1(\kk_{A,U},\C)\). For \(N=\C_{\mathbf b}\), write
\[
 S_{\mathbf b}^q\coloneqq S_\rho^q\colon A^q(X_z)^\vee\longrightarrow A^q(X_z).
\]
Let \(\omega_E\) be the wedge of the forms indexed by \(E\) in any order.
Grouping the terms of \eqref{eq:kv-flag} by \(E=\{H_1,\ldots,H_q\}\)
and using the flag pairing gives the Schechtman--Varchenko contravariant map
\cite[(2.3.2), (3.2.2)--(3.2.4), (3.3.1)]{SV}
\begin{equation}\label{eq:sv-form}
 S_{\mathbf b}^q(v)=
 \sum_{\substack{E\subseteq\mathcal H_z\\ |E|=q}}
 \Bigl(\prod_{H\in E}b_H\Bigr)v(\omega_E)\,\omega_E
 \qquad(0\le q\le r).
\end{equation}
The sign of \(\omega_E\) cancels in each summand. For \(q=r\), the
associated contravariant form is represented by a logarithmic form on
\(X_z\times X_z\)~\cite[(1.3), (8.7) and Prop.~8.5]{BBM}.
For \(c\in\C^\times\), the identity \(d_{c\mathbf b}=c\,d_{\mathbf b}\)
and \eqref{eq:sv-form} imply
\[
 B_{c\mathbf b}=B_{\mathbf b},\qquad Z_{c\mathbf b}=Z_{\mathbf b},\qquad
 S_{c\mathbf b}^q=c^q S_{\mathbf b}^q.
\]
For \(v,w\in A^r(X_z)^\vee\), put
\(S_{\mathbf b}(v,w)\coloneqq w(S_{\mathbf b}^r v)\).
Under these identifications, \eqref{eq:intrinsic-comparison} specializes to
\begin{equation}\label{eq:rank-one-kz-comparison}
 \mathcal D_{U,\C_{\mathbf b}}\colon\quad
 Z_{\mathbf b}\lhook\joinrel\longrightarrow A^r(X_z)^\vee
 \xrightarrow{\ S_{\mathbf b}^r\ }A^r(X_z)
 \longrightarrow A^r(X_z)/B_{\mathbf b}.
\end{equation}
Its image is \(H^r_{\rm mid}(\kk_{A,U},\C_{\mathbf b})\).
On the fibre put \(\mathcal L_{\mathbf b}\coloneqq i_z^{-1}\mathcal L_\rho
=\ker(d_{X_z}-\sum_H b_H\omega_H)\).
The map forgetting supports is, up to a nonzero scalar, the composite
\[
 H_c^r(X_z,\mathcal L_{\mathbf b})\longrightarrow Z_{\mathbf b}
 \xrightarrow{\ \mathcal D_{U,\C_{\mathbf b}}\ } A^r(X_z)/B_{\mathbf b}
 \longrightarrow H^r(X_z,\mathcal L_{\mathbf b}).
\]
The last arrow is logarithmic comparison. The first is its dual for
\(-\mathbf b\), using Poincar\'e duality and
\(Z_{\mathbf b}=(A^r(X_z)/B_{-\mathbf b})^\vee\).
This is \cite[Thm.~2.5, Rem.~2.6 and (2.6)--(2.7)]{BBM} in the convention
\(a_H=-b_H\), for which \(S_{-\mathbf b}^r=(-1)^r S_{\mathbf b}^r\).

Following Schechtman and Varchenko~\cite[\S6]{SV}, fix a finite-dimensional vector space \(\mathfrak h\) with a
nondegenerate symmetric form \((\ ,\ )\), and use the induced form on
\(\mathfrak h^\vee\). Choose linearly independent functionals
\(\alpha_1,\ldots,\alpha_r\in\mathfrak h^\vee\), one for each \(u_p\), and
define \(h_p\in\mathfrak h\) by \((h_p,h)=\alpha_p(h)\) for every \(h\in\mathfrak h\).
Let \(\widetilde{\mathfrak g}\) be generated by \(\mathfrak h\) and
\(e_p,f_p\) for \(1\le p\le r\), with defining relations
\[
 [h,h']=0,\qquad [h,e_p]=\alpha_p(h)e_p,\qquad
 [h,f_p]=-\alpha_p(h)f_p,\qquad [e_p,f_{p'}]=\delta_{pp'}h_p .
\]
Its simple roots are the \(\alpha_p\).
The subalgebra \(\mathfrak n\) generated by \(f_1,\ldots,f_r\) is free on them \cite[\S6.1]{SV}.

For each \(i\in A\), fix a highest weight \(\Lambda_i\in\mathfrak h^\vee\).
The Verma module \(M(\Lambda_i)\) is the \(\widetilde{\mathfrak g}\)-module
on one generator \(v_{\Lambda_i}\) with defining relations \(e_pv_{\Lambda_i}=0\) for all \(p\) and \(hv_{\Lambda_i}=\Lambda_i(h)v_{\Lambda_i}\) for \(h\in\mathfrak h\). Put
\(M\coloneqq\bigotimes_{i\in A}M(\Lambda_i)\).
For \(\mathbf m=(m_1,\ldots,m_r)\in\mathbb Z_{\ge0}^r\), write
\(\mathfrak n_{\mathbf m}\) for the span of Lie monomials containing
\(m_p\) copies of each \(f_p\), and \(M_{\mathbf m}\) for the weight space
of weight \(\sum_{i\in A}\Lambda_i-\sum_p m_p\alpha_p\).
These homogeneous components are finite-dimensional. The \emph{restricted duals}
of \(\mathfrak n\) and \(M\) are their degree-by-degree duals,
\[
 \mathfrak n^*\coloneqq\bigoplus_{\mathbf m\ne0}(\mathfrak n_{\mathbf m})^\vee,
 \qquad M^*\coloneqq\bigoplus_{\mathbf m}(M_{\mathbf m})^\vee .
\]

We use the Lie algebra structure on \(\mathfrak n^*\) and its action on
\(M^*\) introduced by Schechtman and Varchenko~\cite[\S\S6.14--6.16]{SV}.
In multidegree \(\lambda\coloneqq(1,\ldots,1)\), where each simple root
occurs once, the space of coinvariants is
\[
 K_\lambda\coloneqq H_0(\mathfrak n^*,M^*)_\lambda
       =(M^*/\mathfrak n^*M^*)_\lambda .
\]

\begin{defn}[Tensor Casimir and Knizhnik--Zamolodchikov equations]\label{d:kz-connection}
Choose bases \((y_\nu)\) and \((y^\nu)\) of \(\mathfrak h\) with
\((y_\nu,y^\mu)=\delta_\nu^\mu\). For each \(\mathbf m\ne0\), let
\((x_{\mathbf m,\nu})\) be a basis of \(\mathfrak n_{\mathbf m}\) and
\((x_{\mathbf m}^{\nu})\) its dual basis in \((\mathfrak n_{\mathbf m})^\vee\).
In our normalization the \emph{tensor Casimir} is
\[
 \Omega\coloneqq
 \sum_\nu y_\nu\otimes y^\nu
 +\sum_{\mathbf m\ne0}\sum_\nu
 \bigl(x_{\mathbf m,\nu}\otimes x_{\mathbf m}^{\nu}
       +x_{\mathbf m}^{\nu}\otimes x_{\mathbf m,\nu}\bigr).
\]
For distinct \(i,j\in A\), let \(\Omega^{(ij)}\) act by \(\Omega\) on factors \(i,j\)
of \(M^*=\bigotimes_{s\in A}M(\Lambda_s)^*\) and by the identity on the other
factors. Here \(x\in\mathfrak h\oplus\mathfrak n\) acts by
\((x\ell)(m)=-\ell(xm)\), and \(\mathfrak n^*\) acts as above
\cite[\S6.17, (7.2.1)]{SV}. In multidegree \(\mathbf m'\), only terms with
\(\mathbf m\le\mathbf m'\) componentwise contribute. The operator
\(\Omega^{(ij)}\) descends to \(K_\lambda\) \cite[Lem.~7.2.2]{SV}.
Denote the induced operator by the same symbol and put
\[
 \Omega_{ij}\coloneqq(\Omega^{(ij)})^{\mathsf t}
 \in\operatorname{End}_{\C}(K_\lambda^\vee).
\]
For \(\kappa\in\C^\times\), the \emph{KZ connection} on the trivial
bundle over \(Z\) with fibre \(K_\lambda^\vee\) is
\[
 \nabla_\kappa^{\mathrm{KZ}}
 \coloneqq d-\frac1\kappa\sum_{\{i,j\}\subseteq A}
       \Omega_{ij}\,d\log(z_i-z_j).
\]
A local section \(F\) is horizontal if and only if it satisfies the
\emph{KZ equations}
\[
 \kappa\,\frac{\partial F}{\partial z_i}
 =\sum_{j\in A\setminus\{i\}}\frac{\Omega_{ij}F}{z_i-z_j}
 \qquad(i\in A).
\]
\end{defn}
The operators \(\Omega_{ij}\) satisfy \eqref{eq:DK}, so this connection is
integrable. Under \(\Xi_A\) its dual corresponds to the \emph{dual KZ module}
\(K_\lambda\) with \(t_{ij}\mapsto-\Omega_{ij}^{\mathsf t}/\kappa\)
\cite[(7.2.4), (7.2.8.1)]{SV}.

\subsection{The Schechtman--Varchenko isomorphism}\label{s:sv-isomorphism}
Schechtman and Varchenko relate the KZ equations to the Gauss--Manin
connection for a rank-one local system on \(X\).
For distinct labels \(i,j\in A\) and \(1\le p,p'\le r\),
define the \emph{Schechtman--Varchenko weights} by
\begin{equation}\label{eq:sv-weights}
 b_{ij}\coloneqq-\frac{(\Lambda_i,\Lambda_j)}{\kappa},\qquad
 b_{u_pi}\coloneqq\frac{(\alpha_p,\Lambda_i)}{\kappa},\qquad
 b_{u_pu_{p'}}\coloneqq-\frac{(\alpha_p,\alpha_{p'})}{\kappa}\quad(p\ne p').
\end{equation}

The exponents in \cite[(7.1.1)]{SV} are \(-\mathbf b\). Thus the
Gauss--Manin connection \((\mathcal V_\rho^r,\nabla^{\rm GM})\) is taken
with coefficients in
\(\mathcal L_\rho=\ker(d_X-\sum_{\{s,t\}\subseteq A\sqcup U}
b_{st}\widetilde\omega_{st})\).
Since each simple root occurs once, the group permuting labels with the
same root is trivial, so the invariant subcomplex is the entire Aomoto complex.

Let \(\eta_0\colon (M^*)_\lambda\xrightarrow{\sim} A^r(X_z)\) be the
inverse transpose, under the flag pairing, of the flag isomorphism
\(M_\lambda\xrightarrow{\sim}\mathcal F^r(\mathcal H_z)\)
\cite[Thm.~5.9, (6.5.2), (7.3.4)]{SV}.
We use the following top-degree case of the Schechtman--Varchenko isomorphism.

\begin{thm}[Schechtman--Varchenko {\cite[Thms.~6.16.2, 7.2.5 and Cors.~7.2.6, 7.2.8]{SV}}]\label{t:sv-isomorphism}
For \(\lambda=(1,\ldots,1)\), \(\kappa\in\C^\times\) and the weights
\eqref{eq:sv-weights}, we have
\[
 \eta_0\bigl((\mathfrak n^*M^*)_\lambda\bigr)=
 d_{-\mathbf b}A^{r-1}(X_z)=B_{\mathbf b}.
\]
Hence \(\eta_0^{-1}\) induces the isomorphism
\begin{equation}\label{eq:sv-coinvariants}
 \phi_\kappa\colon A^r(X_z)/B_{\mathbf b}
 \xrightarrow{\ \sim\ } K_\lambda,\qquad
 [\omega]\longmapsto [\eta_0^{-1}(\omega)] .
\end{equation}
Taking twisted de Rham classes of the forms representing
\(\phi_\kappa^{-1}\) gives a horizontal map over \(Z\)
\[
 \bigl(\mathcal O_Z\otimes K_\lambda,(\nabla_\kappa^{\rm KZ})^\vee\bigr)
 \longrightarrow (\mathcal V_\rho^r,\nabla^{\rm GM}),\qquad
 [m]\longmapsto [\eta_0(m)]_{\rm dR}.
\]
This map is an isomorphism for sufficiently large \(|\kappa|\).
\end{thm}

Schechtman and Varchenko extend the KZ--Gauss--Manin comparison to higher
Lie algebra homology in \cite[Thm.~3.8 and Cor.~3.9]{SVDerived}.

\begin{rem*}[Normalization and signs]
On weight spaces of weights \(\gamma,\gamma'\), the Cartan part of
\(\Omega\) acts by \((\gamma,\gamma')\).
We follow the sign convention of the period equations
\cite[(7.2.7), Cor.~7.2.8]{SV}. The period vectors take values in
\(K_\lambda^\vee\), so the connection on \(K_\lambda\) in
Theorem~\ref{t:sv-isomorphism} is the dual KZ connection.
Degree-dependent signs in the comparison of complexes do not affect
the boundary subspaces used in \eqref{eq:sv-coinvariants}.
\end{rem*}

\begin{cor}[The dual KZ connection on Lie algebra cohomology]\label{c:dk-kz}
For every \(\kappa\in\C^\times\) and the weights \eqref{eq:sv-weights},
\(\phi_\kappa\) identifies the connection on the \(\talg_A\)-module
\(H^r(\kk_{A,U},\C_{\mathbf b})\) with the dual KZ connection.
We have horizontal maps over \(Z\)
\[
 (\mathcal V_\rho^r,\nabla^{\rm GM})
 \xleftarrow{\ c^r\ }
 \Xi_A^{-1}\bigl(H^r(\kk_{A,U},\C_{\mathbf b})\bigr)
 \xrightarrow[\ \sim\ ]{\ \phi_\kappa\ }
 \bigl(\mathcal O_Z\otimes K_\lambda,(\nabla_\kappa^{\rm KZ})^\vee\bigr).
\]
The logarithmic comparison \(c^r\) is also an isomorphism under
fibrewise nonresonance~\eqref{eq:gm-nonresonance}.
\end{cor}
\begin{proof}
By Proposition~\ref{p:ce-aomoto}, \(H^r(\kk_{A,U},\C_{\mathbf b})\cong
A^r(X_z)/B_{\mathbf b}\). On each fibre the horizontal map
of Theorem~\ref{t:sv-isomorphism} factors as
\[
 K_\lambda\xrightarrow{\ \phi_\kappa^{-1}\ } A^r(X_z)/B_{\mathbf b}
 \xrightarrow{\ c_z^r\ } H^r(X_z,i_z^{-1}\mathcal L_\rho),\qquad
 [m]\longmapsto[\eta_0(m)]\longmapsto[\eta_0(m)]_{\rm dR}.
\]
By Theorem~\ref{t:gm-comparison}, \(c^r\) is horizontal and is an
isomorphism under \eqref{eq:gm-nonresonance}. This condition holds for
large \(|\kappa|\) since every residue sum is proportional to \(\kappa^{-1}\).
Hence \(\phi_\kappa\) is horizontal for these \(\kappa\), or equivalently,
\[
 \phi_\kappa\circ(\kappa t_{ij})
 =-\Omega_{ij}^{\mathsf t}\circ\phi_\kappa .
\]
Both sides are independent of \(\kappa\). Indeed, \(B_{\mathbf b}\) and
\(\eta_0\) are fixed, and \(\kappa t_{ij}\) on cohomology depends only on
\(\kappa\mathbf b\) by \eqref{eq:retained-action}. The identity therefore
holds for every \(\kappa\ne0\).
\end{proof}

Let \(S_{\Lambda_i}\colon M(\Lambda_i)\to M(\Lambda_i)^*\) be the map induced by
the Shapovalov form on \(M(\Lambda_i)\) \cite[\S6.4]{SV}. This symmetric form
makes distinct weight spaces orthogonal and satisfies
\((v_{\Lambda_i},v_{\Lambda_i})=1\) and \((f_pv,w)=(v,e_pw)\).

\begin{cor}[The comparison map and the Shapovalov forms]\label{c:sv-kz}
Under the hypotheses of Theorem~\ref{t:sv-isomorphism}, the following
square commutes up to a nonzero scalar.
\[
 \begin{array}{ccc}
 Z_{\mathbf b}
   &\xrightarrow{\ \mathcal D_{U,\C_{\mathbf b}}\ }&
     A^r(X_z)/B_{\mathbf b}\\[2pt]
 {\scriptstyle(\phi_{-\kappa}^{-1})^\vee}\big\downarrow&&
                       \big\downarrow{\scriptstyle\phi_\kappa}\\[2pt]
 K_\lambda^\vee
   &\xrightarrow{\ v\,\mapsto\,[(\bigotimes_i S_{\Lambda_i})v]\ }&
     K_\lambda .
 \end{array}
\]
In the bottom row we view \(K_\lambda^\vee\) as a subspace of \(M_\lambda\)
by dualizing the quotient \((M^*)_\lambda\twoheadrightarrow K_\lambda\).
The left vertical arrow identifies
the homology connection with \(\nabla_{-\kappa}^{\rm KZ}\) on
\(\mathcal O_Z\otimes K_\lambda^\vee\).
\end{cor}
\begin{proof}
In chain degree zero, the comparison of forms of Schechtman and Varchenko
\cite[Thm.~6.6, (6.5.2)--(6.5.3)]{SV} gives
\[
 \eta_0\circ\Bigl(\bigotimes_{i\in A}S_{\Lambda_i}\Bigr)
 =c\,S_{\mathbf b}^r\circ(\eta_0^{-1})^\vee
 \quad\text{on }M_\lambda,\qquad c\in\C^\times,
\]
where we used \(S_{-\mathbf b}^r=(-1)^rS_{\mathbf b}^r\).
By \eqref{eq:sv-coinvariants}, \(\eta_0^\vee\) restricts to
\((\phi_{-\kappa}^{-1})^\vee\colon Z_{\mathbf b}\to K_\lambda^\vee\)
since \(B_{-\mathbf b}=B_{\mathbf b}\). Restricting the identity to
\(K_\lambda^\vee\subseteq M_\lambda\) and passing to the quotient by
\(B_{\mathbf b}\) gives the square.
Dualizing the inverse of the horizontal isomorphism in
Corollary~\ref{c:dk-kz} at \(-\kappa\) gives the assertion about
the homology connection.
\end{proof}

\subsection{The reduced dual KZ system and middle convolution}\label{s:kz-middle}
We pass from the Verma modules in Corollary~\ref{c:sv-kz} to their
irreducible quotients, on which \(\widetilde{\mathfrak g}\) acts through
a quotient Lie algebra \(\mathfrak g\). This setting includes symmetrizable
Kac--Moody algebras. We determine when middle cohomology realizes the
resulting reduced dual KZ system and how to construct it by middle convolution.

Let \((\,\mid\,)\) be the invariant symmetric form on \(\widetilde{\mathfrak g}\)
extending \((\ ,\ )\) on \(\mathfrak h\) and normalized by
\((e_p\mid f_{p'})=\delta_{pp'}\) as in \cite[\S6.2]{SV}.
Let \(\mathfrak g\) be the quotient of \(\widetilde{\mathfrak g}\) by the
radical of this form, and let \(\overline{\mathfrak n}\) be the image of
\(\mathfrak n\) in \(\mathfrak g\).
If the simple roots have nonzero squared lengths and
\(\mathfrak h\), with roots \(\alpha_p\) and coroots
\(2h_p/(\alpha_p,\alpha_p)\), is a minimal realization of a symmetrizable
generalized Cartan matrix, this quotient is the corresponding
Kac--Moody algebra \cite[\S\S6.1--6.3]{SV}.
For \(\boldsymbol\Lambda\coloneqq(\Lambda_i)_{i\in A}\), put
\[
 L(\Lambda_i)\coloneqq M(\Lambda_i)/\Ker S_{\Lambda_i},\qquad
 L_{\boldsymbol\Lambda}\coloneqq\bigotimes_{i\in A}L(\Lambda_i).
\]
Each \(L(\Lambda_i)\) is the irreducible \(\mathfrak g\)-module of highest
weight \(\Lambda_i\) \cite[\S\S6.4, 6.13]{SV}.
Put \(\mu\coloneqq\sum_{i\in A}\Lambda_i-\sum_{p=1}^r\alpha_p\). The singular weight space is
\[
 \operatorname{Sing}_\mu(L_{\boldsymbol\Lambda})
 \coloneqq \{v\in(L_{\boldsymbol\Lambda})_\mu\mid e_pv=0\text{ for every }p\}.
\]
Write \(\mathfrak g_\beta\coloneqq\{x\in\mathfrak g\mid[h,x]=\beta(h)x\text{ for every }h\in\mathfrak h\}\).
On factors \(i,j\), let \(\bar\Omega_{ij}\) act by the sum of the canonical
tensors in \(\mathfrak g_\beta\otimes\mathfrak g_{-\beta}\) for the pairing
induced by \((\,\mid\,)\). The sum runs over all roots and \(\beta=0\),
with \(\mathfrak g_0=\mathfrak h\) \cite[(7.2.9)]{SV}.
A nonzero root term raises the weight of one factor by a positive root.
On a tensor of weight vectors only finitely many such roots are bounded
by the difference from that factor's highest weight. Invariance of the tensor makes
\(\operatorname{Sing}_\mu(L_{\boldsymbol\Lambda})\) stable under \(\bar\Omega_{ij}\).
\begin{defn}[Reduced dual KZ system]
The \emph{reduced dual KZ system} is the trivial bundle over \(Z\) with
fibre \(\operatorname{Sing}_\mu(L_{\boldsymbol\Lambda})^\vee\) and connection
\[
 (\bar\nabla_\kappa^{\rm KZ})^\vee\coloneqq
 d+\frac{1}{\kappa}\sum_{\{i,j\}\subseteq A}
 \bar\Omega_{ij}^{\mathsf t}\,d\log(z_i-z_j),
\]
where the transpose is taken after restriction to
\(\operatorname{Sing}_\mu(L_{\boldsymbol\Lambda})\).
\end{defn}

\paragraph{Middle cohomology.}
The images of \(S_{\mathbf b}^q\) form an Aomoto subcomplex
\cite[Lem.~3.2.5]{SV}. By \eqref{eq:flag-extension} and
\cite[Thm.~5.9]{SV}, respectively,
\[
 \begin{aligned}
 d_{\mathbf b}(\im S_{\mathbf b}^{r-1})
   &=S_{\mathbf b}^r\bigl(d_{\rm Fl}\mathcal F^{r-1}(\mathcal H_z)\bigr),\\
 \eta_0^\vee\bigl(d_{\rm Fl}\mathcal F^{r-1}(\mathcal H_z)\bigr)
   &=(\mathfrak n M)_\lambda .
 \end{aligned}
\]
Thus the identity in the proof of Corollary~\ref{c:sv-kz} identifies
the top term and its coboundaries with the images of \(M_\lambda\) and
\((\mathfrak n M)_\lambda\) under \(\bigotimes_{i\in A}S_{\Lambda_i}\).
Passing to the quotient gives
\[
 \frac{\im S_{\mathbf b}^r}{d_{\mathbf b}(\im S_{\mathbf b}^{r-1})}
 \cong (L_{\boldsymbol\Lambda}/\overline{\mathfrak n}L_{\boldsymbol\Lambda})_\mu
 \cong \operatorname{Sing}_\mu(L_{\boldsymbol\Lambda})^\vee .
\]
The last isomorphism uses the nondegenerate Shapovalov form on
\(L_{\boldsymbol\Lambda}\), for which \(e_p\) is adjoint to \(f_p\)
\cite[Thm.~6.6, \S6.13]{SV}. Under these identifications, inclusion
of the subcomplex induces the dual of the KZ intertwiner
\(K_\lambda^\vee\to\operatorname{Sing}_\mu(L_{\boldsymbol\Lambda})\)
obtained from \(M\to L_{\boldsymbol\Lambda}\)
\cite[(7.2.10), Cor.~7.2.11]{SV}.
The comparison in \eqref{eq:rank-one-kz-comparison} factors through the top cohomology of this subcomplex,
\begin{equation}\label{eq:kz-reduced-factorization}
 \begin{array}{c@{\enspace}c@{\enspace}c@{\enspace}c@{\enspace}c}
 Z_{\mathbf b} & \longrightarrow &
 \underbrace{\im S_{\mathbf b}^r/d_{\mathbf b}(\im S_{\mathbf b}^{r-1})}
             _{H^r(\im S_{\mathbf b}^\bullet)} &
 \longrightarrow &
 A^r(X_z)/B_{\mathbf b}\cong K_\lambda \\[3pt]
 v & \longmapsto & [S_{\mathbf b}^r v] & \longmapsto & S_{\mathbf b}^r v+B_{\mathbf b}.
 \end{array}
\end{equation}

For finite-dimensional simple \(\mathfrak g\), a weight \(\nu\) is dominant
integral if \(2(\alpha_p,\nu)/(\alpha_p,\alpha_p)\in\mathbb Z_{\ge0}\)
for every \(p\).

\begin{cor}[The reduced dual KZ system on middle cohomology]\label{c:middle-reduced-kz}
For the weights \eqref{eq:sv-weights}, inclusion of the Aomoto subcomplex
induces a horizontal isomorphism over \(Z\)
\[
 \bigl(\mathcal O_Z\otimes\operatorname{Sing}_\mu(L_{\boldsymbol\Lambda})^\vee,
       (\bar\nabla_\kappa^{\rm KZ})^\vee\bigr)
 \xrightarrow{\ \sim\ }
 \Xi_A^{-1}\bigl(H^r_{\rm mid}(\kk_{A,U},\C_{\mathbf b})\bigr)
\]
if and only if
\begin{equation}\label{eq:kz-rank}
 \operatorname{rank}\bigl(S_{\mathbf b}|_{Z_{\mathbf b}\times Z_{\mathbf b}}\bigr)
 =\operatorname{rank}S_{\mathbf b}^r-\operatorname{rank}(d_{\mathbf b}\circ S_{\mathbf b}^{r-1}).
\end{equation}
If \(\mathfrak g\) is finite-dimensional and simple and \(\mu\) and all
\(\Lambda_i\) are dominant integral, then \eqref{eq:kz-rank} holds for
every \(\kappa\in\C^\times\).
\end{cor}
\begin{proof}
Under \(A^r(X_z)/B_{\mathbf b}\cong Z_{\mathbf b}^\vee\), the composite in
\eqref{eq:kz-reduced-factorization} sends \(v\) to
\(S_{\mathbf b}(v,-)|_{Z_{\mathbf b}}\).
Its rank is the left side of \eqref{eq:kz-rank}, and the right side is
\(\dim H^r(\im S_{\mathbf b}^\bullet)\). Thus equality holds exactly when
the first arrow is surjective and the second injective. Equivalently,
the second arrow identifies \(H^r(\im S_{\mathbf b}^\bullet)\) with
the image of the composite, namely \(H^r_{\rm mid}(\kk_{A,U},\C_{\mathbf b})\).

Now assume the hypotheses on \(\mathfrak g,\mu\) and the \(\Lambda_i\)
in the second assertion. Evaluation at a highest weight vector of the
irreducible module \(L(\mu)\) gives
\[
 \operatorname{Hom}_{\mathfrak g}(L(\mu),L_{\boldsymbol\Lambda})
 \xrightarrow{\ \sim\ }\operatorname{Sing}_\mu(L_{\boldsymbol\Lambda}).
\]
Place \(L(\mu)^\vee\) at infinity. The form in \cite[(3.15)]{BFM} is
\(\sum_H b_H\omega_H\), so its Aomoto differential is \(d_{\mathbf b}\).
As in Section~\ref{s:sv-isomorphism}, the permutation group is trivial.
The injection
\cite[(A.1)--(A.2)]{BFM} for the chosen weights and its dual for the dual
highest weights at \(-\kappa\) \cite[(A.3)--(A.5)]{BFM} give
\[
 Z_{\mathbf b}\twoheadrightarrow
 \bigl((L_{\boldsymbol\Lambda}\otimes L(\mu)^\vee)^{\mathfrak g}\bigr)^\vee
 \lhook\joinrel\longrightarrow A^r(X_z)/B_{\mathbf b}.
\]
Here the source is \((A^r(X_z)/B_{-\mathbf b})^\vee\), and the
middle identification is the invariant-space isomorphism preceding
\cite[(A.6)]{BFM}. On top forms the vertical arrow of
\cite[(A.7)--(A.8)]{BFM} is \(S_{\mathbf b}^r\) up to a nonzero scalar.
After restriction to \(Z_{\mathbf b}\) and projection modulo \(B_{\mathbf b}\),
\cite[(A.9)--(A.11), Lem.~A.12]{BFM} identifies the displayed composite
with \eqref{eq:rank-one-kz-comparison} up to that normalization.
For \(\mu=0\) this is the right-hand square of \cite[(7.7), Prop.~7.2 and Thm.~7.3]{BBM}.
Thus the rank equals \(\dim\operatorname{Hom}_{\mathfrak g}
(L(\mu),L_{\boldsymbol\Lambda})\) for every \(\kappa\ne0\).
This is \(\dim H^r(\im S_{\mathbf b}^\bullet)\), proving \eqref{eq:kz-rank}.
\end{proof}

\paragraph{Middle convolution.}
We now express \(\C_{\mathbf b}\) as a character twist of the input
module in \eqref{eq:WI}.

\begin{defn}[Matching condition]
Choose distinct \(d_1,\ldots,d_r\in A\) and put \(I\coloneqq\{d_1,\ldots,d_r\}\).
Identify \(U_I\) in Section~\ref{s:mc-definition} with \(U\) by the bijection
\(U_I\xrightarrow{\sim}U,\ u_{d_p}\mapsto u_p\) for \(1\le p\le r\).
The weights \(\mathbf b\) and \(\mathbf a\in\C^I\)
satisfy the \emph{matching condition} for these labels if
\begin{equation}\label{eq:kz-matching}
 b_{u_p d_{p'}}=a_{d_p}\delta_{pp'},\qquad a_{d_p}\ne0
 \quad(1\le p,p'\le r).
\end{equation}
\end{defn}
For \eqref{eq:sv-weights} this says that the matrix
\(((\alpha_p,\Lambda_{d_{p'}}))_{p,p'}\) is diagonal with nonzero diagonal
entries \((\alpha_p,\Lambda_{d_p})=\kappa a_{d_p}\). For a finite-dimensional simple Lie algebra, the fundamental weights
\(\varpi_{p'}\) satisfy \(2(\alpha_p,\varpi_{p'})/(\alpha_p,\alpha_p)=\delta_{pp'}\).
Thus \(\Lambda_{d_p}=\varpi_p\) gives \(a_{d_p}=(\alpha_p,\alpha_p)/(2\kappa)\).

Define the action of \(\talg_A\) on \(V\coloneqq\C\) and the character
\(\chi_{\mathbf b}\) of \(\talg_A\) by
\[
 t_{ij}v\coloneqq
 \begin{cases}
 b_{u_pu_{p'}}v & \{i,j\}=\{d_p,d_{p'}\},\quad p\ne p',\\
 b_{u_ps}v & \{i,j\}=\{d_p,s\},\quad s\in A\setminus I,\\
 0 & i,j\in A\setminus I,
 \end{cases}
 \qquad \chi_{\mathbf b}(t_{ij})\coloneqq b_{ij}.
\]

\begin{cor}[Realization of the reduced dual KZ system by middle convolution]\label{c:reduced-kz}
For any weights \(\mathbf b,\mathbf a\) satisfying \eqref{eq:kz-matching},
there is an isomorphism of \(\talg_A\)-modules
\begin{equation}\label{eq:kz-convolution}
 \mc_{I,\mathbf a}(V)\otimes\C_{\chi_{\mathbf b}}
 \cong H^r_{\rm mid}(\kk_{A,U},\C_{\mathbf b}).
\end{equation}
This module is irreducible when nonzero.
Suppose in addition that \(\mathbf b\) is given by \eqref{eq:sv-weights}
for \(\kappa\in\C^\times\), that \(\mathfrak g\) is finite-dimensional
and simple, and that \(\mu\) and all \(\Lambda_i\) are dominant integral.
Then there is a horizontal isomorphism over \(Z\)
\[
 \Xi_A^{-1}\bigl(\mc_{I,\mathbf a}(V)\otimes\C_{\chi_{\mathbf b}}\bigr)
 \xrightarrow{\ \sim\ }
 \bigl(\mathcal O_Z\otimes
 \operatorname{Hom}_{\mathfrak g}(L(\mu),L_{\boldsymbol\Lambda})^\vee,
       (\bar\nabla_\kappa^{\rm KZ})^\vee\bigr).
\]
For \(\mu=0\) the fibre on the right is \((L_{\boldsymbol\Lambda}^{\mathfrak g})^\vee\).
\end{cor}
\begin{proof}
Each \(t_{u_p d_{p'}}\) lies in the kernels of both \(p_{I,\rm in}\) and
\(p_U\), so it acts on \(W_I(V,\mathbf a)\otimes p_U^*\C_{\chi_{\mathbf b}}\)
by \(a_{d_p}\delta_{pp'}\). On all other generators the characters agree
by Definition~\ref{d:input-projection} and the choice of \(V,\chi_{\mathbf b}\).
Thus \eqref{eq:kz-matching} is precisely the condition for
\[
 \C_{\mathbf b}\cong W_I(V,\mathbf a)\otimes p_U^*\C_{\chi_{\mathbf b}} .
\]
Now \eqref{eq:base-twist-mid} gives \eqref{eq:kz-convolution}.
Since \(\dim V=1\), Theorem~\ref{t:irreducible} gives irreducibility
when the convolution is nonzero. Applying \(\Xi_A^{-1}\) to
\eqref{eq:kz-convolution} and using Corollary~\ref{c:middle-reduced-kz}
gives the horizontal isomorphism.
\end{proof}

\begin{ex}[A two-direction convolution for \(\mathfrak{sl}_3\)]\label{e:kz-two-directions}
Let \(A\coloneqq\{1,2,3\}\) and \(I\coloneqq\{1,2\}\). Take the highest weights
\((\varpi_1,\varpi_2,\varpi_1)\) of \(\mathfrak{sl}_3\), with simple roots
of squared length two. The pairings \((\alpha_p,\varpi_{p'})=\delta_{pp'}\)
for \(p,p'\in I\) verify \eqref{eq:kz-matching}. The scalar actions on the input
line \(V\), the convolution weights and the character in \eqref{eq:kz-convolution} are
\[
 \kappa(t_{12}|_V,t_{13}|_V,t_{23}|_V)=(1,1,0),\qquad
 \kappa(a_1,a_2)=(1,1),\qquad
 3\kappa(b_{12},b_{13},b_{23})=-(1,2,1).
\]
Since \(\alpha_1+\alpha_2=\varpi_1+\varpi_2\), we have \(\mu=\varpi_1\).
For the standard \(\mathfrak{sl}_3\)-module \(\C^3\), Corollary~\ref{c:reduced-kz}
gives the following identification on fibres of the connections,
\[
 \mc_{I,\mathbf a}(V)\otimes\C_{\chi_{\mathbf b}}
 \cong \operatorname{Hom}_{\mathfrak{sl}_3}
        \bigl(\C^3,\C^3\otimes(\C^3)^\vee\otimes\C^3\bigr)^\vee
 \ \lhook\joinrel\longrightarrow\ K_{(1,1)}.
\]
By tensor--Hom adjunction the multiplicity space is isomorphic to
\(\operatorname{End}_{\mathfrak{sl}_3}((\C^3)^{\otimes2})\), of dimension two
by the decomposition \((\C^3)^{\otimes2}=\operatorname{Sym}^2(\C^3)\oplus\bigwedge^2(\C^3)\).
On factors \(1,3\) the tensor Casimir is the flip minus \(\tfrac13\id\),
the trace correction from \(\mathfrak{gl}_3\) to \(\mathfrak{sl}_3\).
Its eigenvalues on the two summands are \(2/3\) and \(-4/3\). Removing the
character twist from the dual KZ action therefore gives
\[
 \Spec_{\mc_{I,\mathbf a}(V)}(\kappa t_{13})
 =\{-2/3,4/3\}-\kappa b_{13}=\{0,2\}.
\]

The successive kernels for \(u_1,u_2\) are free on four and three generators.
Since \(t_{1u_1}\) acts by \(1/\kappa\ne0\), the differential \(d_{u_1}\) of \eqref{eq:deg} is injective. On its cokernel,
\eqref{eq:spec-push} with \(S=\{2,u_2\}\) gives
\[
 \Spec_{H^1(\mathfrak f_{u_1},\C_{\mathbf b})}(t_{2u_2})\subseteq
 \{b_{2u_2},\,b_{2u_2}+b_{2u_1}+b_{u_1u_2}\}
 =\{1/\kappa,2/\kappa\}.
\]
Hence \(d_{u_2}\) on \(H^1(\mathfrak f_{u_1},\C_{\mathbf b})\) is also injective. Proposition~\ref{l:last-projection}
gives \(\dim K_{(1,1)}=(4-1)(3-1)=6\). In this example the middle
convolution realizes the rank-two reduced dual KZ system inside this
six-dimensional cohomology module, up to tensoring with \(\C_{\chi_{\mathbf b}}\).
\end{ex}

\section*{Funding}
The author was supported by JSPS KAKENHI Grant Number JP25K07043.

\section*{Use of generative AI}
In developing this paper from my research notes, I used ChatGPT (OpenAI) and
Claude (Anthropic) to explore extensions of the results, develop and refine
proofs, check examples by computation, search the literature, and revise the
exposition. I also used Gemini (Google) for comments on an earlier draft.
I formulated the research questions, reviewed the mathematical
arguments and calculations, and take responsibility for the final manuscript.

\pdfbookmark[1]{References}{references}

\end{document}